\documentclass[11pt,a4paper,reqno]{amsart}
\usepackage[T1]{fontenc}
\usepackage{lmodern,amsmath,amssymb,amsthm,amscd}
\usepackage[margin=25mm]{geometry}
\usepackage{microtype}
\usepackage[colorlinks=true,linkcolor=blue,citecolor=blue,urlcolor=blue]{hyperref}
\hypersetup{
  pdftitle={Derived categories of Hilbert quiver representations},
  pdfauthor={Shengyong Pan},
  pdfsubject={Strict derived categories and reflection of Hilbert quiver representations}
}

\newtheorem{thm}{Theorem}[section]
\newtheorem{prp}[thm]{Proposition}
\newtheorem{lem}[thm]{Lemma}
\newtheorem{cor}[thm]{Corollary}
\theoremstyle{definition}
\newtheorem{defn}[thm]{Definition}

\theoremstyle{remark}
\newtheorem{exm}[thm]{Example}
\newtheorem{rmk}[thm]{Remark}
\numberwithin{equation}{section}
\allowdisplaybreaks[2]
\newcommand{\C}{\mathbb C}
\newcommand{\N}{\mathbb N}
\newcommand{\Z}{\mathbb Z}
\newcommand{\A}{\mathcal A}
\newcommand{\B}{\mathcal B}
\newcommand{\HH}{\mathcal H}
\newcommand{\D}{\mathcal D}
\newcommand{\K}{\mathcal K}
\newcommand{\dstr}{\D_{\mathrm{str}}}
\newcommand{\hb}{\mathsf{Hilb}}
\newcommand{\fd}{\mathsf{fdHilb}}
\newcommand{\rep}{\operatorname{rep}}
\newcommand{\Rep}{\operatorname{Rep}}
\newcommand{\LH}{\operatorname{LH}}
\newcommand{\hl}[1]{\mathrm{H}_{\mathrm L}^{#1}}
\newcommand{\HHom}{\operatorname{Hom}}
\newcommand{\End}{\operatorname{End}}
\newcommand{\Ext}{\operatorname{Ext}}
\newcommand{\Cone}{\operatorname{Cone}}
\newcommand{\Fib}{\operatorname{Fib}}
\newcommand{\Ker}{\operatorname{Ker}}
\newcommand{\Coker}{\operatorname{Coker}}
\newcommand{\Coim}{\operatorname{Coim}}
\newcommand{\ind}{\operatorname{ind}}
\newcommand{\id}{\mathrm{id}}
\newcommand{\thmref}[1]{Theorem~\ref{#1}}
\newcommand{\prpref}[1]{Proposition~\ref{#1}}
\newcommand{\lemref}[1]{Lemma~\ref{#1}}
\newcommand{\corref}[1]{Corollary~\ref{#1}}
\newcommand{\exmref}[1]{Example~\ref{#1}}

\title[Derived categories of Hilbert quiver representations]{Derived categories of Hilbert quiver representations}
\author{Shengyong Pan}
\address{School of Mathematics and Statistics, Beijing Jiaotong University, Beijing 100044, China}
\date{December 14, 2026}

\begin{document}

\begin{abstract}
Let $Q$ be a quiver and let $\HH_Q$ be its category of representations in separable Hilbert spaces. We study transitive objects, those with scalar endomorphisms, in the strict derived category of $\HH_Q$. The left cohomology of a sink reflection records the nonclosed range of the incoming row as a torsion object. Using this, we construct transitive complexes with cohomology in two degrees for acyclic extended Dynkin quivers, every orientation of the infinite Dynkin graphs, and oriented cycles of length at least three. For the cycles we construct two unitarily equivalent positive compact injections whose ranges have only scalar common stabilizers. The cycle examples have zero monodromy. On the two-vertex cycle every bounded transitive object is a shift of a finite-dimensional representation.

For a strongly locally finite quiver, the bounded derived category of finitely presented complex representations embeds in the Hilbert derived category. We prove that its nonzero objects cease to be targets of right almost split morphisms in the ambient category. A closed-range criterion identifies the full thick subcategories on which the classical right almost split morphisms survive. We prove maximality for all orientations of the finite and infinite Dynkin graphs and all acyclic Euclidean quivers. A proper preserving enlargement exists exactly when the Tits form takes a negative value on a finitely supported dimension vector. For finite connected quivers of negative Tits value we construct a transitive Hilbert representation with scalar endomorphisms modulo finite rank whose iterated self-extensions pass all classical tests. We also extend the four-subspace Fredholm defect to a Grothendieck group and give a counterexample to additivity on the quasi-Fredholm class.
\end{abstract}
\maketitle

\tableofcontents

\section{Introduction}\label{sec:intro}

The sum of two closed subspaces of a Hilbert space can be dense and proper. For a sink $v$ of a quiver representation $X$, the same phenomenon occurs for the incoming row
\[
 \alpha_X:\bigoplus_{a:u\to v}X_u\longrightarrow X_v .
\]
The Hausdorff cokernel of a dense row is zero. In the strict derived category, its cokernel in the left heart is represented by the injection
$\alpha_X|_{(\ker\alpha_X)^\perp}:(\ker\alpha_X)^\perp\to X_v$. This object is nonzero when the range is nonclosed. We use it to study transitivity and almost split morphisms for Hilbert representations.

\smallskip
\noindent\textbf{Previous work.}
Farber used the abelian extension of a Hilbert category to retain nonclosed images in extended $L^2$-homology \cite[\S1]{Farber}. For Hilbert spaces, this abelian extension agrees with the left heart $\LH(\hb)$ of Schneiders. We explain the identification in Section~\ref{sec:exact}. Schneiders's comparison theorem identifies the strict derived category of a quasi-abelian category with the derived category of its left heart \cite[Propositions 1.2.32 and 1.2.36]{Schneiders}. Groth and \v{S}\v{t}ov\'{i}\v{c}ek proved abstract reflection equivalences for freely attached sources and sinks \cite[Theorem 9.11]{GS}. We use an explicit fiber and cone model on Hilbert complexes, so the effect of reflection on the left cohomology and on classical path projectives can be computed directly.

Enomoto and Watatani studied Hilbert representations and their reflection functors in \cite{EWquiver,EWstrong,EWunbounded}. They proved that an extended Dynkin quiver admits an infinite-dimensional transitive Hilbert representation precisely when the quiver is not an oriented cycle \cite[Theorem 4.28]{EWunbounded}. Bautista, Liu and Paquette determined the classical almost split triangles in the bounded derived category of finitely presented representations of a strongly locally finite quiver \cite[Theorem 7.5]{BLP}. The results below concern two effects of passing to the strict Hilbert derived category. Transitive objects can acquire torsion cohomology, and classical almost split morphisms face a new closed-range condition.

\smallskip
\noindent\textbf{Transitive complexes.}
Write $\hb$ for separable complex Hilbert spaces with bounded maps and $\HH_Q=\Rep(Q,\hb)$ for representations of the free path category. The bound on a morphism may depend on the vertex. Write $\D_H(Q)$ and $\D_H^b(Q)$ for the unbounded and bounded strict derived categories. A nonzero object $Y$ is \emph{transitive} if $\End(Y)=\C\id_Y$. The free path category gives
\[
 \LH(\HH_Q)\simeq \Rep(Q,\LH(\hb)),\qquad
 \D_H(Q)\simeq\D\bigl(\Rep(Q,\LH(\hb))\bigr).
\]
The comparison is vertexwise. Projectivity of Hilbert stalks in $\LH(\hb)$ allows one to lift each arrow independently.

\begin{thm}\label{thm:intro-affine}
Let $Q$ be a finite acyclic quiver of extended Dynkin type. Then $\D_H^b(Q)$ contains a transitive object $Y$ with nonzero left cohomology in degrees $0$ and $1$. At some vertex the degree-zero left cohomology is an infinite-dimensional Hilbert stalk.
\end{thm}

If $\alpha_X$ is surjective at a sink, postcomposition by an injective compact operator $D$ of dense range gives
\[
 \End(X(D))\hookrightarrow\End(X),\qquad
 \ker(D\alpha_X)=\ker\alpha_X .
\]
Thus the modification preserves transitivity and the kernel. Reflection puts $\ker\alpha_X$ in degree zero and the nonclosed-range cokernel in degree one. The proof of \thmref{thm:intro-affine} uses the representations of Enomoto and Watatani as input.

The oriented cycle gives a different result. Every bounded transitive object on the two-vertex cycle is a shift of a finite-dimensional representation. For each $m\ge3$ the cycle $C_m$ admits a full-support bounded transitive object with zero monodromy and nonzero cohomology in degrees $0$ and $1$. We construct two compact injections with the same singular values whose ranges form a transitive pair (\thmref{thm:pair}). The quotient by one range in the left heart gives the third vertex of the cycle (\corref{cor:three-cycle-exists}). A second construction uses a Hilbert representation of $A_5$ built from Longstaff's operator ranges \cite[Example 2.4]{LongstaffRanges}. For the underlying infinite Dynkin graphs, the vector-space comparison is the interval and decomposition theory of Gallup and Sawin \cite{GallupSawin,GallupSawinLoc}. A calculation with the vertex-and-arrow Hom complex controls the additional endomorphisms when the endpoints are identified. The same $A_5$ representation gives a transitive object with two degrees at one vertex for every orientation of $A_\infty$, $A_\infty^\infty$ and $D_\infty$. See \thmref{thm:two-cycle}, \thmref{thm:pure-infinite-Dynkin} and \thmref{thm:long-cycle-counterexample}.

\smallskip
\noindent\textbf{Almost split morphisms.}
A quiver is strongly locally finite if it is locally finite and the set of paths between any two vertices is finite. For such a quiver write $\rep^+(Q)$ for the finitely presented complex representations.

\begin{thm}\label{thm:intro-AR}
Let $Q$ be strongly locally finite. The classical embedding induces a fully faithful triangle functor
\[
 \D^b(\rep^+(Q))\longrightarrow\D_H(Q)
\]
with image in $\D_H^b(Q)$ and compatible with sink and source reflection. No nonzero object in its image is the target of a right almost split morphism in $\D_H^b(Q)$ or $\D_H(Q)$.
\end{thm}

For a classical object $T$ and a nonzero $\delta:T\to W$, we construct a bounded complex $Z$ and a morphism $f:Z\to T$ with no right inverse and with $\delta f\ne0$. The construction uses a compact diagonal whose coefficients are chosen from distances to the images of bounded balls. It allows $W$ to be unbounded.

Let $P$ be a finite projective representative of the last term of a classical almost split triangle. In a full triangulated subcategory containing the classical image, the right almost split property persists precisely when the differentials of $\operatorname{Hom}^\bullet(P,Z)$ have closed range for every $Z$ in the subcategory. Requiring finite-dimensional cohomology for all these tests defines a preserving thick subcategory $\mathcal U_Q$.

\smallskip
\noindent\textbf{Maximality.}
By \thmref{thm:classification}, a proper preserving thick enlargement of $\mathcal U_Q$ exists precisely when
\[
 q_Q(d)=\sum_v d_v^2-\sum_{a:u\to v}d_ud_v<0
 \quad\text{for some }d\in\N^{(Q_0)} .
\]
For finite Dynkin and acyclic Euclidean quivers, $\mathcal U_Q$ is the classical image and is the largest preserving thick subcategory (\thmref{thm:finite-Dynkin-maximal} and \thmref{thm:euclidean-max}). In the Euclidean case a compact self-extension excludes simultaneous infinite Hom and Ext spaces in a regular tube. An extending vertex then gives a semi-Fredholm pencil. For all orientations of $A_\infty$, $A_\infty^\infty$ and $D_\infty$, maximality follows from \corref{cor:infinite-dynkin-max}.

\smallskip
\noindent\textbf{The wild case.}
The proof of sufficiency starts with \prpref{prp:finite-rank-brick}. We seek an infinite-dimensional $X$ whose iterated self-extensions pass all closed-range tests and whose endomorphisms modulo finite rank are scalar. The three-arrow examples in \thmref{thm:wandering-rigidity} and \thmref{thm:explicit-fr-brick} show that neither condition implies the other.

For the construction one can pass directly from \prpref{prp:finite-rank-brick} to \lemref{lem:three-blocks}. We choose a direct sum $G$ of finite-dimensional representations using Gaussian matrices. The tests on $G$ remain closed under compact arrow perturbations and iterated self-extensions (\prpref{prp:compact-test-stability}). A dimension count for Jordan forms and Baire's theorem give a compact perturbation $X$ satisfying the second condition (\thmref{thm:wild-both}). Finally \lemref{lem:convex-test} transfers the tests to a finite convex subquiver.

\smallskip
\noindent\textbf{Organisation.}
Section~\ref{sec:exact} describes the left heart and the bounded derived Hom complex. Sections~\ref{sec:reflection}--\ref{sec:AR} construct the reflections and prove the two theorems above. Section~\ref{sec:ray} computes extensions on an inward ray, including classes that split on every finite restriction. Section~\ref{sec:defect} extends the four-subspace Fredholm defect of Enomoto and Watatani \cite[\S11]{EWfour} to a Grothendieck group. Section~\ref{sec:further} treats cycles, infinite Dynkin graphs and preservation of classical almost split morphisms. Section~\ref{sec:quasi-stalk} gives a strict short exact sequence of four-subspace representations on which the quasi-Fredholm defect fails to be additive. Section~\ref{sec:questions} proves the classification of preserving enlargements.

\section*{Acknowledgments}
The author used ChatGPT GPT-6.3 Astra to assist with manuscript drafting, revision, and mathematical computations. The author is responsible for the mathematical content of the paper.
This work is supported by the Beijing Natural Science Foundation (Grant Nos. 1262017, 1252011).

\section{The exact category and its left heart}\label{sec:exact}

We recall the notions of strictness and strict exactness used throughout the paper \cite[Sections 1.1--1.2]{Schneiders}.

\begin{defn}\label{def:quasi-abelian}
Let $\mathcal E$ be an additive category with kernels and cokernels. For a morphism $u:X\to Y$, set
\[
 \Coim u=\Coker(\Ker u\to X),\qquad
 \operatorname{Im}u=\Ker(Y\to\Coker u).
\]
The morphism $u$ is \emph{strict} if the canonical map $\Coim u\to\operatorname{Im}u$ is an isomorphism. The category $\mathcal E$ is \emph{quasi-abelian} if the pushout of any strict monomorphism along any morphism is a strict monomorphism, and the pullback of any strict epimorphism along any morphism is a strict epimorphism. Its canonical exact structure consists of the kernel--cokernel pairs: a sequence $0\to A\xrightarrow{i}B\xrightarrow{p}C\to0$ is strictly exact if $i$ is a kernel of $p$ and $p$ is a cokernel of $i$.
\end{defn}

\begin{defn}\label{def:strict-derived}
Let $\mathcal E$ be quasi-abelian. A cochain complex $(X^\bullet,d)$ is \emph{strictly acyclic} if, for every $n\in\Z$, the map $\Coim d^{n-1}\to\Ker d^n$ induced by $d^{n-1}$ is an isomorphism. A chain map $s:X^\bullet\to Y^\bullet$ is a \emph{strict quasi-isomorphism} if $\Cone(s)$ is strictly acyclic.

Write $\K(\mathcal E)$ for the homotopy category of cochain complexes and $\operatorname{Ac}_{\mathrm{str}}(\mathcal E)$ for its full subcategory of strictly acyclic complexes. The \emph{strict derived category} and its bounded version are the Verdier quotients
\[
 \dstr(\mathcal E)=\K(\mathcal E)/\operatorname{Ac}_{\mathrm{str}}(\mathcal E),
 \qquad
 \dstr^b(\mathcal E)=\K^b(\mathcal E)/\operatorname{Ac}_{\mathrm{str}}^b(\mathcal E),
\]
where the superscript $b$ restricts both categories to bounded complexes. Equivalently, each quotient is obtained by inverting the strict quasi-isomorphisms in the respective homotopy category.
\end{defn}

Let $Q=(Q_0,Q_1,s,t)$ be a small quiver. A representation $X$ consists of spaces $X_x$ and bounded operators $X_a:X_{s(a)}\to X_{t(a)}$. We use cochain complexes with $X[1]^i=X^{i+1}$. For a bounded operator $u:H\to K$, write $B(H,K)$ for the space of bounded maps, $\ker u$ for its closed kernel, and $\operatorname{ran} u$ for its actual range. Its cokernel in $\hb$ is $K/\overline{\operatorname{ran}u}$. The canonical map from the coimage to the categorical image of $u$ is an isomorphism exactly when $\operatorname{ran}u$ is closed. In particular $\HH_Q$ is not abelian for a nonempty quiver. The diagonal operator $De_n=n^{-1}e_n$ on $\ell^2(\N)$, supported at one vertex with zero arrow maps, is a monomorphism and an epimorphism with nonclosed range.

\begin{prp}\label{prp:exact}
The category $\HH_Q$ is quasi-abelian. Its strictly exact sequences are the short sequences splitting at every vertex. A complex is strictly acyclic if and only if its evaluation at each vertex is contractible as a complex of Hilbert spaces.
\end{prp}

\begin{proof}
In $\hb$, strict monomorphisms and epimorphisms split by orthogonal complementation. Pushout preserves split monomorphisms and pullback preserves split epimorphisms. Both constructions, as well as kernels and cokernels, are vertexwise in $\HH_Q$. This gives quasi-abelianity and the asserted exact structure.

Fix $x$ and put $Z^i=\ker d_x^i$. Strict acyclicity at $x$ means $\operatorname{ran}d_x^{i-1}=Z^i$ for all $i$. Then
\[
 X_x^i=Z^i\oplus(Z^i)^\perp,\qquad
 d_x^{i-1}|_{(Z^{i-1})^\perp}:(Z^{i-1})^\perp\xrightarrow{\sim} Z^i.
\]
Its bounded inverse composed with the projection onto $Z^i$ gives $h^i$ with $d_x^{i-1}h^i+h^{i+1}d_x^i=1$. Conversely this identity gives $z=d_x^{i-1}h^iz$ for every $z\in Z^i$.
\end{proof}

Thus the morphisms inverted in $\D_H(Q)=\dstr(\HH_Q)$, and in its bounded version $\D_H^b(Q)$, are precisely the chain maps that are homotopy equivalences at every vertex. We use the canonical left $t$-structure from \cite[Section 1.2]{Schneiders}. Its left cohomology in degree $i$ is denoted by $\hl{i}$. The stalk embedding $\HH_Q\to\LH(\HH_Q)$ is fully faithful and exact.

\begin{prp}\label{prp:heart}
Put $\A=\LH(\hb)$ and $\B_Q=\Rep(Q,\A)$. The vertexwise inclusion $\HH_Q\to\B_Q$ induces an equivalence $\LH(\HH_Q)\simeq\B_Q$ and triangle equivalences
\[
 \D_H(Q)\simeq\D(\B_Q),\qquad
 \D_H^b(Q)\simeq\D^b(\B_Q).
\]
These equivalences identify the left $t$-structure with the standard $t$-structure.
\end{prp}

\begin{proof}
Write $J:\hb\to\A$ for the stalk embedding. Every object $M$ of $\A$ is represented by a bounded injective map $H_1\to H_0$ placed in degrees $-1,0$. It admits the exact sequence
\(
 0\to JH_1\to JH_0\to M\to0.
\)
The objects $JH$ are projective. In fact,
\(
 \Ext^1_{\A}(JH,M)
\)
is computed in $\D^b(\A)\simeq\dstr^b(\hb)=\K^b(\hb)$. The last equality holds because strict sequences of Hilbert spaces split. There is no nonzero degree-zero chain map from $H[0]$ to the displayed representative of $M[1]$.

For a representation $M$ in $\A$, choose epimorphisms $p_x:JH_x\to M_x$. For each arrow $a$, projectivity gives a lift of $M_ap_{s(a)}$ through $p_{t(a)}$. The lifts determine a representation $H$ since the path category is free. The map $JH\to M$ is a vertexwise epimorphism. Its kernel belongs to the image because the image of $J$ is closed under subobjects by \cite[Proposition 1.2.29]{Schneiders}. Full faithfulness also follows vertexwise. The left-heart comparison in \cite[Proposition 1.2.36]{Schneiders} now applies, and the derived comparisons follow from \cite[Proposition 1.2.32]{Schneiders}.
\end{proof}

The description of $\A$ also identifies it with Farber's abelian extension of $\hb$
\cite[\S\S1.3--1.4]{Farber}. In the arrow presentation, an arbitrary bounded operator is represented by its restriction to the orthogonal complement of its kernel. For injective presentations $u:H_1\to H_0$ and $v:K_1\to K_0$, a morphism is represented by a bounded $b:H_0\to K_0$ for which $bu=va$ for some bounded $a:H_1\to K_1$. Its class is zero exactly when $b=vh$ for a bounded $h:H_0\to K_1$. These are the chain-map and null-homotopy conditions in $\K^b(\hb)$. Under this identification Farber's projective objects are the stalks $JH$.

For $X,Y\in\HH_Q$, set
\[
 C_Q^0(X,Y)=\prod_{x\in Q_0}B(X_x,Y_x),\qquad
 C_Q^1(X,Y)=\prod_{a\in Q_1}B(X_{s(a)},Y_{t(a)}).
\]
These are products of complex vector spaces. We write $C_Q^\bullet(X,Y)$ for the complex in degrees $0$ and $1$ with differential
\begin{equation}\label{eq:derivation}
 (\delta f)_a=Y_a f_{s(a)}-f_{t(a)}X_a.
\end{equation}

\begin{prp}\label{prp:ext}
For $X,Y\in\HH_Q$, there are natural isomorphisms
\[
 \HHom_{\D_H(Q)}(X,Y[n])\simeq
 \begin{cases}
 H^n(C_Q^\bullet(X,Y)),&n=0,1,\\
 0,&n\notin\{0,1\}.
 \end{cases}
\]
The same formula holds in $\D_H^b(Q)$.
\end{prp}

\begin{proof}
After splitting a strict extension $0\to Y\to E\to X\to0$ at each vertex, we can write the arrow of $E$ as
\[
 E_a=\begin{pmatrix}Y_a&b_a\\0&X_a\end{pmatrix}.
\]
Each choice of the family $(b_a)_{a\in Q_1}$ defines an extension. A change of splitting changes the family by a coboundary as in \eqref{eq:derivation}. The kernel of $\delta$ is the space of morphisms of representations.

Let $i:K\to L$ be an admissible monomorphism. For each $x$ choose a bounded retraction $r_x:L_x\to K_x$. An arrow family $b_a:K_{s(a)}\to Y_{t(a)}$ extends to the family $b_a r_{s(a)}$ on $L$. Thus $i^*:\Ext^1_{\HH_Q}(L,Y)\to\Ext^1_{\HH_Q}(K,Y)$ is surjective. Every two-fold Yoneda extension factors through the inclusion of the intermediate kernel. It vanishes by the preceding surjectivity and the long exact extension sequence. Cutting a longer extension into one-fold extensions proves vanishing in all higher degrees. For an exact category, Yoneda extensions identify with morphisms between stalks in the bounded derived category (see \cite[Section 2]{VolkovWitherspoon}). The comparison in \prpref{prp:heart} gives the same identifications in the unbounded category. Negative degrees vanish because stalks lie in the left heart.
\end{proof}

\subsection{The derived arrow complex}

For bounded Hilbert complexes $X,Y$ on $Q$, let
\[
 V_Q(X,Y)=\prod_{x\in Q_0}\HHom^\bullet(X_x,Y_x),
 \qquad
 W_Q(X,Y)=\prod_{a\in Q_1}\HHom^\bullet(X_{s(a)},Y_{t(a)}).
\]
The differential on an internal Hom complex is $du=d_Yu-(-1)^{|u|}u d_X$. Put
\[
 (\partial f)_a=f_{t(a)}X_a-Y_af_{s(a)},\qquad
 L_Q(X,Y)=\Fib(\partial:V_Q(X,Y)\to W_Q(X,Y)).
\]

\begin{lem}\label{lem:derived-arrow-complex}
For bounded complexes $X,Y$ there are natural isomorphisms
\[
 \HHom_{\D_H^b(Q)}(X,Y[n])\simeq H^n L_Q(X,Y)
 \quad(n\in\Z).
\]
For a subquiver with the same vertices, the restriction map corresponds to projection onto its arrow factors.
\end{lem}

\begin{proof}
In degree zero a cocycle is a family of chain maps $f$ and arrow homotopies $h$, with $dh=\partial f$. Two such pairs represent the same class precisely when their difference is $(du,\partial u-dv)$, with $u$ of degree $-1$ and $v$ of degree $-2$. These classes form a category. On degree-zero cocycles composition is
\[
 (g,k)(f,h)=(gf,(g_{t(a)}h_a+k_a f_{s(a)})_a).
\]
The Hom differential and the identity
$\partial(gf)_a=g_{t(a)}(\partial f)_a+(\partial g)_a f_{s(a)}$
show that composition respects the given boundaries. In particular a strict chain map $f$ gives the cocycle $(f,0)$, and a strict chain homotopy gives a boundary.

Projection to the diagram in $\K^b(\hb)$ is full: when the components of $f$ commute with the arrows up to homotopy, the homotopies can be chosen separately. Its kernel is a square-zero ideal. Indeed, a pair in the kernel can be replaced by one with first component zero by subtracting $(du,\partial u)$, and two pairs with first component zero have zero composite. It follows that a chain map which is a homotopy equivalence at each vertex is invertible in this category. Thus the construction defines a natural comparison from $\D_H^b(Q)$. Its shifted versions give the stated maps in all degrees. On both sides cone triangles of strict chain maps give long exact sequences in either variable: for $L_Q$ this follows by writing $L_Q(X,\Cone g)$, or $L_Q(\Cone g,Y)$, as the corresponding cone of total Hom complexes, using the usual shift sign.

For stalks the comparison in degree zero is the ordinary map on morphisms. In degree one it is the isomorphism of \prpref{prp:ext}, up to the uniform choice of sign for the connecting morphism. In fact, split a strict extension at all vertices and represent its boundary by the roof
\[
 X\ \longleftarrow\ \Cone(Y\to E)\ \longrightarrow\ Y[1].
\]
The left map has a vertexwise section given by the $X$ component of $E$. Its arrow homotopies are given, up to sign, by the off-diagonal entries of the arrows of $E$. The right map of the roof takes these homotopies to the same arrow family, giving precisely the class of the extension in $H^1 L_Q(X,Y)$. Both sides vanish in the other degrees for stalks. Brutal truncation triangles and the long exact sequences first in one variable and then in the other prove the comparison for all bounded complexes. Every formula commutes with projection to the chosen arrow factors.
\end{proof}

\begin{cor}\label{cor:zero-arrow}
Let $P$ be obtained from $Q$ by deleting a single arrow $a:u\to v$. For bounded complexes $X,Y$ on $P$, denote their extensions with zero on $a$ by $\bar X,\bar Y$. There is a natural splitting
\[
 \HHom_{\D_H^b(Q)}(\bar X,\bar Y)
 \simeq
 \HHom_{\D_H^b(P)}(X,Y)
 \oplus \HHom_{\K^b(\hb)}(X_u,Y_v[-1]).
\]
If $X_u$ is a Hilbert stalk in degree zero and $X_v$ is represented by a complex concentrated in degrees at least zero, restriction identifies the endomorphism algebras of $\bar X$ and $X$.
\end{cor}

\begin{proof}
The component $\partial_a$ is zero, and the term it contributes to $L_Q$ is $\HHom^\bullet(X_u,Y_v)[-1]$. The first assertion follows from \lemref{lem:derived-arrow-complex}. Under the hypotheses of the second assertion there is no nonzero chain map from $X_u$ to $X_v[-1]$, and restriction preserves the products of endomorphisms.
\end{proof}

\begin{cor}\label{cor:full}
If $Q'$ is a full subquiver of $Q$, then extension by zero induces a fully faithful triangle functor $\D_H^b(Q')\to\D_H^b(Q)$.
\end{cor}

\begin{proof}
Write $e$ for extension by zero. Since $Q'$ is full, every arrow outside $Q'$ has an endpoint outside $Q'$. Hence
\[
 L_Q(eX,eY)=L_{Q'}(X,Y).
\]
The functor $e$ is vertexwise exact. Taking $H^0$ and applying \lemref{lem:derived-arrow-complex} gives full faithfulness.
\end{proof}

\begin{prp}\label{prp:global}
The abelian category $\B_Q$ has Yoneda global dimension at most two. If $Q$ is strongly locally finite and has an arrow, then this dimension is two.
\end{prp}

\begin{proof}
The proof of \prpref{prp:heart} gives every $M\in\B_Q$ a resolution $0\to X_1\to X_0\to M\to0$ with $X_i\in\HH_Q$. By \prpref{prp:ext}, all $\Ext^{\ge2}_{\B_Q}(X,Y)$ vanish for $X,Y\in\HH_Q$. Resolving the second variable first shows that $\Ext^{\ge2}_{\B_Q}(X,M)=0$ for all $X\in\HH_Q$ and all $M\in\B_Q$. Resolving the first variable then gives vanishing in degrees at least three.

To prove equality, write $P_x(U)$ for the representation with value $\bigoplus_{p:x\rightsquigarrow z}U$ at $z$, for $U\in\A$. Write $S_x(U)$ for $U$ supported at $x$. For an arrow $x\to y$ we have $x\ne y$ since $Q$ is path-finite. Decomposition by the first arrow gives
\[
 0\longrightarrow \bigoplus_{a:x\to z}P_z(U)
 \longrightarrow P_x(U)\longrightarrow S_x(U)\longrightarrow0.
\]
The exact functor $P_z$ is left adjoint to evaluation at $z$ and sends projective objects of $\A$ to projective objects of $\B_Q$. The associated long exact sequence yields
\[
 \Ext^2_{\B_Q}(S_x(U),S_y(V))
 \simeq \bigoplus_{a:x\to y}\Ext^1_{\A}(U,V).
\]
Take $H=\ell^2(\N)$, let $De_n=n^{-1}e_n$, and take $U=[H\xrightarrow D H]$ in degrees $-1,0$ and $V=JH$. Then $\Ext^1_{\A}(U,JH)=B(H,H)/\{BD:B\in B(H,H)\}$. The class of the identity is nonzero since $D$ is not bounded below.
\end{proof}

\section{Reflection and finitely presented representations}\label{sec:reflection}

Let $v$ be a sink with finitely many incoming arrows. Denote by $Q'$ the quiver obtained by reversing them. For a complex $X$ of $Q$-representations put
\[
 A_X=\bigoplus_{a:u\to v}X_u,qquad
 \alpha_X=(X_a)_a:A_X\to X_v .
\]
For a complex $Y$ of $Q'$-representations, the reversed arrows give
\[
 \beta_Y:Y_v\to A_Y=\bigoplus_{a:u\to v}Y_u .
\]
For a chain map $h:A\to B$ we use the cone $\Cone(h)^n=B^n\oplus A^{n+1}$ with differential $(b,a)\mapsto(d_B b+ha,-d_Aa)$. We identify $\Fib(h)=\Cone(h)[-1]$ with the complex $A^n\oplus B^{n-1}$ having differential $(a,b)\mapsto(d_A a,ha-d_B b)$.

\begin{thm}\label{thm:reflect}
Replacing $X_v$ by $\Fib(\alpha_X)$ and using the projections to the summands of $A_X$ on the reversed arrows gives a triangle equivalence
\[
 R_v^+:\D_H(Q)\longrightarrow \D_H(Q').
\]
Its inverse $R_v^-$ replaces $Y_v$ by $\Cone(\beta_Y)$ and uses the inclusions from $A_Y$. Both functors restrict to the bounded derived categories.
\end{thm}

\begin{proof}
The constructions on complexes are functorial for commuting squares. They descend to the homotopy categories by applying a chain homotopy to each column, with the shift sign on the shifted column. They commute with mapping cones up to the natural isomorphism obtained by interchanging the two cone directions and changing the sign on the doubly shifted summand. Thus they are triangle functors on the homotopy categories. They send vertexwise contractible complexes to vertexwise contractible complexes because finite sums and cones of contractible complexes are contractible. Hence they descend to the strict derived categories.

For $h:A\to B$ and the projection $p:\Fib(h)\to A$, the natural map $\Cone(p)\to B$ sends $(a,a',b)$ to $ha+b$. Its kernel is the cone of $\id_A$, and this map agrees with $h$ on the included copy of $A$. For $g:B\to A$ and the inclusion $i:A\to\Cone(g)$, the natural map $B\to\Fib(i)$ sends $b$ to $(gb,0,b)$. Its cokernel is a shift of the cone of $\id_A$, and its composite with the projection to $A$ is $g$. In each case the comparison is a homotopy equivalence of Hilbert complexes. Compatibility with the included or projected copies of $A$ verifies the arrow identities at $v$. Away from $v$ the comparisons are identities. By \prpref{prp:exact} the comparisons become isomorphisms in the derived categories. The construction changes a bounded range of degrees by at most one.
\end{proof}

\begin{cor}\label{cor:EW}
For a Hilbert stalk representation $X$ and the kernel reflection $\Phi_v^+$ of \cite{EWquiver},
\[
 \hl0(R_v^+X)=J(\Phi_v^+X),\qquad
 \hl1(R_v^+X)=S_v(\Coker_{\A}(J\alpha_X)),\qquad
 \hl i(R_v^+X)=0\quad(i\ne0,1),
\]
where $S_v(M)$ denotes the representation supported at $v$ with value $M$.
\end{cor}

\begin{proof}
At $v$ the reflected complex is $[A_X\xrightarrow{\alpha_X}X_v]$ in degrees $0,1$. At the other vertices it is $X$ in degree zero. Apply \prpref{prp:heart}, in which kernels and cokernels of representations are computed at the vertices.
\end{proof}

If $\alpha_X$ is surjective, the reflected complex is strictly quasi-isomorphic to the kernel reflection in degree zero. If $\operatorname{ran}\alpha_X$ is dense and nonclosed, the cokernel in Corollary~\ref{cor:EW} is the nonzero left-heart object represented by $[(\ker\alpha_X)^\perp\to X_v]$. A strict stalk embedding preserves indecomposability since all idempotents of a Hilbert representation split vertexwise. The equivalence in \thmref{thm:reflect} preserves endomorphism rings, hence also transitivity and indecomposability. These conclusions apply to the explicit representations of \cite{EWquiver,EWstrong,EWunbounded} and to closed-operator graphs with their graph Hilbert norms. On a graph Hilbert space both coordinate maps are bounded.

\begin{prp}\label{prp:classical}
Let $Q$ be strongly locally finite. Giving the finite-dimensional vertex spaces Hilbert norms induces a fully faithful triangle functor
\[
 \iota_Q:\D^b(\rep^+(Q))\longrightarrow\D_H(Q)
\]
with image in $\D_H^b(Q)$. For a sink reflection, $R_v^+$ takes this essential image onto the analogous essential image for $Q'$.
\end{prp}

\begin{proof}
Finite-dimensional spaces admit equivalent Hilbert norms, and all linear maps between them are bounded. Equipping a locally finite-dimensional representation with such norms gives a fully faithful functor, independent of the choices up to natural isomorphism. It is exact because exact sequences split at each vertex.

For $H\in\hb$, put $P_x(H)_z=\bigoplus_{p:x\rightsquigarrow z}H$ with the evident path inclusions. All these sums are finite. The adjunction
\[
 \HHom_{\HH_Q}(P_x(H),X)\simeq B(H,X_x)
\]
shows that $P_x(H)$ is projective for the strict exact structure. Classical path projectives are the $P_x(\C)$. By \cite[Propositions 1.15 and 1.16]{BLP}, bounded complexes in $\rep^+(Q)$ admit bounded representatives by finite sums of these projectives. Bounded complexes of strict projectives compute maps into every complex by homotopy classes, including in the unbounded strict derived category. This follows by applying $\HHom$ from each projective term to strictly acyclic complexes and using a finite filtration. The same bounded projective complexes therefore compute maps in both categories.

The reversed quiver $Q'$ is also strongly locally finite. If $x\ne v$, every path from $x$ into $v$ has a unique last arrow. Thus the row map of $P_x^Q(\C)$ at $v$ is an isomorphism, and $R_v^+P_x^Q(\C)\simeq P_x^{Q'}(\C)$. The vertex $v$ is a source of $Q'$, so paths starting at $x\ne v$ never pass through $v$. For $x=v$ the reflection gives $S_v^{Q'}(\C)[-1]$. The standard sequence
\[
 0\longrightarrow\bigoplus_{a:u\to v}P_u^{Q'}(\C)\longrightarrow
 P_v^{Q'}(\C)\longrightarrow S_v^{Q'}(\C)\longrightarrow0
\]
has finitely many summands. It shows both that the simple belongs to the classical subcategory and that its image together with the other projectives generates that subcategory. Hence the reflection identifies the two classical images.
\end{proof}

\subsection{APR and BB tilting with Hilbert coefficients}\label{sec:hilbert-tilting}

Suppose that $Q$ is finite and acyclic. Write $A=\C Q$, use left modules, and put $H=\ell^2(\N)$. For a bounded complex $T$ of finitely generated projective $A$-modules, let $T_H=T\widehat\otimes_{\C}H$ be its vertexwise Hilbert tensor product.

\begin{prp}\label{prp:hilbert-tilting}
If $T$ is a tilting complex for $A$, then
\[
 \HHom_{\D_H^b(Q)}(T_H,T_H[n])=0\quad(n\ne0),
 \qquad \operatorname{thick}(T_H)=\D_H^b(Q).
\]
\end{prp}

\begin{proof}
The path projective adjunction gives an isomorphism of Hom complexes
\[
 \HHom^\bullet_{\HH_Q}(T_H,T_H)
 \simeq\HHom^\bullet_A(T,T)\otimes_{\C}B(H,H).
\]
The terms of $T_H$ are strictly projective, so taking cohomology gives the vanishing. Since $A\in\operatorname{thick}(T)$, tensoring gives $\bigoplus_v P_v(H)\in\operatorname{thick}(T_H)$. For $X\in\HH_Q$, the path presentation
\[
 0\longrightarrow\bigoplus_{a:u\to v}P_v(X_u)
 \longrightarrow\bigoplus_u P_u(X_u)\longrightarrow X\longrightarrow0
\]
is split at each vertex. The first map sends a vector in the summand indexed by $(a,p)$ to the difference of its copy at $pa$ and its image under $X_a$ at $p$. Exactness follows by reduction of path length. Each $X_u$ is a summand of $H$, so $X\in\operatorname{thick}(T_H)$. Finite truncations give the assertion for bounded complexes.
\end{proof}

At a nonisolated sink $v$, write $P_u=P_u(\C)$ and let $d_v:P_v\to\bigoplus_{a:u\to v}P_u$ be induced by the incoming arrows. The APR module replaces $P_v$ by $\tau^{-1}S_v\simeq\Cone(d_v)$ in the derived category \cite{APR}. Its Hilbert amplification replaces $P_v(H)$ by $\Cone(d_v\widehat\otimes\id_H)$. For a Hilbert complex $X$, the adjunction gives
\[
 \HHom^\bullet_{\HH_Q}(\Cone(d_v),X)
 \simeq\Fib\left(\bigoplus_{a:u\to v}X_u\xrightarrow{\alpha_X}X_v\right).
\]
The inclusions into the cone give the reversed arrows. This recovers the sink formula of \thmref{thm:reflect}, whose inverse is the source reflection.

\begin{exm}\label{exm:hilbert-bb}
For $Q=(1\to2\to3)$, the almost split sequence $0\to S_2\to I_2\to S_1\to0$ gives the BB module $T=P_1\oplus S_1\oplus P_3$ at $S_2$ \cite[\S4]{HuXi}. The two maps $P_3\to P_1\to S_1$ span the off-diagonal Hom spaces and have zero composite. Thus
\[
 \End_A(T)^{\mathrm{op}}
 \simeq \C(1'\xrightarrow{\alpha}2'\xrightarrow{\beta}3')/(\beta\alpha).
\]
The resolution $0\to P_2\to P_1\to S_1\to0$ gives the fiber at $1'$. In a stable $\infty$-category, a chain $X_1\to X_2\to X_3$ gives the coherent square
\[
 \begin{CD}
 \Fib(X_1\to X_2) @>>> X_1\\
 @VVV @VVV\\
 0 @>>> X_3 .
 \end{CD}
\]
The pushout of its upper and left arrows recovers $X_2$ and its map to $X_3$. The pullback and pushout constructions are inverse since the intervening square is bicartesian.
\end{exm}

\section{Transitive objects of extended Dynkin type}\label{sec:affine}

We first describe how to alter the range of the sum map at one sink while controlling the endomorphism algebra.

\begin{lem}\label{lem:compactification}
Let $v$ be a sink of finite in-degree, let $X\in\HH_Q$, and suppose that $\alpha_X:A_X\to X_v$ is surjective. Let $D:X_v\to X_v$ be a bounded injective operator of dense range. Define $X(D)$ by replacing each incoming arrow $X_a$ by $DX_a$. There is an injective homomorphism of unital algebras
\[
 \End(X(D))\longrightarrow\End(X).
\]
In particular, if $X$ is transitive, then so is $X(D)$. If $X_v$ is infinite-dimensional, $D$ may be chosen compact with nonclosed range.
\end{lem}

\begin{proof}
For $T\in\End(X(D))$ set $T_A=\bigoplus_{a:u\to v}T_u$. Then
\[
 T_vD\alpha_X=D\alpha_XT_A,\quad \ker D=0
 \quad\Longrightarrow\quad T_A(\ker\alpha_X)\subseteq\ker\alpha_X .
\]
Transport the induced operator on $A_X/\ker\alpha_X\simeq X_v$ to $T'_v$. Surjectivity of $\alpha_X$ gives
$T'_v\alpha_X=\alpha_XT_A$ and $DT'_v=T_vD$.
Replacing $T_v$ by $T'_v$ defines a unital algebra map into $\End(X)$. In its kernel $T_vD=0$, hence $T_v=0$ by density. All other components already vanish. In infinite dimension take $De_n=n^{-1}e_n$.
\end{proof}

\begin{lem}\label{lem:tree}
Let $G$ be a finite tree with a fixed vertex $o$. Any two orientations of $G$ are related by a finite sequence of source and sink reflections at vertices different from $o$.
\end{lem}

\begin{proof}
Let $h,h'$ be the height functions of the two orientations, normalized at $o$ and increasing by one along each arrow. Since $G$ is a tree, $h(x)\equiv h'(x)\pmod2$. Choose $x$ minimizing $h(x)$ on $\{h<h'\}$. An arrow $y\to x$ would give
\[
 h(y)=h(x)-1<h'(x)-1\le h'(y),
\]
contrary to minimality. Thus $x$ is a source. Dually, a maximizer of $h$ on $\{h>h'\}$ is a sink. Either reflection fixes $o$, changes $h(x)$ by two towards $h'(x)$ and decreases $\sum_y|h(y)-h'(y)|$ by two.
\end{proof}

\begin{proof}[Proof of Theorem~\ref{thm:intro-affine}]
First suppose that the graph is $\widetilde A_n$ with $n\ge1$. Choose a source $v$ of the desired acyclic orientation and reverse the arrows at $v$ so that it is a sink. Enomoto and Watatani construct a transitive representation on this orientation with an infinite-dimensional Hilbert space at every vertex. For $n=1$ use the Kronecker construction in \cite[Theorem 3.8]{EWstrong}. For $n>1$ use \cite[Theorem 4.1]{EWunbounded}, which assigns the same space to every vertex and uses two nonidentity arrows.

The row operator at $v$ has dense range. Indeed, the orthogonal complement of its closed range gives a direct summand supported at $v$, whereas the representation is indecomposable and is nonzero at another vertex. If the range is already nonclosed, retain this representation. If it is closed, it is all of $X_v$ and we use \lemref{lem:compactification} with a compact diagonal operator. In either case the resulting representation is transitive and the row has dense nonclosed range. Reflect at $v$ using \thmref{thm:reflect}. At $v$, the degree-one left cohomology is nonzero by \prpref{prp:heart}, because the row is non-strict. At every other vertex the degree-zero cohomology is the original infinite-dimensional space. By \thmref{thm:reflect} the endomorphism algebra remains $\C$.

For $\widetilde D_n$ and $\widetilde E_n$, we use a starting orientation and a sink $o$ at which the row map is surjective and has infinite-dimensional kernel. We record how these conditions follow from the representations in \cite[Lemmas 4.11--4.14]{EWunbounded}. In $\widetilde D_n$, take the vertex numbered $5$ in Lemma 4.11 and direct the chain of identity arrows toward it. Reversing an identity arrow leaves the endomorphism equations unchanged. The first two coordinate subspaces span the full space at vertex $5$. For $n>4$ the identity arrow from the chain then gives an infinite-dimensional kernel of the row map. For $n=4$ an additional diagonal subspace maps to vertex $5$ and gives the same conclusion. In $\widetilde E_n$ take the center $0$. In each of Lemmas 4.12--4.14 the subspaces labeled $H_1$ and $H_{1'}$ sum to $H_0$ and have infinite-dimensional intersection. Their sum and intersection give the required surjectivity and kernel.

Apply \lemref{lem:compactification} at $o$, using an injective diagonal compact operator of dense range. Its injectivity preserves the kernel of the row. After reflection at $o$, the left cohomology in degrees $0$ and $1$ is nonzero at $o$, and the degree-zero space there is infinite-dimensional. Use \lemref{lem:tree} to reach the desired orientation without reflecting at $o$ again. All these subsequent reflections leave the complex at $o$ unchanged, and all preserve the scalar endomorphism algebra. The resulting object is bounded since only finitely many reflections are used. Its degree-zero and degree-one left cohomology at $o$ are the two objects computed before this transport.
\end{proof}

\begin{cor}\label{cor:infinite-affine}
Suppose a small quiver $Q$ contains a full finite subquiver with underlying extended Dynkin graph and acyclic orientation. Then $\D_H^b(Q)$ has a transitive object with nonzero left cohomology in at least two degrees.
\end{cor}

\begin{proof}
Apply Theorem~\ref{thm:intro-affine} to the subquiver and use extension by zero. Full faithfulness is \corref{cor:full}. Restriction to the subquiver is $t$-exact by the vertexwise description in \prpref{prp:heart}. Hence the nonzero cohomology on the subquiver persists.
\end{proof}

\begin{rmk}\label{rmk:nonexceptional}
The compact modification also produces nontrivial self-extensions. If the space $X_{s(a)}$ is infinite-dimensional for some incoming arrow $a$ and $D$ is compact as in \lemref{lem:compactification}, then the arrow component of every coboundary at $a$ is compact. Consequently \eqref{eq:derivation} gives a surjection
\[
 \Ext^1_{\HH_Q}(X(D),X(D))\longrightarrow
 B(X_{s(a)},X_v)/\mathcal K(X_{s(a)},X_v),
\]
where $\mathcal K(X_{s(a)},X_v)$ here denotes the compact operators. The quotient is nonzero, and the self-extension persists under reflection. Thus these transitive derived objects need not be exceptional.
\end{rmk}

\section{Almost split morphisms in the Hilbert derived category}\label{sec:AR}

Recall that a right almost split morphism $r:E\to T$ has no right inverse and every morphism $Z\to T$ with no right inverse factors through $r$. We use the following elementary lemma to obstruct such a factorization.

\begin{lem}\label{lem:small-diagonal}
Let $d:U\to V$ be a bounded operator between Hilbert spaces, and let $c\in V\setminus\operatorname{ran}d$. Put $H=\ell^2(\N)$ and let $\lambda:H\to\C$ be the bounded functional given by $\lambda(e_n)=1/n$. There is a compact positive diagonal operator $D$ on $H$, injective and with dense range, such that
\[
 c\lambda=dA+BD
\]
has no solution in bounded operators $A:H\to U$ and $B:H\to V$.
\end{lem}

\begin{proof}
Let $B_n=\{u:\|u\|\le n^2\}$. The set $d(B_n)$ is weakly compact, hence norm closed. Set
\[
 \varepsilon_n=\operatorname{dist}(c,d(B_n))>0,\qquad
 De_n=t_ne_n,\qquad t_n=\min\{1/n,\varepsilon_n/n^3\}.
\]
Then $D$ is positive, compact and injective with dense range. If $c\lambda=dA+BD$, evaluation at $ne_n$ gives, for $n>\max\{1,\|A\|,\|B\|\}$,
\[
 nAe_n\in B_n,\qquad
 \varepsilon_n\le\|c-d(nAe_n)\|
 \le nt_n\|B\|\le\varepsilon_n\|B\|/n^2<\varepsilon_n .
\]
\end{proof}

\begin{proof}[Proof of the almost split assertion of Theorem~\ref{thm:intro-AR}]
The embedding and its compatibility with reflection were proved in \prpref{prp:classical}. Let $r:E\to T$ be any morphism in $\D_H(Q)$ with no right inverse. Complete it to a triangle
\(
 E\xrightarrow r T\xrightarrow{\delta}W\to E[1].
\)
Then $\delta\ne0$ by the exact sequence obtained by applying $\HHom(T,-)$. We construct a map $f:Z\to T$ with no right inverse and $\delta f\ne0$.

Represent $T$ by a bounded complex $P$ of finite sums of path projectives $P_x(\C)$. For a Hilbert space $H$, the complex $P(H)$ is obtained by taking the Hilbert tensor product with $H$ at every vertex. Equivalently, replace the summands $P_x(\C)$ by $P_x(H)$ and tensor the differentials with $\id_H$. Each term of $P(H)$ is strictly projective. For $H=\ell^2(\N)$ take the functional $\lambda$ of \lemref{lem:small-diagonal}. For a compact positive diagonal injection $D$ to be chosen, form the triangle
\[
 Z\xrightarrow{p}P(H)\xrightarrow{D_*}P(H)\longrightarrow Z[1].
\]
Write $f=\lambda_*p$, using the induced chain map $\lambda_*:P(H)\to P\simeq T$. Path finiteness and the finite projective terms give
\[
 \HHom^\bullet_{\HH_Q}(P,P(H))\simeq
 \HHom^\bullet_{\HH_Q}(P,P)\otimes_{\C}H
\]
as complexes of vector spaces. Taking $H^0$ and applying $\HHom(T,-)$ to the triangle gives
\[
 \operatorname{im}\HHom(T,p)=\ker(\id_{\End(T)}\otimes D)=0.
\]
Thus $fg=\lambda_*pg=0$ for every $g:T\to Z$, whereas $\id_T\ne0$.

Choose a complex $W^\bullet$ representing $W$, and write $C^\bullet=\HHom^\bullet_{\HH_Q}(P,W^\bullet)$. Each $C^j$ is a finite sum of vertex Hilbert spaces because $P$ has finitely many nonzero terms, each a finite sum of path projectives. Its differential is bounded. Let $c\in C^0$ be a cycle representing $\delta$. It is not in the range of $d:C^{-1}\to C^0$. Apply \lemref{lem:small-diagonal} to $d,c$ to choose $D$. We have
\[
 \HHom^\bullet_{\HH_Q}(P(H),W^\bullet)\simeq B(H,C^\bullet)
\]
with differential given by postcomposition with the differential of $C^\bullet$. If $\delta f=0$, the exact sequence obtained by applying $\HHom(-,W)$ to the triangle for $Z$ shows that $\delta\lambda_*$ factors through $D_*$. By strict projectivity this means that $c\lambda=dA+BD$ for bounded $A:H\to C^{-1}$ and $B:H\to C^0$, with $d^0B=0$. This contradicts \lemref{lem:small-diagonal}. It follows that $f$ does not factor through $r$, so $r$ cannot be right almost split.

The test complex $Z$ is bounded because $P(H)$ is bounded. If the proposed morphism $r$ is in $\D_H^b(Q)$, the same triangle and the same test work there. This proves both assertions.
\end{proof}

\begin{cor}\label{cor:leftAR}
For a strongly locally finite $Q$, the dual embedding of the bounded derived category of finitely copresented representations of $Q$ has no nonzero object which is the source of a left almost split morphism in $\D_H^b(Q)$ or $\D_H(Q)$.
\end{cor}

\begin{proof}
Continuous linear duality on Hilbert spaces is an exact contravariant equivalence. Applied to the arrow maps and with reversal of cochain degrees, it exchanges the two Hilbert derived categories for $Q$ and $Q^{\mathrm{op}}$. It also exchanges the finite sums of classical path projectives with the finite sums of classical path injectives. Apply Theorem~\ref{thm:intro-AR} for $Q^{\mathrm{op}}$.
\end{proof}

\section{Extensions on an infinite ray}\label{sec:ray}

Let $Q$ be a countable locally finite quiver, and let $Q_1\subset Q_2\subset\cdots$ be a sequence of finite full subquivers exhausting $Q$. For $X,Y\in\HH_Q$, write $X_i,Y_i$ for their restrictions to $Q_i$.

\begin{prp}\label{prp:milnor}
There is a natural short exact sequence of complex vector spaces
\[
\begin{split}
 0\longrightarrow\varprojlim{}^1_i\HHom_{\HH_{Q_i}}(X_i,Y_i)
 &\longrightarrow\Ext^1_{\HH_Q}(X,Y)\\
 &\longrightarrow
 \varprojlim_i\Ext^1_{\HH_{Q_i}}(X_i,Y_i)
 \longrightarrow0.
\end{split}
\]
In particular, if all the spaces $X_x,Y_x$ are finite-dimensional, every extension that splits on all $Q_i$ splits on $Q$.
\end{prp}

\begin{proof}
Put $C_i=C_{Q_i}^\bullet(X_i,Y_i)$ and $\Delta(z)_i=z_i-r_i z_{i+1}$ for the restriction maps $r_i$. Coordinate projection makes $r_i$ degreewise surjective. Successive lifts $r_iz_{i+1}=z_i-b_i$ give
\[
 0\longrightarrow C_Q^\bullet(X,Y)\longrightarrow\prod_i C_i
 \xrightarrow{\Delta}\prod_i C_i\longrightarrow0.
\]
The cohomology sequence gives
$0\to\Coker H^0(\Delta)\to H^1(C_Q^\bullet)\to\Ker H^1(\Delta)\to0$.
Now use \prpref{prp:ext} and the kernel and cokernel descriptions of $\varprojlim$ and $\varprojlim{}^1$. For finite-dimensional vertex spaces the subspaces $\operatorname{im}(H^0 C_j\to H^0 C_i)$ stabilize for fixed $i$. Hence $\varprojlim{}^1_i H^0 C_i=0$ by Mittag--Leffler \cite[Section 3.5]{Weibel}.
\end{proof}

\begin{exm}\label{ex:ray}
Let $Q$ be the inward ray $0\leftarrow1\leftarrow2\leftarrow\cdots$. Define $X_n=\C$ with identity arrows, and $Y_n=H=\ell^2(\Z_{\ge0})$ with the unilateral shift $Se_j=e_{j+1}$. Then
\begin{equation}\label{eq:ray}
 \Ext^1_{\HH_Q}(X,Y)\simeq\C^{\Z_{\ge0}}/\ell^2(\Z_{\ge0}).
\end{equation}
Every class on the left restricts to zero on each finite subquiver.

To prove the formula, write an arrow family as $(b_n)_{n\ge0}$ with $b_n\in H$. Up to the sign in \eqref{eq:derivation}, the coboundary equations are $v_n-Sv_{n+1}=b_n$. Define a complex sequence by
\[
 c_k=\sum_{j=0}^k (b_j)_{k-j}\qquad(k\ge0).
\]
If the equations have a solution, telescoping shows that $c_k=(v_0)_k$. Conversely, if $c\in H$, then $c-\sum_{j<n}S^jb_j$ has its first $n$ coordinates zero. It therefore has a unique expression $S^nv_n$. Subtracting the expressions for two consecutive $n$ gives the required equations. The map to the quotient in \eqref{eq:ray} is surjective, since one can use $b_n=c_ne_0$ for an arbitrary complex sequence $c$. Its kernel consists exactly of the coboundaries. Over a finite segment, take the last vector $v_n$ to be zero and solve backwards. Any finite subquiver is contained in such a segment, proving the assertion.
\end{exm}

In \exmref{ex:ray} the extensions have explicit middle representations with arrow matrices
\[
 \begin{pmatrix}S&b_n\\0&1\end{pmatrix}.
\]
For example $b_n=e_0$ for every $n$ gives the class of the constant sequence $1$. A global section would give a vector in $H$ with every coordinate equal to one. The failure of finite restriction to detect the extension occurs even though the two diagonal arrow operators have closed ranges.

\section{The four-subspace defect}\label{sec:defect}

Let $Q$ have center $0$ and four leaves $1,\ldots,4$ with arrows from the leaves to $0$. A system of closed subspaces $(H;E_1,E_2,E_3,E_4)$ defines a representation with the inclusion maps $E_i\to H$. This assignment is fully faithful for bounded maps preserving the subspaces. In particular, the exotic examples of \cite{EWexotic} yield indecomposable stalk objects. Their failure to be isomorphic to stalks of closed operator systems under any permutation is preserved by full faithfulness. The analogous inclusions also model the two- and three-subspace diagrams in \cite{EWtwo,EWthree}.

For each pair $i<j$, let $F_{ij}:\D_H^b(Q)\to\dstr^b(\hb)$ be the pointwise construction
\[
 F_{ij}(X)=\Fib\bigl(X_i\oplus X_j\xrightarrow{(X_{i\to0},X_{j\to0})}X_0\bigr).
\]
It is a triangle functor by the same cone construction as in \thmref{thm:reflect}. For a subspace system in degree zero, its degree-zero left cohomology is $E_i\cap E_j$. Thus the intersection graph of \cite[Section 4]{EWexotic}, with an edge exactly when $E_i\cap E_j=0$, is recovered from the six degree-zero left cohomology objects. The degree-one left cohomology retains the failure of $E_i+E_j$ to be closed.

Let $\D_{\mathrm{fd}}^b(\hb)$ be the full subcategory of $\dstr^b(\hb)$ consisting of complexes homotopy equivalent to bounded complexes of finite-dimensional Hilbert spaces. This is a thick subcategory. Indeed, by the split exact structure the strict derived category is the homotopy category. The inclusion of bounded finite-dimensional complexes is fully faithful, and its image is closed under shifts, cones and direct summands. The last assertion follows since $\K^b(\fd)$ is equivalent to bounded graded finite-dimensional vector spaces and its idempotents split.

\begin{prp}\label{prp:defect}
The category
\[
 \mathcal T_{\mathrm F}=
 \bigcap_{1\le i<j\le4} F_{ij}^{-1}\bigl(\D_{\mathrm{fd}}^b(\hb)\bigr)
\]
is thick in $\D_H^b(Q)$. There is a homomorphism
\[
 \rho_{\mathrm{der}}:K_0(\mathcal T_{\mathrm F})\longrightarrow\tfrac13\Z,
 \qquad
 [X]\longmapsto \tfrac13\sum_{i<j}\chi(F_{ij}(X)).
\]
On a stalk given by a Fredholm four-subspace system it agrees with the defect of Enomoto and Watatani.
\end{prp}

\begin{proof}
Each $F_{ij}$ is triangulated, so the intersection of the inverse images is thick. Additivity of $\chi$ on triangles induces $\frac13\sum_{i<j}\chi\circ K_0(F_{ij})$ on $K_0(\mathcal T_{\mathrm F})$.
For a Fredholm stalk system put $u_{ij}(x,y)=x+y$. Closed range gives
\[
 F_{ij}(X)=[E_i\oplus E_j\xrightarrow{u_{ij}}H]
 \simeq (\ker u_{ij})[0]\oplus(\Coker u_{ij})[-1].
\]
Hence $\rho_{\mathrm{der}}([X])=\frac13\sum_{i<j}\ind u_{ij}=\rho(X)$ by \cite[Section 11]{EWfour}.
\end{proof}

A quasi-Fredholm system in the sense of \cite{EWfour,EWexotic} only requires $\ker u_{ij}$ and $(\operatorname{ran}u_{ij})^\perp$ to be finite-dimensional. For a Hilbert complex $C^\bullet$ put
\[
 H^n_{\mathrm{red}}(C)=\ker d^n/\overline{\operatorname{ran}d^{n-1}},
 \qquad
 \chi_{\mathrm{red}}(C)=\sum_n(-1)^n\dim H^n_{\mathrm{red}}(C)
\]
whenever the complex is bounded and the indicated dimensions are finite. This Euler characteristic recovers the original quasi-Fredholm defect upon averaging over the pairs. It is invariant under chain homotopy equivalence, because bounded chain homotopies induce zero on reduced cohomology.

\begin{prp}\label{prp:reduceddefect}
On bounded four-arm complexes with finite-dimensional reduced cohomology for each of the six $F_{ij}$, the function $\tfrac13\sum_{i<j}\chi_{\mathrm{red}}(F_{ij})$ fails to be additive on triangles, even on a triangle whose three terms all satisfy these finiteness conditions.
\end{prp}

\begin{proof}
Choose an injective positive compact operator $D$ on an infinite-dimensional separable Hilbert space $H$, with dense nonclosed range, and a unit vector $w\notin\operatorname{ran}D$. Put $L=w^\perp$. The range of $D|_L$ is dense since $(D(L))^\perp=\{y:Dy\in\C w\}=0$. The inclusion in degree $-1$ and the identity in degree $0$ give a degreewise split short exact sequence of complexes
\[
 0\longrightarrow [L\xrightarrow{D|_L}H]\longrightarrow
 [H\xrightarrow{D}H]\longrightarrow \C[1]\longrightarrow0.
\]
The first two complexes have zero reduced cohomology. The third has reduced Euler characteristic $-1$. Place each complex at the center of the four-arm quiver with zero complexes at the leaves. Their short exact sequence gives a triangle in $\D_H^b(Q)$. For each of its terms, all six pair fibers are the center complex shifted by $[-1]$. The three values of the proposed function are $0,0,2$.
\end{proof}

\section{Transitive complexes and preservation of almost split morphisms}\label{sec:further}

\subsection{Finite-dimensional vertex cohomology and the inward ray}

Write $\rep_{\mathrm{lfd}}(Q)$ for the category of complex representations that are finite-dimensional at each vertex. The total dimension over all vertices is allowed to be infinite.

\begin{prp}\label{prp:lfd-cohom}
The canonical functor
\[
 \D^b(\rep_{\mathrm{lfd}}(Q))\longrightarrow\D_H^b(Q)
\]
is fully faithful. Its essential image consists of the bounded objects whose left cohomology at each vertex lies in $J(\fd)\subset\A$. Every transitive object in this image is a shift of a transitive pointwise finite-dimensional representation.
\end{prp}

\begin{proof}
Set $\mathcal R=\rep_{\mathrm{lfd}}(Q)$ and denote the embedding by $I$. In \prpref{prp:ext}, vertexwise splitting and extension along a monomorphism preserve finite-dimensional vertex spaces. Thus $\mathcal R$ is hereditary and, for stalks $M,N$,
\[
 \HHom_{\D^b(\mathcal R)}(M,N[n])\simeq H^n C_Q^\bullet(M,N)
 \simeq\HHom_{\D_H^b(Q)}(IM,IN[n]).
\]
Finite brutal truncation in both variables gives full faithfulness. Exactness of $I$ and the finite left truncation tower give
\[
 X\in\operatorname{ess.im} I\iff \hl n(X)_v\in J(\fd)\quad\text{for all }n,v.
\]
For $X=IY$, heredity gives $Y\simeq\bigoplus_n H^n(Y)[-n]$. If $X$ is transitive, exactly one summand is nonzero.
\end{proof}

There is a further obstruction for a natural class of infinite-dimensional stalks on the inward ray.

\begin{prp}\label{prp:dense-ray}
Suppose that a nonzero Hilbert representation $H_0\leftarrow H_1\leftarrow\cdots$ on the inward ray has dense-range arrows. If it is transitive, its nonzero vertex spaces are one-dimensional.
\end{prp}

\begin{proof}
Discard the initial zero spaces. Put $a_{i,n}=a_i\cdots a_{n-1}$, $a_{n,n}=1$. Given $x\in H_0$ and $\epsilon>0$, take $x_0^{(0)}=x$ and $\epsilon_n>0$ with $\sum_n\epsilon_n<\epsilon$. Inductively choose $y\in H_{n+1}$ by density so that
\[
 \|a_ny-x_n^{(n)}\|<\frac{\epsilon_n}{1+\max_{i\le n}\|a_{i,n}\|}.
\]
Set $x_i^{(n+1)}=a_{i,n+1}y$ for $i\le n+1$. Then $\|x_i^{(n+1)}-x_i^{(n)}\|<\epsilon_n$ for $i\le n$. The limits $v_i=\lim_{n\to\infty}x_i^{(n)}$ satisfy $a_iv_{i+1}=v_i$ and $\|v_0-x\|<\epsilon$. Thus $\varprojlim H_i\to H_0$ has dense image.

Choose a compatible family $v=(v_i)$ with $v_0\ne0$ and a bounded functional $\ell_0$ with $\ell_0(v_0)=1$. Put $\ell_i=\ell_0a_{0,i}$. Then $P_i(x)=\ell_i(x)v_i$ defines a nonzero rank-one idempotent at each nonzero vertex, and $a_iP_{i+1}=P_i a_i$. Transitivity implies that this idempotent is the identity.
\end{proof}

\begin{prp}\label{prp:closed-ray}
Let $H_0\leftarrow H_1\leftarrow\cdots$ be a nonzero representation of the inward ray. If every finite path operator has closed range, the representation has a one-dimensional interval summand. Consequently its transitive representations satisfying this condition are one-dimensional intervals. The dual assertion holds for the outward ray.
\end{prp}

\begin{proof}
For $j\ge i$, let $a_{i,j}:H_j\to H_i$ be the path operator and set $R_{i,j}=\operatorname{ran}a_{i,j}$, with $R_{i,i}=H_i$. Write $a_{i-1}:H_i\to H_{i-1}$ for the arrow when $i>0$. The spaces $R_{i,j}$ are closed and decrease as $j$ increases. Suppose some decrease is strict and take the least $i$ at which this happens. Choose $j\ge i$ with $R_{i,j}\supsetneq R_{i,j+1}$. If $i>0$, minimality gives
\[
 a_{i-1}(R_{i,j})=R_{i-1,j}=R_{i-1,j+1}=a_{i-1}(R_{i,j+1}).
\]
Thus a vector in $R_{i,j}\setminus R_{i,j+1}$ can be adjusted by an element of $R_{i,j+1}$ to lie in $\ker a_{i-1}$. Choose such a vector $v_i$, omitting the kernel condition if $i=0$, and choose a bounded functional $\ell_i$ vanishing on $R_{i,j+1}$ with $\ell_i(v_i)=1$.

Lift $v_i$ to $v_j\in H_j$ and, for $i\le n\le j$, put $v_n=a_{n,j}v_j$ and $\ell_n=\ell_i a_{i,n}$. The vectors and functionals, extended by zero outside the interval, give maps from and to the one-dimensional interval on $[i,j]$. The vector map satisfies the left boundary relation by the kernel condition. The functional map satisfies the right boundary relation because $\ell_i$ vanishes on $R_{i,j+1}$. Their composite on the interval is the identity.

If there is no strict decrease, every arrow is surjective. Take the least $i$ with $H_i\ne0$ and a nonzero $v_i$. Successive surjections yield a compatible family $v_n$ for $n\ge i$. Take a bounded $\ell_i$ with $\ell_i(v_i)=1$ and propagate it by the path maps as above. This gives a retract on the right-infinite interval $[i,\infty)$. Idempotents split in $\HH_Q$, and a transitive object has no proper nonzero summand. The outward assertion follows by taking adjoints, since an operator and its adjoint have closed ranges simultaneously.
\end{proof}

\begin{prp}\label{prp:split-evaluations}
Let $Q$ be any small quiver and $X\in\D_H^b(Q)$. If every vertex left cohomology object of $X$ is in $J(\hb)\subset\A$, then $X$ is a finite direct sum of shifts of Hilbert representations. In particular, a transitive $X$ with this property is a shift of a transitive representation.
\end{prp}

\begin{proof}
The category $\A$ is hereditary because each of its objects has a projective resolution of length at most one by Hilbert stalks, as shown in \prpref{prp:heart}. Hence each evaluated complex $X_x$ splits in $\K^b(\hb)\simeq\D^b(\A)$ as the direct sum of its left cohomology objects in their degrees. Under the hypothesis, the summands are shifts of projective objects $JH$. All maps between such summands in distinct cohomological degrees vanish. The arrow maps of the evaluation diagram thus split into ordinary Hilbert representations, one in each degree. The sum is finite because the representing complex is bounded. The diagram isomorphism lifts to an isomorphism in $\D_H^b(Q)$ by \lemref{lem:lift-evaluation}, which applies to every small free quiver. The transitivity assertion follows from the existence of the projections onto the summands.
\end{proof}

For the inward and outward rays, \prpref{prp:closed-ray} applies degreewise to \prpref{prp:split-evaluations} when the induced Hilbert path operators have closed range. Thus the transitive derived objects in that class are shifts of one-dimensional interval representations. The splitting assertion of \prpref{prp:split-evaluations} also excludes multi-degree transitive objects on any orientation whenever the stated condition holds, without a closed-range condition on the arrow operators.

\subsection{The oriented cycle and its monodromy}

For any quiver $Q$, evaluation of complexes at the vertices gives a functor
\[
 \mathsf U:\D_H^b(Q)\longrightarrow\Rep(Q,\K^b(\hb)).
\]
It is well-defined by \prpref{prp:exact}.

\begin{lem}\label{lem:lift-evaluation}
The functor $\mathsf U$ is full. If a morphism of the evaluation diagrams has invertible components in $\K^b(\hb)$, it lifts to an isomorphism in $\D_H^b(Q)$.
\end{lem}

\begin{proof}
The cohomology sequence of $L_Q(X,Y)\to V_Q(X,Y)\xrightarrow{\partial}W_Q(X,Y)$ gives
\[
 0\to\Coker H^{-1}(\partial)\longrightarrow
 \HHom_{\D_H^b(Q)}(X,Y)\longrightarrow\ker H^0(\partial)\to0 .
\]
The right-hand term is the Hom space between the evaluation diagrams, so $\mathsf U$ is full. If the components of a lift are invertible, the cone of that lift is zero at every vertex in $\K^b(\hb)$. By \prpref{prp:exact}, every complex with this property is zero in $\D_H^b(Q)$.
\end{proof}

\begin{lem}\label{lem:HilbSchur}
A nonzero object of $\K^b(\hb)$ with endomorphism ring $\C$ is isomorphic to a shift of the one-dimensional Hilbert space.
\end{lem}

\begin{proof}
For a bounded complex, split its degree-$i$ space into the closure of the incoming range, the orthogonal complement of this closure inside the kernel, and the orthogonal complement of the kernel. The complex becomes a finite sum of stalks and two-term complexes having injective differentials with dense range. If such a differential has closed range, its two-term complex is contractible. Otherwise the polar decomposition identifies it with a positive injective operator whose spectrum contains nonzero points arbitrarily close to zero. Choose two disjoint unions of spectral intervals, each with nonzero spectral subspaces arbitrarily close to zero. The spectral projection for one of these unions splits the two-term complex into two noncontractible summands. A stalk of dimension greater than one also has a nontrivial idempotent. This proves the assertion.
\end{proof}

\begin{prp}\label{prp:monodromy}
Let $C_m$ be an oriented cycle with $m$ vertices, including the one-loop case $m=1$. Let $X$ be a transitive object of $\D_H^b(C_m)$. The path of length $m$ at each vertex gives a common endomorphism of $X$, written $\lambda\id_X$. If $\lambda\ne0$, then $X$ is a shift of the one-dimensional local system of monodromy $\lambda$. If $m=1$, the same statement holds for every $\lambda\in\C$, with the loop acting by $\lambda$.
\end{prp}

\begin{proof}
The length-$m$ paths give a commuting family of chain maps since the full cycle commutes with the arrows in the path category. It acts by a scalar because $X$ is transitive. If $\lambda\ne0$, the cycle relations in $\K^b(\hb)$ make every arrow invertible. Transport all vertex complexes to a single complex $U$ along these isomorphisms. The evaluation diagram is isomorphic to one with vertex complex $U$, identity maps on $m-1$ arrows, and $\lambda\id_U$ on the last arrow. By \lemref{lem:lift-evaluation}, this isomorphism lifts to the derived category. Every endomorphism of $U$ commutes with this diagram, so fullness implies $\End_{\K^b(\hb)}(U)=\C$. Apply \lemref{lem:HilbSchur}. If $m=1$, the evaluation of the only arrow is already $\lambda\id_U$ without a nonvanishing condition on $\lambda$. The same lifting and splitting arguments apply.
\end{proof}

\begin{lem}\label{lem:cycle-replacements}
Let $(U_i,a_i)$ be a diagram on an oriented cycle in a $\C$-linear category and assume its endomorphism ring consists of the common scalars. For arbitrary maps $b_i:U_i\to U_{i+1}$, the family of composites once around the cycle, computed using the $b_i$, is also a common scalar family.
\end{lem}

\begin{proof}
Use induction on the number of replaced arrows. With no replacement the cycle family commutes with the original arrows. For an intermediate choice of replacements, consider an arrow $a_i$ and let $p_i:U_{i+1}\to U_i$ be the product of the other current arrows in cyclic order. If that arrow is unchanged, the required commutation is associativity. If it has been replaced by $b_i$, restoration of $a_i$ gives one fewer replacement. Hence $a_i p_i$ and $p_i a_i$ are the same scalar on their respective objects. This gives
\[
 a_i(p_i b_i)=(b_i p_i)a_i.
\]
Thus the new cycle family commutes with every original arrow and is a common scalar. This is the replacement argument of Enomoto and Watatani \cite[Lemma 4.9]{EWunbounded}, with the replacement maps allowed to be arbitrary.
\end{proof}

An object of $\A=\LH(\hb)$ is called torsion here if it is represented in degrees $-1,0$ by a bounded injective operator of dense range. Any object of $\A$ is a sum of such an object and a Hilbert stalk. Indeed, split the target of its monomorphism into the closure of the range and the orthogonal complement. A nonzero torsion object can be represented by $[H\xrightarrow{D}H]$ with $D$ positive, injective and of dense nonclosed range, by polar decomposition.

\begin{lem}\label{lem:torsion-cycle}
For any finite cyclic list $T_0,\ldots,T_{m-1}$ of nonzero torsion objects of $\A$, there exist maps $B_i:T_i\to T_{i+1}$, with indices modulo $m$, such that $B_{m-1}\cdots B_0$ is a nonscalar endomorphism of $T_0$.
\end{lem}

\begin{proof}
Choose positive presentations $D_i:H_i\to H_i$ of the $T_i$. Because $D_i$ is injective and has nonclosed range, its spectrum has positive points arbitrarily close to zero. For each $k\ge1$, choose numbers $r_{i,k}>0$ so that $[r_{i,k},2r_{i,k}]$ has nonzero spectral projection for $D_i$ and
\[
 2r_{i,k}<r_{i+1,k}\quad(0\le i<m-1),\qquad
 \lim_{k\to\infty}r_{m-1,k}=0 .
\]
Choose the intervals ordered downward in $k$ and disjoint for each fixed $i$. This can be done by selecting the intervals in reverse cyclic order for each $k$, using spectral points arbitrarily close to zero. Choose unit vectors $e_{i,k}$ in the indicated spectral subspaces.

Define the target component $b_i:H_i\to H_{i+1}$ on the vectors with even $k$ by
\[
 b_i e_{i,k}=\begin{cases}
 e_{i+1,k},&i<m-1,\\
 (r_{0,k}/r_{m-1,k})e_{0,k},&i=m-1 ,
 \end{cases}
\]
and set it zero on their orthogonal complement. The component on the domains of the presentations is $D_{i+1}^{-1}b_iD_i$. It is bounded: for a given band the norm is at most twice the corresponding coefficient times $r_{i,k}/r_{i+1,k}$, and the bands are orthogonal on both sides. These components therefore define chain maps, denoted by $B_i$ on the left heart.

The target component $b$ of their composite sends $e_{0,k}$ for even $k$ to $(r_{0,k}/r_{m-1,k})e_{0,k}$ and kills the vectors for odd $k$. If this composite is scalar $\lambda$ in $\A$, then $b-\lambda\id=D_0 h$ for some bounded $h$, since $\dstr^b(\hb)=\K^b(\hb)$. On odd bands this implies $\|h e_{0,k}\|\ge |\lambda|/(2r_{0,k})$, forcing $\lambda=0$. On even bands it implies $\|h e_{0,k}\|\ge 1/(2r_{m-1,k})$, again impossible.
\end{proof}

\begin{thm}\label{thm:cyclic-common}
Let $X$ be transitive in $\D_H^b(C_m)$ and consider only the vertices whose evaluations are nonzero. Then the following hold.
\begin{enumerate}
\item There is no degree $d$ for which the vertex left cohomology in degree $d$ has a nonzero torsion summand at each of these vertices.
\item If for some degree $d$ the vertex left cohomology in degree $d$ has a nonzero Hilbert stalk summand at each of these vertices, then $X$ is the shift of a finite-dimensional stalk representation. In that representation, every nonzero vertex space is one-dimensional.
\end{enumerate}
\end{thm}

\begin{proof}
By \lemref{lem:lift-evaluation}, the evaluation diagram has scalar endomorphisms. When some evaluations are zero, put the nonzero vertices in their cyclic order and set the arrow across each gap to zero. This does not change the endomorphism algebra of the evaluation diagram. Left cohomology splits by degrees at each vertex because $\A$ is hereditary. Each indicated degree also splits into its Hilbert stalk and torsion parts.

For the first assertion, suppose the indicated degree exists. Apply \lemref{lem:torsion-cycle} to the torsion summands in degree $d$. Extend each replacement map by first projecting onto that summand and then including the target summand. The product at the first vertex restricts on its torsion summand to a nonscalar endomorphism. This contradicts \lemref{lem:cycle-replacements}.

For the second assertion, choose a one-dimensional direct summand in each of the indicated Hilbert summands. Compose the projections, identifications and inclusions to define the replacement maps. Their products are the corresponding nonzero rank-one projections. By \lemref{lem:cycle-replacements}, each must be the identity on its vertex complex. Consequently each nonzero evaluation is just that one-dimensional space in degree $d$. The arrows of the evaluation diagram are now scalar maps between one-dimensional spaces, or zero, and the evaluation diagram is realized by a finite-dimensional representation shifted to degree $d$. The isomorphism of diagrams lifts by \lemref{lem:lift-evaluation}.
\end{proof}

\begin{cor}\label{cor:cyclic-split}
If $X\in\D_H^b(C_m)$ is transitive and all its vertex left cohomology objects are Hilbert stalks, then $X$ is a shift of a finite-dimensional representation, including when its monodromy is zero.
\end{cor}

\begin{proof}
By \prpref{prp:split-evaluations}, $X$ is a shift of a single Hilbert representation. All its nonzero vertices satisfy the common Hilbert summand condition of \thmref{thm:cyclic-common}.
\end{proof}

\subsection{The two-vertex cycle and the one-arrow quiver}

\begin{lem}\label{lem:torsion-detect}
Let $R,S,T$ be nonzero torsion objects of $\A$.
\begin{enumerate}
\item For every nonzero morphism $u:S\to T$, there is a morphism $v:R\to S$ with $uv\ne0$.
\item One has $\Ext^1_{\A}(S,T)\ne0$.
\end{enumerate}
Also, $\HHom_{\A}(T,JH)=0$ for every Hilbert space $H$. In particular a quotient of a torsion object is torsion.
\end{lem}

\begin{proof}
Take positive dense injective presentations $D_R,D_S,D_T$ of the respective objects. A morphism $u$ is represented by a bounded target operator $b$ for which $D_T^{-1}bD_S$ is bounded. Put $L=D_T^{-1}b$ on its natural domain. This is a closed operator, and its restriction to the dense range of $D_S$ is unbounded. Otherwise it extends boundedly to the whole space by closedness, and $u$ is null-homotopic.

The restriction of $L$ to a spectral subspace of $D_S$ separated from zero is bounded. For every $\epsilon>0$, on spectral bands in $(0,\epsilon)$ these bounds are not uniformly bounded. Indeed, if they were bounded, the cutoffs from below would give a uniform bound on $\operatorname{ran}D_S$ in the spectral tail. To see the convergence on this dense domain, write $x=D_Sy$ and use boundedness of $LD_S$ on the corresponding cutoffs of $y$. Adding the complementary spectral subspace would then give a bound on all of $\operatorname{ran}D_S$.

Choose unit vectors $x_k$ supported on disjoint spectral bands $[\epsilon_k,\eta_k]$ of $D_S$ with $\epsilon_k>0$ and $\|Lx_k\|\to\infty$. Choose unit vectors $e_k$ on disjoint bands of $D_R$ with upper bounds at most $\epsilon_k$. Let $c$ map $e_k$ to $x_k$ and be zero on the orthogonal complement. The target component $c$ is bounded. The component $D_S^{-1}cD_R$ is bounded as well, because on the $k$-th pair of bands the bound is at most $\epsilon_k^{-1}\epsilon_k=1$, and the bands on both sides are orthogonal. Thus $c$ defines $v$. If $uv=0$, then $bc$ would factor boundedly through $D_T$, which is impossible since $\|Lc e_k\|=\|L x_k\|\to\infty$.

For the second assertion, the two-term projective resolution of $S$ gives
\[
 \Ext^1_{\A}(S,T)
 \simeq B(H_S,H_T)/
 \bigl(D_T B(H_S,H_T)+B(H_S,H_T)D_S\bigr),
\]
where $H_S$ and $H_T$ denote the spaces in the positive presentations. Choose orthonormal vectors $p_k,q_k$ with $D_Sp_k\to0$ and $D_Tq_k\to0$, using disjoint spectral bands. The bounded operator sending $p_k$ to $q_k$ and zero on their orthogonal complement has nonzero class. In fact its matrix coefficients at $(p_k,q_k)$ are all one, whereas those of $D_T A+B D_S$ tend to zero for bounded $A,B$.

Finally a map $T\to JH$ is represented by an operator annihilating $\operatorname{ran}D_T$, and so is zero. If a quotient of $T$ had a nonzero Hilbert summand, projection onto that summand composed with the quotient would give such a nonzero map.
\end{proof}

\begin{thm}\label{thm:two-cycle}
Every transitive object of $\D_H^b(C_2)$ is isomorphic to a shift of a finite-dimensional Hilbert representation. In particular, there is no transitive object with nonzero left cohomology in two degrees on the two-vertex oriented cycle, including when its monodromy is zero.
\end{thm}

\begin{proof}
Work first with the evaluation diagram in $\K^b(\hb)\simeq\D^b(\A)$. It has scalar endomorphisms by \lemref{lem:lift-evaluation}. If one vertex is zero, \lemref{lem:HilbSchur} applies to the remaining vertex. If there is a Hilbert summand or a torsion summand in a common degree, the assertion follows from \thmref{thm:cyclic-common}.

Suppose that both vertices are nonzero and their sets of summand types in each degree are disjoint. Split their evaluations into shifted cohomology, and split every cohomology object into its Hilbert and torsion parts. Give a Hilbert summand in degree $d$ weight $2d+1$, and a torsion summand in degree $d$ weight $2d$. Every nonzero arrow component decreases weight. Indeed, $\A$ is hereditary, Hilbert stalks are projective, and maps from torsion to Hilbert stalks vanish. Equal-type, equal-degree components between the two vertices are excluded by the disjointness hypothesis.

First suppose that a summand of highest weight is torsion, and write it as $T$ in degree $d$. No arrow enters it. If a summand of highest weight is Hilbert, write it as $JH$ in degree $d$. Its only possible outgoing component is a map $a:JH\to T$ to a torsion summand $T$ in degree $d$ at the other vertex. The map must be a monomorphism: otherwise its nonzero kernel is a Hilbert object, and a nonzero map $JH\to\ker a$ gives an endomorphism supported on $JH$ commuting with the arrows. In this case put $R=\Coker a$, which is nonzero torsion since $JH$ cannot be isomorphic to $T$. In the first case put $R=T$ and let $T\to R$ be the identity.

In both cases, the only possible outgoing component of $T$ is a class $\beta\in\Ext^1_{\A}(T,Y)$, where $Y$ is the degree-$(d-1)$ cohomology at the opposite vertex. Write its extension as
\[
 0\longrightarrow Y\longrightarrow E\xrightarrow{\pi}T\longrightarrow0 .
\]
If $\pi$ is nonzero on the torsion summand of $E$, choose $R\to E_{\mathrm{tor}}$ so that the composite to $T$ is nonzero, by \lemref{lem:torsion-detect}(1). The induced map $T\to R\to E\to T$, supported on the summand $T$, commutes with the arrows. It kills the only possible incoming component $a$ and its composite with $\beta$ vanishes because it factors through $\pi$. It is nonscalar since it is zero at the opposite vertex. This contradiction shows that the torsion summand of $E$ maps to zero in $T$. It follows that $E_{\mathrm{tor}}=Y_{\mathrm{tor}}$ as subobjects in $E$: a map from torsion into either object lands in its torsion part. Quotienting gives the extension
\[
 0\longrightarrow JK\xrightarrow{D}JG\longrightarrow T\longrightarrow0,
 \qquad JK=Y/Y_{\mathrm{tor}},
\]
which represents the component $\beta_K$ of $\beta$ at the Hilbert summand of $Y$. Here $K\ne0$, since $T$ is nonzero torsion and cannot be isomorphic to $JG$.

If this Hilbert summand has no outgoing component, it supports a nonzero endomorphism of the diagram. To construct one, take a bounded functional $\ell:G\to\C$ with $\ell D\ne0$ and $k\ne0$ in $K$, and put $c(x)=(\ell D)(x)k$. The map $c$ extends across $D$, so its pushout on $\beta_K$ is zero. The only incoming component at the Hilbert summand is $\beta_K$, by the weight bound and the disjointness of types. Thus $c$ gives a nonscalar endomorphism supported on that summand. It follows that $JK$ has a nonzero outgoing component. The only possible destination is a nonzero torsion summand $T'$ in degree $d-1$ at the original vertex of $T$.

Now \lemref{lem:torsion-detect}(2) supplies a nonzero class in $\Ext^1_{\A}(T,T')$. Regard it as an off-diagonal endomorphism from the degree-$d$ summand $T$ to the degree-$(d-1)$ summand $T'$ at their common vertex. It kills the incoming component $a$, when present, because $JH$ is projective. Every outgoing component from $T'$ is an extension class into degree $d-2$, so its composite with the off-diagonal endomorphism is zero by heredity. This gives a nonscalar endomorphism of the evaluation diagram, the final contradiction. The disjoint-support case is therefore impossible. In the remaining cases the evaluation is isomorphic to a shifted finite-dimensional diagram, and \lemref{lem:lift-evaluation} lifts that isomorphism to $\D_H^b(C_2)$.
\end{proof}

At zero monodromy, the transitive representations of $C_2$ are the two vertex simples and the two representations with one-dimensional spaces at both vertices and exactly one identity arrow. Nonzero monodromy gives the local systems of \prpref{prp:monodromy}. Indeed, \thmref{thm:cyclic-common} makes every nonzero vertex space one-dimensional, and if both spaces are nonzero, scalar endomorphisms require at least one nonzero arrow.

\begin{cor}\label{cor:A2-finite}
Every transitive object on $A_2$ is a shift of a finite-dimensional representation. More generally, a transitive object on a quiver without loops or multiple arrows whose support has at most two vertices is a shift of a finite-dimensional representation, provided the support has at most one arrow between the two vertices.
\end{cor}

\begin{proof}
For one arrow, extend the evaluation diagram to the two-vertex cycle by putting zero on the return arrow. Its endomorphism algebra is unchanged. The proof of \thmref{thm:two-cycle} classifies the scalar-endomorphism evaluation diagrams themselves, so the result follows by lifting their isomorphisms. If a quiver has additional vertices at which the evaluations are zero, it has the same evaluation endomorphism ring as its supported full subquiver. The one-vertex case is \lemref{lem:HilbSchur}.
\end{proof}

\subsection{A sink obstruction and the three-vertex path}

The torsion objects can also detect morphisms into a fixed target. We use this to impose a local condition at every sink of a transitive complex.

\begin{lem}\label{lem:torsion-codetect}
If $0\ne g:M\to N$ in $\A$ and $T$ is a nonzero torsion object, there is $\psi:N\to T$ with $\psi g\ne0$.
\end{lem}

\begin{proof}
There is $x:J\C\to M$ with $gx\ne0$. Indeed, precompose $g$ with an epimorphism from a Hilbert stalk onto $M$. If the resulting map vanishes on every vector, its target component factors pointwise through the injective operator presenting $N$. The factor operator is bounded by the closed graph theorem, so the precomposition, and hence $g$, is zero. This proves the assertion about $x$.

If the Hilbert component of $gx$ is nonzero, compose with a functional on that component and a nonzero map $J\C\to T$. Otherwise its nonzero class is represented by a vector $z$ outside $\operatorname{ran}D$ in a torsion presentation $D$ of a summand of $N$. Choose disjoint spectral bands of $D$, bounded away from zero, whose projections $P_k$ satisfy
\[
 \sum_k\|D^{-1}P_kz\|^2=\infty.
\]
For example, partition the positive spectrum into dyadic bands. If the sum were finite, the sum of the inverse images on the bands would give a preimage of $z$. Omit the bands with $P_kz=0$. There are bounded functionals $\ell_k$ supported on these bands such that $\|\ell_kD\|=1$ and $\ell_k(z)=\|D^{-1}P_kz\|$. One can use the functional of $D^{-1}P_k$ determined by the unit vector in the direction of $D^{-1}P_kz$.

Present $T$ by a positive operator $E$. Choose disjoint bands $[r_k,2r_k]$ in its positive spectrum, each with nonzero spectral subspace, small enough that $r_k\|\ell_k\|\le1$. With unit vectors $e_k$ on these bands, put
\[
 b(y)=\sum_k r_k\ell_k(y)e_k.
\]
The mutually orthogonal source and target bands show that $b$ is bounded and that $E^{-1}bD$ is bounded. But an inverse image of $bz$ under $E$ would have squared norm at least $\tfrac14\sum_k|\ell_k(z)|^2$, which is impossible. Thus $b$ represents a morphism to $T$ detecting $gx$. Extend it by zero on the other summands of $N$.
\end{proof}

\begin{prp}\label{prp:sink-epi-torsion}
Let $v$ be a sink of finite in-degree and let $X$ be a transitive bounded object with a nonzero evaluation at some vertex other than $v$. If $\hl{d}(X_v)$ has a nonzero torsion summand, then the row map
\[
 \hl{d}(\alpha_X):\bigoplus_{a:u\to v}\hl{d}(X_u)
 \longrightarrow\hl{d}(X_v)
\]
is an epimorphism in $\A$.
\end{prp}

\begin{proof}
Put $G=\Cone(\alpha_X)$ and let $j:X_v\to G$ be its structural map. If the row map on degree-$d$ left cohomology is not epic, then $\hl{d}(j)\ne0$. For a nonzero torsion summand $T$ of $\hl{d}(X_v)$, \lemref{lem:torsion-codetect} gives a morphism $\hl{d}(G)\to T$ nonzero after composition with $\hl{d}(j)$. Split the two vertex complexes by their left cohomology and extend this map by zero to a morphism $h:G\to X_v$. Thus $hj\ne0$ and $hj\alpha_X=0$. As $v$ is a sink, $hj$ defines an endomorphism supported at $v$ of the evaluation diagram. This endomorphism is nonscalar, contradicting fullness of evaluation and transitivity.
\end{proof}

\subsection{Two dense operator ranges}

Let $\mathcal A_3^{\mathrm{in}}$ be the three-vertex quiver with both arrows toward the middle vertex and let $\mathcal A_3^{\mathrm{out}}$ have the reverse orientation. An \emph{operator range} in $H$ is the actual image of a bounded operator into $H$. A pair of operator ranges is transitive if the bounded operators on $H$ preserving both are precisely the scalars. The existence of such a pair in infinite dimension is the operator-range problem considered by Longstaff \cite{LongstaffRanges,LongstaffSmall}.

\begin{thm}\label{thm:pair}
On every infinite-dimensional separable Hilbert space $H$ there are unitarily equivalent positive compact injections $A,B$ with dense ranges such that
\[
 \{L\in B(H,H):L\operatorname{ran}A\subseteq\operatorname{ran}A,\
 L\operatorname{ran}B\subseteq\operatorname{ran}B\}=\C\id_H .
\]
\end{thm}

\begin{proof}
Choose unit vectors $z_n$ such that every tail is dense in the unit sphere. Start with $E_0=F_0=0$ and $s_1=1$. Suppose that $E_{n-1},F_{n-1}$ are finite-dimensional subspaces with zero intersection. Choose a unit vector $x_n$ outside their sum with $\|x_n-z_n\|<1/n$. Put
\[
 E_n=E_{n-1}+\C x_n,\qquad G_n=F_{n-1}+\C x_n .
\]
Then $E_n\cap G_n=\C x_n$. For $d(y,M)=\inf_{m\in M}\|y-m\|$ there is a constant $c_n\ge1$ such that
\[
 d(y,\C x_n)\le c_n\bigl(d(y,E_n)+d(y,G_n)\bigr)\qquad(y\in H).
\]
Indeed, on $(E_n+G_n)\ominus\C x_n$ the sum on the right without $c_n$ is a norm on a finite-dimensional space. The orthogonal complement of $E_n+G_n$ is controlled by either distance.

Put $\delta_n=d(x_n,F_{n-1})>0$. Choose a unit vector $w_n\perp(E_n+G_n)$ and numbers
\[
 0<\epsilon_n\le \delta_n/(n c_n),\qquad
 0<s_{n+1}\le s_n/(2n c_n).
\]
Set $y_n=x_n+\epsilon_n w_n$ and $F_n=F_{n-1}+\C y_n$. The $w_n$ coordinate shows that $E_n\cap F_n=0$, so the construction continues. Both increasing unions are dense, since $x_n-z_n$ and $y_n-z_n$ tend to zero.

Let $A$ and $B$ act by $s_n$ on $E_n\ominus E_{n-1}$ and $F_n\ominus F_{n-1}$, respectively. These differences are one-dimensional. If $L$ preserves both ranges, the closed graph theorem gives bounded $U,V$ with $LA=AU$ and $LB=BV$. Put $\rho_n=s_{n+1}/s_n$. Since $\|A^{-1}|_{E_n}\|=s_n^{-1}$ and $\|A|_{E_n^\perp}\|=s_{n+1}$, we have
\[
 d(Lx_n,E_n)\le\rho_n\|U\|,\qquad
 d(Ly_n,F_n)\le\rho_n\|V\|\|y_n\|.
\]
For $f=f_0+t y_n\in F_n$ with $f_0\in F_{n-1}$,
\[
 |t|\delta_n\le\|f\|,\qquad d(f,G_n)\le |t|\epsilon_n .
\]
Taking $f$ to be the orthogonal projection of $Ly_n$ onto $F_n$ gives
\[
 d(Lx_n,G_n)\le\epsilon_n\|L\|+
 2\rho_n\|V\|+2\epsilon_n\delta_n^{-1}\|L\|.
\]
Consequently $d(Lx_n,\C x_n)\le(\|U\|+2\|V\|+3\|L\|)/n$. Every unit vector is a subsequential limit of the $x_n$. Hence every line is invariant under $L$, and $L$ is scalar.
\end{proof}

\begin{cor}\label{cor:three-cycle-exists}
For every $m\ge3$ there is a full-support transitive object of zero monodromy in $\D_H^b(C_m)$ with nonzero left cohomology precisely in degrees zero and one.
\end{cor}

\begin{proof}
Take $A,B$ as above, let $T=\Coker_{\A}(JB)$ and let $q:JH\to T$ be the quotient. In the left heart use the diagram
\[
 JH\xrightarrow{JA}JH\xrightarrow{q}T\xrightarrow{0}JH .
\]
Here $T$ is nonzero torsion since $B$ is compact with dense range. An endomorphism is determined by its middle component $L$, since $JA$ is monic and $q$ is epic. The two commutative squares require $L$ to preserve $\operatorname{ran}A$ and $\operatorname{ran}B$, respectively. Thus the endomorphism ring is scalar. For $m>3$ insert identity arrows at the middle vertex. The return arrow makes every circuit zero. Continuous duality reverses the arrows and takes the presentation of $T$ to a complex with nonzero torsion cohomology in degree one only. The other vertices stay in degree zero. Identify the opposite cycle with $C_m$.
\end{proof}

\begin{thm}\label{thm:A3-ranges}
The following conditions are equivalent.
\begin{enumerate}
\item There exists a transitive pair of operator ranges in an infinite-dimensional separable Hilbert space.
\item The quiver $\mathcal A_3^{\mathrm{in}}$ has a transitive Hilbert representation with at least one infinite-dimensional vertex.
\item The quiver $\mathcal A_3^{\mathrm{out}}$ has a transitive derived object whose leaves are nonzero Hilbert stalks and whose middle vertex has precisely one nonzero left cohomology object, a nonzero torsion object in degree one.
\end{enumerate}
If these conditions hold, the three-vertex construction extends with full support along outward rays to $A_\infty$, $A_\infty^\infty$ and $D_\infty$.
\end{thm}

\begin{proof}
For (2) $\Rightarrow$ (1), all three vertices are nonzero, by \corref{cor:A2-finite}. Both incoming operators are injective since any nonzero kernel would give a nontrivial summand supported at that leaf. An injective bounded operator into a finite-dimensional space has finite-dimensional domain, so the middle space is infinite-dimensional. Write $R_1,R_2$ for the two actual ranges. Bounded maps of the middle space invariant on both ranges lift uniquely to the leaves by the closed graph theorem. This identifies the endomorphism algebra with the algebra preserving $R_1,R_2$. Conversely, choose bounded injective presentations of the two ranges by quotienting the original domains by their kernels. This gives (1) $\Rightarrow$ (2).

For either of the two presentations, the ranges must have zero intersection: a common nonzero vector gives a rank-one endomorphism preserving both. Each range is dense, since a nonzero functional vanishing on one range can be used with a vector of the other range to give a rank-one endomorphism. Consequently the sum map is injective with dense range. Its range is proper: otherwise the bounded inverse theorem for the sum map would make each range closed and hence equal to the whole space. Reflection at the middle vertex gives (3) by \corref{cor:EW}, with degree-one left cohomology the nonzero torsion cokernel of the sum map.

Conversely apply inverse reflection to the object in (3). At the middle vertex the result is a left-heart object $M$ in degree zero, from an exact sequence
\[
 0\longrightarrow JH_1\oplus JH_2\longrightarrow M\longrightarrow T\longrightarrow0
\]
in $\A$, where $T$ is the indicated nonzero torsion object and $H_i$ are the leaf spaces. The nonzero cokernel at the middle vertex and \prpref{prp:sink-epi-torsion} imply that $M$ has no torsion summand. Thus $M$ is a Hilbert stalk and the reflected object is an ordinary transitive Hilbert representation. Its middle space is infinite-dimensional, because a finite-dimensional Hilbert space cannot have a nonzero torsion quotient. This proves (3) $\Rightarrow$ (2).

For the infinite quivers, start with the full fork and attach outward oriented rays with the same complex and identity maps along each new ray. One may attach at one endpoint, at both endpoints, or at the middle, to obtain the three indicated graphs. The extension is left adjoint to restriction, since a map from an extended diagram along each new ray is uniquely determined by its component at the attaching vertex. Both functors are strictly exact and their unit is an isomorphism. Thus the extension is fully faithful on the strict derived categories. It preserves the endomorphism algebra, the two cohomology degrees on the fork, and nonzero support along each ray.
\end{proof}

\subsection{A transitive representation on five vertices}

We use two operator-theoretic results. By \cite[Example 2.4]{LongstaffRanges}, there exist positive injective operators $P,Q$ on an infinite-dimensional separable Hilbert space $K$ such that, on $H=K\oplus K$, every bounded operator preserving both $\operatorname{ran}A$ and $\operatorname{ran}B$ is block diagonal, where
\[
 A=\operatorname{diag}(P,P^2),\qquad
 B=\operatorname{diag}(Q^2,Q).
\]
For an orthonormal basis $(e_j)_{j\in\Z}$ of $K$, there is a closed bilateral weighted shift $S$ on that basis such that the simultaneous stabilizer of the two coordinate spaces, the diagonal $\Delta$ and its graph $G(S)$ is scalar. We use the Harrison--Radjavi--Rosenthal shift with weights $1$ for $j\le0$ and $\exp((-1)^j j!)$ for $j>0$. See \cite[Section 3]{EWunbounded}. Finite linear combinations of the $e_j$ form a core of $S$.

\begin{prp}\label{prp:A5-transitive}
The alternating orientation
\[
 x_1\longrightarrow y_1\longleftarrow x_2
 \longrightarrow y_2\longleftarrow x_3
\]
of $A_5$ has a transitive Hilbert representation with infinite-dimensional spaces at all vertices. Both rows into its sinks have dense range.
\end{prp}

\begin{proof}
Take the basis $(e_j)$ inside the dense range of $Q^2$. Such a basis is obtained by applying Gram--Schmidt to a countable sequence of vectors in that range with dense span. Put
\[
 N_1=\{(Pz,z):z\in K\},\qquad N_2=B^{-1}(G(S)).
\]
Both are closed subspaces of $H$. Their orthogonal complements are infinite-dimensional. For $N_1$ this follows from its graph description. For $N_2$, the injective map $B$ sends $G(S)^\perp$ into $N_2^\perp$, and $G(S)^\perp$ contains the independent vectors $(-w_j e_j,e_{j+1})$ for the real weights $w_j$ of $S$. We have
\[
 \overline{AN_1}=\Delta,\qquad \overline{BN_2}=G(S).
\]
Indeed $AN_1=\{(P^2z,P^2z):z\in K\}$. The range $BN_2$ lies in $G(S)$ and contains every $(e_j,Se_j)$, since both coordinates of this vector belong to $\operatorname{ran}Q^2\subseteq\operatorname{ran}Q$. The core property gives the second equality.

Use $H$ at $x_2,y_1,y_2$, and use $N_1^\perp,N_2^\perp$ at $x_1,x_3$, respectively. On the two arrows out of $x_2$ put $A,B$, respectively. On the arrows out of the endpoints use the inclusions. Write $T,U_1,U_2$ for the components of an endomorphism at $x_2,y_1,y_2$. Taking adjoints of the intertwining equations gives
\[
 T^* A=A U_1^*,\qquad T^* B=B U_2^* .
\]
Thus $T^*$ preserves both operator ranges, and is block diagonal by Longstaff's result. Also $U_i^*$ preserves $N_i$ by the endpoint equations. Consequently $T^*$ preserves both $\overline{AN_1}$ and $\overline{BN_2}$. The transitivity of the four subspaces forces $T$ to be scalar. By density of the ranges of $A,B$, the operators $U_i$ are the same scalar, as are the endpoint operators by injectivity of the inclusions. Finally each incoming row has dense range because it contains the range of $A$ or $B$.
\end{proof}

\begin{lem}\label{lem:tree-constant-extension}
Let $Q$ be any orientation of a tree and let $P$ be a nonempty connected full subtree. Extend a complex on $P$ by copying the value at the attaching vertex to each component of $Q\setminus P$, and use identities on the new arrows. This gives a fully faithful triangle functor $\D_H^b(P)\to\D_H^b(Q)$.
\end{lem}

\begin{proof}
Each component has a unique attaching vertex in $P$. The extension is strictly exact, and restriction is a left inverse. Compute bounded derived morphisms by \lemref{lem:derived-arrow-complex}. For extended complexes $X,Y$, restriction of their derived arrow complex onto the complex on $P$ has a section. It copies the vertex maps at each attaching vertex to the new vertices and sets the new arrow-homotopy components to zero.

On the component attached at $v$, the kernel is the fiber of a map with a copy of $\HHom^\bullet(X_v,Y_v)$ for each new vertex and each new edge. This map takes signed differences along edges, with zero input at $v$. Each new vertex is joined to $v$ by a unique finite path. Signed summation along this path gives an inverse on the products of the Hom complexes. Thus the kernel is acyclic. No uniform bound on the norms of the components is required in the representation category.
\end{proof}

\begin{thm}\label{thm:pure-infinite-Dynkin}
Every orientation of $A_5$, $A_\infty$, $A_\infty^\infty$ and $D_\infty$ has a full-support bounded transitive object whose left cohomology is nonzero in degrees zero and one at the same vertex. Its degree-one cohomology at that vertex is torsion. More generally, this holds for any orientation of a tree containing a path on five vertices.
\end{thm}

\begin{proof}
Take the representation of \prpref{prp:A5-transitive} and use its right-hand sink $y_2$. The row $(B,\iota)$, where $\iota:N_2^\perp\to H$ is the inclusion, has nonzero kernel. Indeed, for $0\ne z\in G(S)^\perp$ one has $Bz\in N_2^\perp$, since $B$ is self-adjoint and $BN_2\subseteq G(S)$. Thus $(z,-Bz)$ is in the kernel. If the row is surjective, compactify it using \lemref{lem:compactification}; this preserves its kernel. Reflection at $y_2$ gives a transitive object whose evaluation there has both a nonzero Hilbert stalk in cohomological degree zero and nonzero torsion in degree one.

Use \lemref{lem:tree} to reach any prescribed orientation of the five-vertex path by reflections away from $y_2$. Its evaluation at $y_2$ stays as described. Write $P$ for the support of the resulting object. It is connected, since a disconnected support gives a nonzero proper idempotent of the evaluation diagram, which is impossible by \lemref{lem:lift-evaluation}. The object on the path is isomorphic to the zero extension of its restriction to $P$: the evaluation diagrams are isomorphic, and the isomorphism lifts by the same lemma. The restriction to $P$ is transitive by \corref{cor:full}. Now extend it to the ambient oriented tree by \lemref{lem:tree-constant-extension}. The extension is transitive, has full support, and retains the two indicated cohomology objects at $y_2$.
\end{proof}

\begin{lem}\label{lem:A5-straightening}
Let $V$ be a Hilbert representation on the alternating $A_5$ of \prpref{prp:A5-transitive}, with vertices numbered from left to right. The sequence of sink reflections $2,4,1,3,2,1$ produces an object $X$ on the line with all arrows pointing right. It has a representative in nonnegative degrees and
\[
 X_5=V_5,\qquad
 X_4=\Fib(V_3\oplus V_5\to V_4),\qquad
 X_1\simeq\Fib(V_5\to V_4).
\]
In $\K^b(\hb)$ its complex at vertex $2$ is isomorphic to the fiber of
\[
 V_3\oplus V_5\longrightarrow V_2\oplus V_4,\qquad
 (z,w)\longmapsto(V_{3\to2}z,\ V_{3\to4}z+V_{5\to4}w).
\]
If $V$ is transitive and $X_1,X_5$ are nonzero, then $X$ has full support.
\end{lem}

\begin{proof}
The order of reflections follows from the orientation, and the first two formulas follow because vertex $5$ is never reflected and vertex $4$ is reflected once. Fibers preserve nonnegative representatives. For the last formula, set
\[
 A_2=\Fib(V_1\oplus V_3\to V_2),\qquad A_4=\Fib(V_3\oplus V_5\to V_4).
\]
After the next two reflections the new complexes at $1,3$ are
$B_1=\Fib(A_2\to V_1)$ and $B_3=\Fib(A_2\oplus A_4\to V_3)$.
The last two reflections give $\Fib(B_1\oplus B_3\to A_2)$ at $2$ and then the fiber of its projection to $B_1$ at $1$. For any row map $F\oplus G\to L$, the fiber of the projection $\Fib(F\oplus G\to L)\to F$ is isomorphic to $\Fib(G\to L)$: the projection is termwise split epic with that strict kernel. Apply this three times to identify the final $X_1$ successively with $\Fib(B_3\to A_2)$, $\Fib(A_4\to V_3)$ and $\Fib(V_5\to V_4)$.

Both maps defining $B_1,B_3$ are termwise split epic, so we can use their strict kernels. Then $B_1^0=V_3$, $B_1^1=V_2$, while $B_3$ has degree-zero space $\{(u,z,z',w):z+z'=0\}$ in $V_1\oplus V_3\oplus V_3\oplus V_5$ and degree-one space $V_2\oplus V_4$. The row $B_1\oplus B_3\to A_2$ is termwise split epic, with projection from $B_3$ already surjective. Its degree-zero kernel is given by $u=0$ and $z'=-z$ equal to the $B_1^0$ component. Its degree-one kernel identifies with $V_2\oplus V_4$ by keeping the $B_1^1$ component and the $V_4$ component. The differential on this kernel is the asserted row from $V_3\oplus V_5$.

If an internal vertex of $X$ were zero in $\K^b(\hb)$, the evaluation diagram would admit the projection onto the part to its left, a nonzero proper idempotent. Fullness of evaluation and transitivity exclude such an idempotent in that diagram.
\end{proof}

\begin{thm}\label{thm:long-cycle-counterexample}
For every $m\ge4$, the category $\D_H^b(C_m)$ contains a full-support transitive object with zero monodromy and nonzero left cohomology in degrees zero and one.
\end{thm}

\begin{proof}
First consider $C_4$. Apply \lemref{lem:A5-straightening} to the representation in \prpref{prp:A5-transitive}. Its arrow $V_5\to V_4$ is a closed embedding with nonzero Hilbert cokernel. Thus $X_1$ is a Hilbert stalk in degree one in $\K^b(\hb)$, $X_5$ is a Hilbert stalk in degree zero, and $X_4$ has terms in degrees zero and one. Let $a_i:X_i\to X_{i+1}$ be the four arrows. Identify vertices $1$ and $5$ by placing $X_1\oplus X_5$ at a single vertex, with incoming arrow $(0,a_4)$ and outgoing arrow $(a_1,0)$. Denote the resulting object on $C_4$ by $Z$.

Write $M_{ij}=\HHom^\bullet(X_i,X_j)$. The vertex and arrow spaces of \lemref{lem:derived-arrow-complex} give a direct sum decomposition of complexes
\[
 L_{C_4}(Z,Z)\simeq L_{A_5}(X,X)\oplus M_{15}
 \oplus \Fib\bigl(M_{51}\longrightarrow M_{41}\oplus M_{52}\bigr).
\]
Indeed the diagonal blocks at the combined vertex give the original path, the block from $X_1$ to $X_5$ contributes zero to the adjacent arrow differentials, and the block from $X_5$ to $X_1$ contributes by composition with $a_4$ and $a_1$. We have $H^0 M_{15}=H^0 M_{51}=0$ because the two endpoints are Hilbert stalks in distinct degrees. Also $H^{-1}M_{41}=0$ since $X_1[-1]$ is a Hilbert stalk in degree two and $X_4$ has terms in degrees zero and one. Finally $H^{-1}M_{52}=0$ since $X_2$ is nonnegative and $X_5$ is in degree zero. The extra summands therefore have zero degree-zero cohomology. Since $X$ is transitive, so is $Z$. The monodromy evaluates to zero at the combined vertex, where its only possible entry is a map from $X_1$ to $X_5$. It is thus zero, since it acts by a scalar and the combined vertex is nonzero. That vertex alone has nonzero left cohomology in degrees zero and one.

At vertex $2$ the fiber in \lemref{lem:A5-straightening} uses the injective map
$(z,w)\mapsto(Az,Bz+w)$, where $w\in N_2^\perp$. Its range is proper by projection onto the first factor. The range is dense: its orthogonal complement consists of pairs $(u,v)$ satisfying $Au+Bv=0$ and $v\in N_2$. Longstaff's operators have $\operatorname{ran}A\cap\operatorname{ran}B=0$, since $\operatorname{ran}P\cap\operatorname{ran}Q=0$ and the ranges of their squares lie in the respective ranges. Hence $u=v=0$. Thus the left cohomology at vertex $2$ is nonzero torsion in degree one.

For $m\ge5$, start with the same alternating representation and compactify at vertex $4$ if its row is surjective, so that the row has dense nonclosed range. Apply \lemref{lem:A5-straightening}. Vertex $4$ has nonzero torsion left cohomology in degree one. The arrow $V_5\to V_4$ has proper range, so $X_1\simeq\Fib(V_5\to V_4)$ is nonzero. Vertex $5$ remains in degree zero, and $X$ has full support. For $m>5$ append an outward path from vertex $5$, using identity maps and copies of its Hilbert stalk and applying \lemref{lem:tree-constant-extension}. We now have a transitive object on the line with terminal vertex $m$ a Hilbert stalk in degree zero and initial vertex represented in nonnegative degrees. Add the zero arrow from $m$ to $1$ and apply \corref{cor:zero-arrow}. This gives the desired endomorphism algebra and zero monodromy with the indicated cohomology.
\end{proof}

\subsection{A closed-subspace construction on \texorpdfstring{$D_\infty$}{D-infinity}}

\begin{prp}\label{prp:Dinf-closed}
Direct every edge of $D_\infty$ toward its branch vertex. This orientation has a full-support transitive Hilbert representation in which all path operators are closed embeddings. After a compact modification and reflection at the branch vertex, it gives a two-degree object as in \thmref{thm:pure-infinite-Dynkin}. Its restriction to every finite initial segment containing all three neighbors of the branch vertex is decomposable.
\end{prp}

\begin{proof}
Take two copies of an infinite-dimensional separable Hilbert space $K$ and an orthonormal basis $(e_i)_{i\ge1}$ in the first copy. Choose linearly independent unit vectors $u_i$ in the second copy such that every point of a countable dense subset of its unit sphere is a subsequential limit. This can be done by taking a dense sequence with repeated terms and perturbing its $i$th term by less than $1/i$ to avoid the span of the previous vectors. Choose positive numbers $r_i$ with
\[
 r_i\ge i\left(1+\left(\sum_{j<i}r_j^2\right)^{1/2}\right).
\]
Put $f_i=r_i u_i$, let $F_n$ be the span of the first $n$ vectors $(e_i,f_i)$, and put $L_n=F_n^\perp$ in $K\oplus K$. Use the two coordinate spaces at the two short leaves, $K\oplus K$ at the branch vertex, and the descending chain $L_1\supset L_2\supset\cdots$ on the long arm. All maps are inclusions.

Any endomorphism is given by a block diagonal operator at the branch vertex preserving the $L_n$. Its adjoint, say $A\oplus B$, preserves every $F_n$. Writing $A e_i=\sum_{j\le i}a_{ji}e_j$, this implies $B f_i=\sum_{j\le i}a_{ji}f_j$. Hence
\[
 \|Bu_i-a_{ii}u_i\|
 \le r_i^{-1}\|A\|\left(\sum_{j<i}r_j^2\right)^{1/2}
 \le \|A\|/i.
\]
The numbers $a_{ii}$ are bounded. Along a subsequence converging to any prescribed vector of the dense subset, take a further subsequence on which $a_{ii}$ converges. This shows that $B$ preserves the line of each such vector. By continuity it preserves every line and is scalar. Independence of the $f_i$ forces $A$ to be the same scalar. Each inclusion makes the component at its source unique, proving transitivity.

The branch row is surjective since it contains the two coordinate inclusions. Compactify at the branch vertex with a positive compact injection diagonal in the chosen basis on the first coordinate and in any orthonormal basis on the second. Reflection gives the stated cohomology. On a finite initial segment with vertices on the arm up to $L_n$, the orthogonal projection onto the line of $(e_{n+1},0)$ preserves both coordinate axes and all the $L_j$ for $j\le n$. It commutes with the compact operator, so it induces a nonzero proper idempotent also after compactification. The finite restriction contains every neighbor of the branch vertex, so restriction commutes with reflection. The idempotent still splits after reflection, proving decomposability.
\end{proof}

\subsection{The longest nonzero path and the three-vertex cycle}

\begin{prp}\label{prp:longest-path}
Let $X$ be a transitive bounded object on $C_m$ with zero monodromy, and let $p:U_i\to U_j$ be a longest nonzero path in its evaluation diagram in $\K^b(\hb)$. If $\HHom(U_j,U_i)$ contains a map $b$ such that $bp\ne0$ or $pb\ne0$, then $X$ is a shift of a finite-dimensional representation. In particular this conclusion holds if $p$ has a nonzero component between two Hilbert stalks of the same cohomological degree, or between two torsion summands of the same degree.
\end{prp}

\begin{proof}
The length of $p$ is less than $m$. For a vertex $t$ on the path let $p_{it}$ and $p_{tj}$ be the two segments, with identities at the endpoints. Set $f_t=p_{it}b p_{tj}$ on the path and set all other components to zero. These commute with internal arrows by associativity. They commute at either boundary because a path extending $p$ by one arrow is zero. This also applies when the arrow into the first vertex and the arrow out of the last vertex are the same. Thus $f$ is an endomorphism of the evaluation diagram and is a common scalar by \lemref{lem:lift-evaluation} and transitivity.

If one of $bp$ or $pb$ is nonzero, this scalar $\lambda$ is nonzero. Every vertex off the path is then zero. Every segment $p_{it}$ is invertible with inverse $\lambda^{-1}b p_{tj}$, and maximality of $p$ makes the remaining arrow zero when the path uses every vertex. The endomorphism algebra of the diagram is therefore $\End(U_i)$, so $U_i$ is a shift of a one-dimensional Hilbert space by \lemref{lem:HilbSchur}. The resulting path diagram of stalks lifts by \lemref{lem:lift-evaluation}. For the last assertion, project and include the indicated summands. In the Hilbert case one can choose a rank-one reverse map detecting the specified component of $p$. In the torsion case use \lemref{lem:torsion-detect}(1) with the domain of the reverse map equal to the target of that component. In both cases this gives $pb\ne0$.
\end{proof}

\begin{prp}\label{prp:C3-ranges}
The following conditions are equivalent.
\begin{enumerate}
\item There is a transitive pair of operator ranges in an infinite-dimensional separable Hilbert space.
\item The left heart on $C_3$ has a transitive object with values $JH_1,JH_2,T$ in cyclic order, where $H_1,H_2$ are nonzero Hilbert spaces and $T$ is nonzero torsion.
\item The left heart on $C_3$ has a transitive object which is not a finite-dimensional Hilbert representation.
\end{enumerate}
In this case there are full-support transitive zero-monodromy examples in the left heart on every $C_m$ with $m\ge3$.
\end{prp}

\begin{proof}
For (1) $\Rightarrow$ (2), use the inward $A_3$ representation in \thmref{thm:A3-ranges}(2). Reflect at one of its leaves, which is a source. The arrow there is an injective dense-range map between Hilbert spaces with proper range, so its cone has precisely one nonzero left cohomology object, a nonzero torsion object in degree zero. This gives a transitive left-heart representation of the oriented path with values $JH_1,JH_2,T$. Add the zero return arrow. The endomorphism equations in the heart are those of the path. Thus the object is transitive and its monodromy is zero. The implication (2) $\Rightarrow$ (3) is immediate.

Suppose (3) holds. All three vertex objects are nonzero by \corref{cor:A2-finite}. By \thmref{thm:cyclic-common}, neither the Hilbert parts nor the torsion parts can be nonzero at all three vertices. Thus there are vertices of pure Hilbert and pure torsion types. If one vertex is mixed, the cyclic order mixed--Hilbert--torsion is impossible: a nonzero map from the Hilbert summand of the mixed vertex into its torsion summand gives a nonscalar endomorphism supported there. It kills the incoming arrow and is killed by the outgoing one, since maps from torsion to Hilbert stalks vanish. Such a nonzero map exists by composing a functional with $J\mathbb C\to T$ represented by a vector outside the range of a torsion presentation. In the remaining orders the diagram is
\[
 JH\xrightarrow{a} M\xrightarrow{b} T\xrightarrow{0} JH
\]
with $T$ nonzero torsion. Deleting the closing arrow preserves the endomorphism algebra in the heart. Then $b$ is epic by \prpref{prp:sink-epi-torsion}, and $a$ is monic, since a nonzero kernel of $a$ would give an endomorphism supported at the Hilbert source.

Reflect at the sink $T$. In the new orientation the object is still in the heart and has diagram $JH\to M\leftarrow K$, where $K=\Ker b$. If $M$ is Hilbert, then $K$ is Hilbert. The result is already a transitive inward $A_3$ Hilbert representation, with infinite-dimensional middle space because it has a nonzero torsion quotient. If $M$ has a nonzero torsion summand, then $R=\Coker a$ is nonzero since $a$ is monic. If $K$ had a nonzero torsion summand, \lemref{lem:torsion-codetect} would give a nonzero map from $R$ to that summand. Composing with $M\to R$ and $K\to M$ gives a nonscalar supported endomorphism of the original path, which is impossible. Therefore $K$ is Hilbert. The incoming row into $M$ is epic by \prpref{prp:sink-epi-torsion}. Its kernel is a Hilbert stalk, so reflection at $M$ gives a transitive outward $A_3$ Hilbert representation. Some vertex is infinite-dimensional because $M$ is a quotient of $JH\oplus K$ and has nonzero torsion. Taking adjoints gives a transitive inward $A_3$ Hilbert representation. In either case \thmref{thm:A3-ranges} gives (1).

To obtain the longer cycles one can insert copies of a Hilbert stalk along either nonzero arrow of the path, joined by identities, and retain the zero closing arrow. The identity arrows uniquely determine the endomorphisms on the inserted vertices.
\end{proof}

\begin{rmk}\label{rmk:C3-folding-obstruction}
For the object $X$ used in the $C_4$ construction, identifying vertices modulo three instead gives a nonscalar endomorphism in the evaluation diagram. Indeed, $X_2\simeq T[-1]$ for the nonzero torsion object just computed. Since $X_5=V_5$ is an infinite-dimensional Hilbert stalk, there is a nonzero class in $\Ext^1_{\A}(T,J V_5)$. To see this, use a positive presentation $D$ of $T$ and take an isometric embedding of its source into $V_5$. Such a map does not factor boundedly through $D$, which is not bounded below. Thus the class is nonzero as a map $X_2\to X_5$. Support this component at the vertex combining $2$ and $5$. It commutes with the incoming arrow because $\HHom_{\K^b(\hb)}(X_1,X_5)=0$, and with the outgoing arrow because that arrow vanishes on $X_5$. The resulting nonscalar endomorphism lifts by \lemref{lem:lift-evaluation}.
\end{rmk}

\begin{prp}\label{prp:C3-three-pure-values}
Suppose a transitive bounded object on $C_3$ has full support, the left cohomology at each vertex is concentrated in a single degree, and at least two cohomological degrees occur. Then there exists a transitive pair of operator ranges. Conversely, such a pair gives a zero-monodromy transitive object on $C_3$ satisfying these conditions.
\end{prp}

\begin{proof}
In the evaluation diagram any nonzero arrow preserves cohomological degree or decreases it by one, and only torsion can be the source of a degree decrease. Some arrow is zero because the degrees are not all equal. The other two are nonzero by transitivity and full support. Delete the zero arrow. The original diagram is isomorphic to the zero-return extension of this path, and the isomorphism lifts by \lemref{lem:lift-evaluation}. The path restriction is transitive, since extending by zero gives a section of the restriction map on endomorphisms.

Suppose the first arrow decreases degree. Its source has no Hilbert summand, since such a summand is projective and its projection would be a supported endomorphism. Up to shift the arrow is an extension class $T[-1]\to Y$ with $T$ torsion, represented by $0\to Y\to F\to T\to0$. Source reflection gives a leaf sink $F$ with incoming map $Y\to F$. This map has nonzero cokernel $T$. Proposition~\ref{prp:sink-epi-torsion} therefore forces $F$ to be Hilbert. Its subobject $Y$ is Hilbert as well, since torsion has no nonzero map to a Hilbert stalk. In particular the second nonzero arrow cannot decrease degree. The reflected fork is $F\leftarrow Y\to Z$. If $Z$ is Hilbert, this is an ordinary fork. If $Z$ has torsion, the sink criterion makes $Y\to Z$ epic. Reflection there gives a directed path $\Ker(Y\to Z)\to Y\to F$ in the heart. Extending this path by a zero return arrow preserves transitivity by \corref{cor:zero-arrow}, since negative morphisms in the heart vanish. The resulting object is nonclassical since $F$ has a nonzero torsion quotient. Proposition~\ref{prp:C3-ranges} now gives a transitive pair.

Suppose only the second arrow decreases degree. Write the path as $M[-1]\xrightarrow{a}N[-1]\xrightarrow{\beta}Y$. At the sink $Y$ the incoming map on its cohomological degree is zero, so the sink criterion forces $Y$ to be Hilbert. Write $N=JH\oplus T$ and let $q:N\to JH$ be the projection. If $H\ne0$ and $qa=0$, the projection onto $JH$ is a supported endomorphism at the middle vertex, since $\beta$ kills the projective summand. If $qa\ne0$, it is nonzero on the Hilbert summand of $M$. Choose a rank-one $c:JH\to M$ into that summand with $cqa\ne0$. The components $cqa,acq,0$, with shifts understood, give a nonscalar endomorphism: $\beta ac=0$ by projectivity of $JH$. Hence $N=T$ is pure torsion.

Represent $\beta$ by $0\to Y\to F\to T\to0$. If $a$ is not epic, its cokernel $R$ is nonzero torsion. A nonzero composite $F_{\rm tor}\to F\to T$ would, by \lemref{lem:torsion-detect}(1), give a nonzero composite $T\twoheadrightarrow R\to F_{\rm tor}\to T$. This endomorphism at the middle vertex kills $a$ and is killed by $\beta$. Thus $F_{\rm tor}$ lies in $Y$ and vanishes, so $F$ is Hilbert. Reflect first at $Y$ and then at the middle vertex. After a common shift the result is $M\xleftarrow{p}L\xrightarrow{q'}F$, where $L$ is the kernel of the epic row $M\oplus F\to T$. The kernel of $p$ identifies with $Y$, and $q'$ restricts to its inclusion into $F$ up to sign. Choose $j:J\C\to Y\subset L$ and a functional $\ell:F\to J\C$ with $\ell q'j=1$. The components $0,j\ell q',q'j\ell$ give a nonscalar endomorphism, a contradiction.

If $a$ is epic and $M$ has a nonzero Hilbert summand, every nonzero kernel of $a$ receives a nonzero map from $M$: compose a functional on that summand with a nonzero vector of the kernel as in the proof of \lemref{lem:torsion-codetect}. This gives a supported endomorphism at the source. A zero kernel would identify $M$ with the pure torsion object $T$. Thus $M$ is pure torsion.
Its kernel $J K=\Ker a$ is Hilbert, since a nonzero torsion summand of the kernel would receive a nonzero map from $M$ and give a supported endomorphism. Also $K\ne0$, since an invertible first arrow reduces the evaluation endomorphism algebra to that of the last arrow, which is excluded by \corref{cor:A2-finite}. Reflection at $M[-1]$ now gives an outward fork with center $T[-1]$ and leaves $JK,Y$ in degree zero. Write the pair of extension classes as a single extension
\[
 0\longrightarrow JK\oplus Y\longrightarrow E\longrightarrow T\longrightarrow0.
\]
Write $\pi:E\to T$ for the quotient. If $E_{\rm tor}\to T$ were nonzero, \lemref{lem:torsion-detect}(1) would give $h:T\to E_{\rm tor}$ with $\pi h\ne0$. The endomorphism $\pi h$ at the source kills both extension classes, since the pullback of the combined extension along $\pi$ splits. This contradicts transitivity. Thus $E_{\rm tor}$ is contained in $JK\oplus Y$. Both summands are Hilbert stalks by the preceding sink argument, so $E_{\rm tor}=0$. Reflection at the source now gives the ordinary inward fork $JK\to E\leftarrow Y$. The Hilbert space of $E$ is infinite-dimensional because $T$ is a nonzero torsion quotient.

In every surviving case an ordinary transitive inward or outward fork with an infinite-dimensional vertex gives a transitive pair, by taking adjoints in the outward case and applying \thmref{thm:A3-ranges}.

Conversely, take the inward fork given by a transitive pair and pass to its adjoint outward fork. Both maps of the outward fork are injective with dense nonclosed range. Reflection at one leaf changes it to a torsion object in degree one. This gives a line $T[-1]\to JH\to JK$. When the zero return arrow is added, the extra term of \corref{cor:zero-arrow} is zero: its source is a degree-zero Hilbert stalk and its target is the initial complex shifted by $[-1]$. The resulting object on $C_3$ is transitive.
\end{proof}

\subsection{A thick subcategory preserving classical almost split morphisms}

Let $Q$ be strongly locally finite and let $\mathcal S_Q$ be the class of objects $T$ of $\iota_Q\D^b(\rep^+(Q))$ appearing as the last terms of classical almost split triangles
\[
 U\longrightarrow E\xrightarrow{r}T\xrightarrow{\delta}U[1].
\]
Write $H^\vee$ for the continuous linear dual of a Hilbert space $H$. For $T\in\mathcal S_Q$, choose a bounded representative $P$ by finite sums of path projectives. Write $\nu P$ for its image under the Nakayama functor on path projectives. The identification $\nu P\simeq U[1]$ follows from the almost split triangle formulas of Bautista, Liu and Paquette \cite[Lemma 2.5 and Theorem 7.5]{BLP}. Here are the two cases, up to shift. If $T=P_x$, the triangle starts at $I_x[-1]$. If $T=M$ is a nonprojective indecomposable with minimal presentation $P^{-1}\to P^0\to M$, the translate is the kernel of $\nu P^{-1}\to\nu P^0$. This map is epic: at $x$ its cokernel is the dual of $\HHom(M,P_x)$. A nonzero map $M\to P_x$ would have projective image by heredity, so its epimorphism onto that image would split. This would make $M$ projective. Hence $\nu P\simeq(D\operatorname{Tr}M)[1]$.

For a bounded Hilbert complex $Z$, set $C_P(Z)=\HHom^\bullet_{\HH_Q}(P,Z)$. It is termwise a finite sum of vertex Hilbert spaces. The projective and injective adjunctions identify
\[
 \HHom^\bullet_{\HH_Q}(P_x,Z)\simeq Z_x,\qquad
 \HHom^\bullet_{\HH_Q}(Z,I_x)\simeq Z_x^\vee .
\]
In particular the path injectives are strictly injective. For a finite sum $F$ of path projectives let $\operatorname{tr}_F:\HHom(F,\nu F)\to\C$ be the sum of the evaluations on the matching summands. For $f$ of degree $-r$ and $g$ of degree $r$ the pairing on Hom complexes is
\[
 \langle f,g\rangle
 =\sum_i(-1)^i\operatorname{tr}_{P^i}(g^{i-r}f^i).
\]
Naturality of the vertex adjunctions gives cyclicity of the trace with respect to maps of path projectives. Thus for $f$ of degree $-r-1$,
$\langle f,dg\rangle=(-1)^{r+1}\langle df,g\rangle$.
Consequently $\HHom^\bullet_{\HH_Q}(Z,\nu P)\simeq C_P(Z)^\vee$ as complexes. These complexes compute derived morphisms by bounded injectivity and projectivity. The pairing descends to the derived category because both Hom complexes send strict quasi-isomorphisms in $Z$ to homotopy equivalences of Hilbert complexes.

\begin{thm}\label{prp:relative-criterion}
Let $\mathcal V$ be a full triangulated subcategory of $\D_H^b(Q)$ containing the classical image. For a fixed classical almost split triangle ending at $T$, its second map remains right almost split in $\mathcal V$ if and only if $d^0:C_P^0(Z)\to C_P^1(Z)$ has closed range for every $Z\in\mathcal V$. Equivalently, all the differentials of $C_P(Z)$ have closed range for every $Z\in\mathcal V$.
\end{thm}

\begin{proof}
Let $\lambda$ be evaluation at $\id_T$ under the dual pairing. Since $C_P(T)$ is termwise finite-dimensional, the pairing at $T$ is perfect. With $J=\operatorname{rad}\End(T)$ we have
\[
 \delta J=0,\qquad \End(T)/J=\C,\qquad \delta\ne0.
\]
Thus $b\mapsto\lambda(\delta b)$ factors through a nonzero functional on $\C$, so $\lambda(\delta)\ne0$.

Assume $d^0$ has closed range for every $Z$. If $f:Z\to T$ has no right inverse, then $fg\in J$ for every $g:T\to Z$. Hence $\lambda(\delta fg)=0$. By naturality the functional representing $\delta f$ belongs to
\[
 (\ker d^0)^\perp=\operatorname{ran}((d^0)^\vee).
\]
Thus $\delta f=0$, and triangle exactness gives $f=rh$.

For the converse, suppose $r$ is right almost split in $\mathcal V$. The first map $U\to E$ is then left almost split in $\mathcal V$. For completeness, if $a:U\to W$ is a nonsection and $a[1]\delta\ne0$, complete $a[1]\delta$ to a triangle with second map $E'\to T$. This second map is a non-retraction and factors through $r$. The triangle morphism axiom gives $c:W\to U$ with $(ca)[1]\delta=\delta$. The element $ca$ is a nonunit of the local algebra $\End(U)$, so $1-ca$ is invertible, a contradiction. It follows that $a[1]\delta=0$, which is the required left factorization property.

If $\operatorname{ran}d^0$ is not closed, take
$\ell\in(\ker d^0)^\perp\setminus\operatorname{ran}((d^0)^\vee)$.
Its class $h:Z\to U[1]$ satisfies $h\ne0$ and $\lambda(hg)=0$ for all $g:T\to Z$. Complete $h$ to a triangle $Z\xrightarrow{h}U[1]\xrightarrow{a}W\to Z[1]$. Since $a$ is a nonsection, the shifted left almost split property gives $a\delta=0$. Exactness yields $\delta=hg$ for some $g$, contradicting $\lambda(\delta)\ne0$. Replacing $Z$ by $Z[i]$ gives the criterion in degree $i$.

\end{proof}

\begin{cor}\label{cor:relative-closed-class}
For arbitrary strongly locally finite $Q$, the full thick subcategories containing the classical image and preserving its right almost split morphisms are precisely those whose objects $Z$ satisfy
\[
 \operatorname{ran} d^i_{C_P(Z)}\text{ is closed for every }T\in\mathcal S_Q
 \text{ and }i\in\Z .
\]
Here $P$ is a bounded representative of $T$ by finite sums of classical path projectives.
\end{cor}

\begin{proof}
Apply \thmref{prp:relative-criterion} to every classical almost split triangle. All classical right almost split morphisms have a right-minimal summand, and the factorization through that summand implies the factorization through the original morphism.
\end{proof}

\begin{thm}\label{thm:relative-AR}
The full subcategory
\[
 \mathcal U_Q=\bigl\{Z\in\D_H^b(Q):
     \dim_\C\HHom(T,Z[i])<\infty
     \text{ for all }T\in\mathcal S_Q\text{ and }i\in\Z\bigr\}
\]
is thick, contains the classical category, and preserves all its right almost split morphisms. For some connected strongly locally finite quivers it contains transitive objects with infinite-dimensional Hilbert space at every vertex.
\end{thm}

\begin{proof}
The long exact sequences of $\HHom(T,-)$ prove thickness. The classical image belongs to $\mathcal U_Q$ by its Hom-finiteness. For $Z\in\mathcal U_Q$, the quotient $\ker d^1/\operatorname{ran}d^0$ of $C_P(Z)$ has finite algebraic dimension. Choose a finite-dimensional linear complement $L$ to $\operatorname{ran}d^0$ in $\ker d^1$. The bounded bijection
\[
 (C_P^0(Z)/\ker d^0)\oplus L\longrightarrow\ker d^1
\]
is an isomorphism of Hilbert spaces by the bounded inverse theorem. In particular $\operatorname{ran}d^0$ is closed. Apply \corref{cor:relative-closed-class}.

We construct a connected example. Take vertices $n\in\Z$ and two arrows from $n+1$ to $n$ for every $n$. Let $\Omega$ be the set of infinite binary words with only finitely many letters equal to $1$, and put $H=\ell^2(\Omega)$. With its canonical basis define $S_i e_\omega=e_{i\omega}$ for $i=0,1$. Put $X_n=H$ and use $S_0,S_1$ as the arrow maps at every step. The row $(S_0,S_1):H\oplus H\to H$ is unitary. An endomorphism $(T_n)$ satisfies $T_n=\sum_i S_i T_{n+1}S_i^*$. Iterating this identity shows that $T_n$ commutes with every matrix unit acting on a finite prefix of the word. The prefix projections force $T_n$ to be diagonal in the word basis. Prefix permutations relate any two eventually zero words and force the diagonal entries to be equal. The intertwining equations identify the scalars at the vertices. Thus $X$ is transitive.

For each vertex $v$, the arrow differential \eqref{eq:derivation} for $X$ and the simple $S_v(\C)$ is, up to sign, the continuous dual of the unitary row at $v$. Hence all shifted morphisms from $X$ to $S_v(\C)$ vanish. The same holds for every finite-dimensional representation by a finite filtration with simple factors. Every vertex of the chosen quiver lies on a left-infinite directed path. Thus the connecting triangles for projectives do not occur in the classical category. The first terms of its other almost split triangles are finite-dimensional, by \cite[Proposition 1.15 and Theorem 7.5]{BLP}. Consequently $\HHom(X,\nu P[i])=0$ for all $i$ and all $T\in\mathcal S_Q$. The dual complex $C_P(X)^\vee$ is exact. Its differentials have closed range because their ranges are kernels. The Hilbert closed-range theorem and duality imply that $C_P(X)$ is exact as well. Therefore $X\in\mathcal U_Q$, as required.
\end{proof}

\begin{prp}\label{prp:discrete-maximal}
If $Q$ has no arrows, $\mathcal U_Q$ is the largest thick subcategory of $\D_H^b(Q)$ containing the classical image in which all classical right almost split morphisms are preserved. In this case $\mathcal U_Q$ consists precisely of the bounded objects whose vertex left cohomology objects are finite-dimensional Hilbert stalks.
\end{prp}

\begin{proof}
For an arrowless quiver the derived category is described vertexwise by bounded Hilbert complexes, with a common bound on their degrees for each object. The classical objects are those given by finite-dimensional complexes of finite vertex support. The nonzero indecomposable classical objects are the shifts of $S_v(\C)$, and their right almost split maps are $0\to S_v(\C)[n]$. The description of $\mathcal U_Q$ follows from its tests on these stalks. For a torsion summand $[H\xrightarrow D H]$, the space $\HHom_{\A}(J\C,[H\xrightarrow D H])=H/\operatorname{ran}D$ is infinite-dimensional: a bounded operator range of finite algebraic codimension would be closed by the bounded inverse theorem with a finite-dimensional supplement. An infinite-dimensional Hilbert stalk also fails the corresponding test, whereas finite-dimensional Hilbert stalks pass all of them. Theorem~\ref{thm:relative-AR} gives preservation in $\mathcal U_Q$.

For maximality let $\mathcal V$ be any such thick subcategory and let $X\in\mathcal V$. It contains each vertex summand of $X$, since there are no arrows. By the degree splitting in $\K^b(\hb)\simeq\D^b(\A)$, it also contains each shift of a vertex cohomology summand of $X$. Suppose it contains a nonzero torsion object $T=[H\xrightarrow D H]$ at a vertex, with $D$ positive injective of dense nonclosed range. There is a nonzero map $T\to S_v(\C)[1]$, since the continuous dual of $D$ is not surjective by the Hilbert closed-range theorem. But $\HHom(S_v(\C)[1],T)=0$, by injectivity of $D$ or the left $t$-structure. This contradicts the right almost split property of $0\to S_v(\C)[1]$. Finally, if $\mathcal V$ contains an infinite-dimensional Hilbert stalk at a vertex, fullness and closure under cones supply the nonzero torsion object given by a positive injective compact diagonal operator on that space. This again gives a contradiction. Thus $\mathcal V\subseteq\mathcal U_Q$.
\end{proof}

\begin{thm}\label{thm:finite-Dynkin-maximal}
If $Q$ is a finite Dynkin quiver, the classical image equals $\mathcal U_Q$ and is the largest full thick subcategory containing the classical image and preserving its right almost split morphisms.
If $Q$ is any disjoint union of finite Dynkin quivers, $\mathcal U_Q$ is again the largest such subcategory. Its objects are the bounded objects whose restrictions to individual components are classical.
\end{thm}

\begin{proof}
Let $\mathcal V$ be such a subcategory. The path projectives $P_v(\C)$ are targets of classical almost split triangles, by \cite[Theorem 7.5]{BLP} for finite $Q$. Their test complexes are the evaluations at the vertices. Thus \corref{cor:relative-closed-class} forces all vertex differentials of objects of $\mathcal V$ to have closed range. The vertex left cohomology objects are therefore Hilbert stalks. By \prpref{prp:split-evaluations} and closure under summands, it suffices to consider Hilbert representations $X$ in $\mathcal V$.

At a sink $v$, pass to the reflected category and the reflected subcategory. These still have the required preservation property since the equivalence identifies the classical categories by \prpref{prp:classical}. Apply the projective test at $v$ to the reflected object. It implies that the original row $\alpha_X$ has closed range. The degree-one cokernel summand at the new source splits off as a shift of $S_v(H)$, where $H=(\operatorname{ran}\alpha_X)^\perp$. The remaining object is the kernel reflection $\Phi_v^+X$. Indeed, the degree-one Hilbert complement splits as a subcomplex supported at the source, and inclusion of the kernel representation into the remaining complex is a strict quasi-isomorphism.

The space $H$ must be finite-dimensional. Otherwise closure under cones gives the cone of a positive compact diagonal injection on $S_v(H)$ in the reflected subcategory. Its differential at $v$ has nonclosed range, contradicting the projective test. Thus at each sink reflection the summand removed is classical, and the remaining Hilbert representation belongs to the reflected subcategory.

A finite sequence of sink kernel reflections kills every vector-space representation of this finite Dynkin quiver. On finite-dimensional representations this is the nilpotence of a power of the positive Coxeter functor \cite{BGP}. Every vector-space representation is the directed union of its finite-dimensional subrepresentations, since the finite acyclic quiver has only finitely many paths. Kernel reflection commutes with these filtered colimits. Forgetting the Hilbert norms commutes with kernel reflection as well. Hence the same finite sequence kills the remaining Hilbert representation. Undoing the derived reflections expresses $X$ as a finite direct sum of classical objects. This gives $\mathcal V$ equal to the classical image. Since $\mathcal U_Q$ has the preservation property, the conclusion follows.

For a disjoint union, restriction to any component and extension by zero realize the component object as a summand. Hence the objects of $\mathcal V$ restricted to that component form a thick subcategory with the same preservation property, and the preceding argument makes them classical there. Every classical indecomposable $T$ is supported on one component, so the tests defining $\mathcal U_Q$ are finite-dimensional for all objects of $\mathcal V$. Conversely, objects of $\mathcal U_Q$ restrict to $\mathcal U_{Q'}$ on every component $Q'$, since the projectives and the classical almost split triangles are those of the component. The finite Dynkin statement identifies these restrictions with the classical image.
\end{proof}

\begin{prp}\label{prp:Kronecker-pencil}
Let $Q$ be the two-arrow Kronecker quiver and let $\mathcal V$ be a full thick subcategory containing the classical image and preserving its right almost split morphisms. For every Hilbert representation $(A,B):H\rightrightarrows K$ in $\mathcal V$, each nonzero coefficient pair defines a semi-Fredholm operator $L=sA+tB$. If one such operator is Fredholm, the representation is finite-dimensional. In particular, for an infinite-dimensional representation in $\mathcal V$ all pencils have infinite-dimensional kernel and finite-dimensional cokernel, or all have finite-dimensional kernel and infinite-dimensional cokernel.
\end{prp}

\begin{proof}
The classical presentation $P_2\to P_1$ given by the path combination $s a+t b$ is injective and has indecomposable cokernel of dimension vector $(1,1)$. Its test differential is $L$, and the test applies since $Q$ is finite. Hence $L$ has closed range. For every bounded $C:H\to K$, form a vertexwise split self-extension by choosing upper triangular arrow matrices with diagonals $A,A$ and $B,B$, and with off-diagonal entries $C_a,C_b$ satisfying $s C_a+t C_b=C$. Its middle term belongs to $\mathcal V$. The same test now gives closed range for the triangular matrix with diagonal $L,L$ and off-diagonal $C$. By splitting off the invertible part of $L$ in both copies, this is equivalent to closed range of the compression $\ker L\to (\operatorname{ran} L)^\perp$ of $C$. If both spaces were infinite-dimensional, a compact infinite-rank operator between them, extended by zero, would contradict this condition.

Suppose a pencil is Fredholm. An invertible change of arrow basis preserves the classical category and its almost split triangles, so one may take this pencil to be $A$. Add finite-dimensional vertex simples to make its index zero and perturb $A$ by a finite-rank operator to make it invertible. These operations preserve membership in $\mathcal V$. Indeed, two arrow pairs differing by finite-rank operators agree on a common finite-codimensional closed source subspace with the whole target unchanged. The common subrepresentation has finite-dimensional quotients on both sides. The two strict short exact sequences give the assertion.

After identifying the vertices the new pair is $(I,D)$ on a space $G$. For every $z\in\C$, the operator $D-zI$ at both vertices defines an endomorphism. Its cone belongs to $\mathcal V$, and vertex projective tests force its differential to have closed range. By \prpref{prp:split-evaluations} its kernel and cokernel representations, up to shift, are summands. On each of them the arrows are $(I,zI)$. Infinite multiplicity would allow a compact diagonal injection at both vertices whose cone fails the vertex test. Thus $D-zI$ is Fredholm for every $z$. If $G$ were infinite-dimensional, the spectrum of $D$ in the unital complex Calkin algebra would be nonempty, contradicting Atkinson's theorem \cite[Theorem 1.4.16]{Murphy}. This proves the finite-dimensional assertion. Finally the upper and lower semi-Fredholm loci are open. In the absence of Fredholm points their inverse images in the complex projective line are disjoint open sets covering it. Connectedness proves the last assertion.
\end{proof}

\begin{lem}\label{lem:long-pencil}
Let $A,B:H\to K$ be bounded operators. Suppose every $sA+tB$, for $|s|^2+|t|^2=1$, has closed range and finite-dimensional kernel. For all sufficiently large $n$, the following closed subspace is finite-dimensional:
\[
 E_{n+1}=\{(x_0,\ldots,x_n)\in H^{n+1}: A x_j=B x_{j+1}\ (0\le j<n)\}.
\]
\end{lem}

\begin{proof}
The assertion is immediate for finite-dimensional $H$. Otherwise there is $c>0$ such that for every unit weakly null sequence $y_k$ and every sequence of unit coefficient pairs $(s_k,t_k)$,
\[
 \liminf_k\|(s_k A+t_k B)y_k\|\ge c.
\]
Indeed, each fixed pencil is bounded below on the orthogonal complement of its finite-dimensional kernel. This lower bound, halved, works on that same complement throughout a neighborhood of the coefficient pair. Take a finite subcover and the minimum of its bounds. The projections of $y_k$ onto the finitely many exceptional spaces all tend to zero in norm.

For $x\in E_{n+1}$ associate the homogeneous polynomial
\[
 u(z,w)=\sum_{j=0}^n \binom{n}{j}z^{n-j}w^j x_j.
\]
The chain equations say $A\partial_z u=B\partial_w u$. Put $M=\max_{|z|^2+|w|^2=1}\|u(z,w)\|$. For fixed $n$, $M$ bounds the product norm of $x$ up to a constant depending only on $n$: evaluate $u(1,w)$ at $n+1$ distinct unit complex numbers and invert the scalar Vandermonde matrix.

Choose a maximizing unit vector $v$ and a unit vector $h$ orthogonal to it in $\C^2$. Set $f(\zeta,\eta)=u(\zeta v+\eta h)$. Homogeneity gives $\partial_\zeta f(1,0)=n u(v)$ and $\|f(1,\eta)\|\le M(1+|\eta|^2)^{n/2}$. For $n\ge1$, Cauchy's estimate on the circle of radius $n^{-1/2}$ yields
\[
 \|\partial_\eta f(1,0)\|\le \sqrt{en}\, M .
\]
Writing $L_v=\overline v_1 A-\overline v_2 B$ and likewise for $h$, the transformed differential equation gives
\[
 n L_v u(v)=-L_h\partial_\eta f(1,0).
\]
Consequently $\|L_v u(v)\|\le (\|A\|+\|B\|)\sqrt{e/n}\,M$.

If $E_{n+1}$ is infinite-dimensional, take an orthonormal sequence $x^{(k)}$ in it. Its coordinate sequences are weakly null. For their maximizing vectors $v_k$ and maxima $M_k$, the vectors $u_k(v_k)/M_k$ are weakly null unit vectors: the polynomial has finitely many bounded scalar coefficients and the Vandermonde estimate bounds $M_k$ away from zero. The two estimates imply $c\le(\|A\|+\|B\|)\sqrt{e/n}$. This is impossible for all sufficiently large $n$.
\end{proof}

\begin{thm}\label{thm:Kronecker-maximal}
For the two-arrow Kronecker quiver the classical image is the largest full thick subcategory containing it and preserving its right almost split morphisms. The same largest-subcategory assertion holds for $\mathcal U_Q$ if every component is either finite Dynkin or a two-arrow Kronecker quiver.
\end{thm}

\begin{proof}
Let $\mathcal V$ have the stated properties. The vertex projective tests and \prpref{prp:split-evaluations} reduce the assertion to Hilbert representations $(A,B):H\rightrightarrows K$ in $\mathcal V$. Suppose such a representation is infinite-dimensional. By \prpref{prp:Kronecker-pencil} every unit pencil has the same infinite index sign. We may assume that its kernel is finite-dimensional for every unit pair. Indeed, the continuous dual, with reversed complex degrees, takes the positive-index case to this case on the opposite quiver. It is a contravariant strict derived equivalence by Hilbert reflexivity and vertexwise strict exactness. It preserves the classical image here, and the first and second maps of each classical almost split triangle retain the left and right almost split properties together, by the triangle argument in \thmref{prp:relative-criterion} and its dual.

Set $E_0=K$, $E_1=H$, and take $E_{n+1}$ as in \lemref{lem:long-pencil}. For $m\ge2$ let $p_m,q_m:E_m\to E_{m-1}$ delete the last and first coordinates, respectively. The row $(A,-B)$ has kernel $E_2$. For $m\ge2$ the row $(q_m,-p_m)$ on $E_m\oplus E_m$ has kernel canonically isomorphic to $E_{m+1}$: its two windows agree on their overlap. The isomorphism and its inverse are bounded since each uses finitely many coordinate maps. Under it the two projections are $p_{m+1},q_{m+1}$.

Every one of these rows has closed range of finite codimension. To see this inductively, apply sink reflection to the current representation. Arrow interchanges and changes of sign are exact equivalences preserving the classical image, so the indicated row can be used at each step. In the reflected thick subcategory the vertex test forces the range of the row to be closed. Its orthogonal cokernel splits off as a shifted vertex simple with Hilbert multiplicity, exactly as in \thmref{thm:finite-Dynkin-maximal}. Infinite multiplicity would contradict the same test applied to the cone of a compact diagonal injection. The remaining summand is the kernel reflection with its two projections, providing the next representation to which the argument applies.

Lemma~\ref{lem:long-pencil} gives finite-dimensional $E_m$ for some $m\ge2$. The row from $E_m\oplus E_m$ has finite-dimensional image and finite codimension in $E_{m-1}$, so $E_{m-1}$ is finite-dimensional. Descending to $E_1$ and then using $(A,-B)$ gives finite-dimensional $H$ and $K$, a contradiction. Thus every bounded object in $\mathcal V$ is classical. The assertion on components follows by restriction and extension by zero as in \thmref{thm:finite-Dynkin-maximal}.
\end{proof}

\begin{cor}\label{cor:C3-dual-degrees}
Let $X$ be a full-support zero-monodromy transitive bounded object on $C_3$ which is not a shift of a finite-dimensional representation. Suppose that for every vertex $v$ there is an integer $k_v$ such that its Hilbert stalk summands occur only in degree $k_v$ and its torsion summands only in degree $k_v+1$. Then there exists a transitive pair of operator ranges in infinite dimension.
\end{cor}

\begin{proof}
Apply the degree-reversing continuous dual vertexwise and identify the opposite cycle with $C_3$. This duality preserves transitivity and zero monodromy, and carries classical shifts to classical shifts. A Hilbert summand in degree $d$ becomes Hilbert in degree $-d$. A torsion presentation with injective dense nonclosed differential in degrees $d-1,d$ dualizes to one with injective dense nonclosed differential in degrees $-d,1-d$. Thus its left cohomology is torsion in degree $1-d$. The vertex decompositions in the hereditary left heart now show that each dual vertex has cohomology concentrated in degree $-k_v$. Apply \prpref{prp:C3-ranges} if these degrees coincide and \prpref{prp:C3-three-pure-values} otherwise.
\end{proof}

\begin{prp}\label{prp:C3-top-run}
Let $X$ be a full-support transitive bounded object on $C_3$, and let $d$ be its highest vertex cohomological degree. Suppose all nonzero terms in degree $d$ are torsion. Retain these terms and the nonzero degree-$d$ arrow maps between them. Each connected component is a path $v_1,\ldots,v_r$ with $r=1$ or $2$. Write $T_j=\hl d(X_{v_j})$, let $u_j:T_1\to T_j$ be the path map, with $u_1=1$, and put $p=u_r$. For the successor $w_j$ of $v_j$ in the cycle put $Y_j=\hl{d-1}(X_{w_j})$. In a splitting of the vertex complexes let $\beta_j\in\Ext^1_{\A}(T_j,Y_j)$ be the degree-decreasing arrow component. Form the extension
\[
 0\longrightarrow\bigoplus_jY_j\longrightarrow E
   \xrightarrow{\pi}T_1\longrightarrow0
 \qquad\text{of class }(u_j^*\beta_j)_j .
\]
Then $p\pi$ vanishes on $E_{\rm tor}$. Moreover, at least one $u_j^*\beta_j$ has nonzero projection to the extension group with target the Hilbert summand of $Y_j$.
\end{prp}

\begin{proof}
The common-torsion obstruction in \thmref{thm:cyclic-common} excludes three occupied vertices in degree $d$. Thus the stated paths exhaust the possibilities and $p\ne0$. Write $t_j:T_j\to T_r$ for the remaining path, so $t_ju_j=p$. If $p\pi$ is nonzero on $E_{\rm tor}$, \lemref{lem:torsion-detect}(1) gives $h:T_r\to E_{\rm tor}\subset E$ with $p\pi h\ne0$. At vertex $v_j$ use $f_j=u_j\pi h t_j$ on $T_j$ and zero on all other summands. These maps commute with the degree-preserving arrows along the path, and the boundary degree-preserving arrows on these terms vanish. No arrow component enters the highest degree from below. Finally each degree-decreasing composite $\beta_j f_j$ vanishes, since pulling the combined extension back along its own epimorphism splits it. Heredity excludes further degree changes. This is an endomorphism of the evaluation diagram, nonzero at $v_r$ and zero at a vertex outside the path. It contradicts \lemref{lem:lift-evaluation}.

If all the projected Hilbert-target classes vanish, the extension is a direct sum of the Hilbert summands of the kernel and an extension $E'$ of $T_1$ by torsion. Every map from $E'$ to a Hilbert stalk vanishes: it kills the torsion kernel, then factors through the torsion quotient. Thus $E'$ is torsion. Its map to $T_1$ is epic, contradicting $p\ne0$ and the first assertion.
\end{proof}

\begin{cor}\label{cor:C3-bottom-Hilbert}
At the lowest nonzero vertex cohomological degree $b$ of a full-support transitive bounded object on $C_3$, some vertex has a nonzero Hilbert summand. More precisely, if degree $b$ contains torsion, consider the paths formed by the torsion summands and the nonzero maps between them in that degree. Each path has a vertex whose predecessor has a nonzero Hilbert summand in degree $b$. If a path consists of just one vertex $v$, the component from the predecessor's Hilbert summand onto the torsion summand at $v$ is an epimorphism in $\A$, with Hilbert kernel.
\end{cor}

\begin{proof}
If degree $b$ contains torsion, the dual diagram has highest degree $1-b$, occupied precisely by the dual torsion presentations of those bottom torsion summands. The nonzero arrow maps on these terms reverse the original torsion paths. The Hilbert summands in the next lower dual degree $-b$ are exactly the duals of the degree-$b$ Hilbert summands. The last assertion of \prpref{prp:C3-top-run} therefore supplies a predecessor as claimed. If degree $b$ contains no torsion the first assertion is immediate.

For a singleton path in the dual, $p=1$ and hence $E_{\rm tor}$ lies in $Y_1$. It equals the torsion summand of $Y_1$ as a subobject of $E$, since all maps from torsion to Hilbert stalks vanish. Pushout to the Hilbert quotient of $Y_1$ gives an extension with Hilbert middle term $E/E_{\rm tor}$. In vertex splittings induced by dualizing the original splittings, its class is the dual of the original component $a:JH\to T$ from the predecessor into the indicated torsion summand. Indeed, after the common degree shift, the dual component is $T'[-1]\to JH^\vee$ for the dual torsion presentation $T'$. Its cone is the Hilbert middle term just obtained. Dualizing the cone triangle gives a triangle $JK\to JH\xrightarrow{a}T\to JK[1]$ for a Hilbert space $K$. Its heart sequence proves the epimorphism and identifies its kernel.
\end{proof}

\begin{prp}\label{prp:two-bottom}
Suppose the lowest vertex cohomology of a full-support transitive object on $C_3$ has a torsion path $T_1\xrightarrow{t}T_2$ with $t\ne0$. Fix vertex splittings. Write $f:JH_0\to T_1$ and $g:JH_1\to T_2$ for the Hilbert-to-torsion components on the two incoming arrows. Then $(t,g):T_1\oplus JH_1\to T_2$ is epic. If $\ker t$ has a nonzero torsion summand, $f$ is epic as well.
\end{prp}

\begin{proof}
At either vertex let $R$ be the cokernel of the degree-preserving incoming row projected onto its torsion summand $T$, and write $q:T\to R$. Thus $R$ is torsion. The only further component entering $T$ can come from the torsion summand $S$ one degree higher at its predecessor. Write its class as $\gamma\in\Ext^1_{\A}(S,T)$, allowing $S=0$. Represent $q_*\gamma$ by
\[
 0\to R\xrightarrow{i}E\to S\to0 .
\]
Then $E$ is torsion, and $(iq)_*\gamma=0$. Suppose $R\ne0$ and the kernel of the outgoing map on $T$ contains a nonzero torsion subobject $L$. By \lemref{lem:torsion-codetect} there is $h:E\to L$ with $hi\ne0$. The composite $T\xrightarrow{hiq}L\hookrightarrow T$, extended by zero on all other summands, defines a nonzero supported endomorphism. It kills both kinds of incoming components and is killed by the outgoing arrow: maps from torsion to Hilbert stalks vanish, and there is no lower degree. This contradicts transitivity. At $T_2$ the outgoing torsion component is zero. Applying the contradiction first with $L=T_2$, then at $T_1$ with $L=(\ker t)_{\rm tor}\ne0$, gives respectively
\[
 \Coker(t,g)=0,\qquad (\ker t)_{\rm tor}\ne0\ \Longrightarrow\ \Coker f=0.
\]
\end{proof}

\begin{thm}\label{thm:outward-ray-maximal}
Let $Q$ be a one-sided infinite path whose arrows eventually point towards infinity. Then $\mathcal U_Q$ is the largest full thick subcategory containing the classical image and preserving its right almost split morphisms. Its objects are precisely the bounded objects whose vertex cohomology groups in the left heart are finite-dimensional Hilbert stalks.
\end{thm}

\begin{proof}
First take $Q$ with all arrows $n\to n+1$, $n\ge0$. Every $P_i$ and every interval $[i,j-1]$, $i<j$, is a classical almost split target up to shift, by \cite[Theorem 7.5]{BLP}: each $I_i$ is finite-dimensional and finitely presented, and the interval has presentation $P_j\to P_i$ with translate $\ker(I_j\to I_i)=[i+1,j]$. In particular the tests for a Hilbert representation $X$ include every path operator $X_{ij}:X_i\to X_j$. The projective tests on complexes are vertex evaluation. Hence \corref{cor:relative-closed-class} and \prpref{prp:split-evaluations} reduce the proof for a preserving thick subcategory $\mathcal V$ to ordinary Hilbert representations $X\in\mathcal V$ with all path images closed. Pointwise finite-dimensional Hilbert representations belong to $\mathcal U_Q$ since each test uses finitely many vertex evaluations. Conversely the projective tests on $\mathcal U_Q$ imply closed vertex differentials and finite-dimensional vertex cohomology.

At each $i$ form the increasing union $D_i=\bigcup_{j\ge i}\ker X_{ij}$, with $X_{ii}=1$. We show $\dim D_i<\infty$. Otherwise let $b$ be the first index with infinite-dimensional $D_b$, and interpret the predecessor space as zero if $b=0$. For $b>0$ note that
\[
 D_b\cap\operatorname{ran}X_{b-1,b}=X_{b-1,b}D_{b-1},\qquad
 \dim X_{b-1,b}D_{b-1}<\infty .
\]
For $b=0$ put all preceding images equal to zero. Some finite interval summand beginning at $b$ can be split off. Indeed choose the first $d\ge b$ at which $\ker X_{b,d+1}$ contains a vector $x$ outside $X_{b-1,b}D_{b-1}$. Put $y=X_{bd}x$. If $y=X_{b-1,d}z$, then $z\in D_{b-1}$ and $x-X_{b-1,b}z\in\ker X_{bd}\subseteq X_{b-1,b}D_{b-1}$, a contradiction. Since $\operatorname{ran}X_{b-1,d}$ is closed, there is a bounded functional at $d$ annihilating it and taking value one on $y$. Pull the functional back along the path on $[b,d]$ to obtain a retraction onto this interval, whose section is generated by $x$ and its path images. Both maps extend by zero outside the interval by the boundary conditions.

Writing $X=I[b,d]\oplus X'$ in these coordinates gives
\[
 \operatorname{ran}X_{ij}=\operatorname{ran}I[b,d]_{ij}\oplus\operatorname{ran}X'_{ij},
 \qquad D_b(X)=\C\oplus D_b(X').
\]
Thus all path images of the complement are closed. Its subspace $D_b$ is still infinite-dimensional. Repeating yields endomorphisms $e_k$ of $X$ projecting onto successive interval summands through $b$. They are pairwise annihilating and each has rank one at $b$. Choose positive $c_k$ so small that $c_k\max_{0\le j\le k}\|(e_k)_j\|\le 2^{-k}$. The sum $\sum_k c_ke_k$ converges in operator norm at each vertex and is an endomorphism. At $b$ it is compact of infinite rank, since it acts by $c_k$ on each of the independent interval lines. Its cone violates the vertex closed-range test in $\mathcal V$. This proves the assertion about $D_i$.

The $D_i$ now form a pointwise finite-dimensional closed subrepresentation $D$. In $Y=X/D$ all arrows are closed embeddings: their kernels vanish by eventual vanishing in the definition of $D$, and adding the finite-dimensional target subspace $D_{i+1}$ preserves closedness of the original arrow image. At each $i$ choose the orthogonal complement $B_i$ to the preceding image in $Y_i$, taking $B_0=Y_0$. Then $Y$ is the sum of the ray representations $P_i(B_i)$, with only finitely many summands at each vertex. Indeed the map from the births up to $j$ to $Y_j$ induced by paths is a bounded isomorphism by induction on $j$. Lift each $B_i$ boundedly to $X_i$ and propagate these lifts along the arrows. Their vertexwise finite sums give a section $Y\to X$. Hence each $P_i(B_i)$ belongs to $\mathcal V$ as a summand of $X$. If $B_i$ were infinite-dimensional, a compact infinite-rank diagonal injection on $B_i$, propagated along this ray, would again give a cone failing the vertex test. Thus all $B_i$ are finite-dimensional, and so are $Y_j$ and $X_j$ for every $j$. This proves $\mathcal V\subseteq\mathcal U_Q$.

For an eventually outward orientation fix a vertex on the uniform tail beyond all exceptional edges. Apply \lemref{lem:tree} to the finite initial path with this vertex fixed. Its reflections are admissible on the whole ray and identify the classical images by \prpref{prp:classical}. They transport the almost split targets and the defining Hom tests of $\mathcal U_Q$. They also preserve the stated pointwise finiteness condition in both directions, since each changed evaluation is the fiber or cone of a map of bounded vertex complexes with finite-dimensional Hilbert cohomology. This proves the result.
\end{proof}

\begin{prp}\label{prp:two-bottom-path}
In the notation of \prpref{prp:two-bottom}, the row $(tf,g):JH_0\oplus JH_1\to T_2$ is epic for every choice of splittings. Let $a:JH_0\to JH_1$ be the Hilbert component of the first arrow. If $t$ is epic, then $tf+ga:JH_0\to T_2$ is epic.
\end{prp}

\begin{proof}
Let $q:T_2\twoheadrightarrow R=\Coker(tf,g)$. If $R\ne0$, then $qt\ne0$ by \prpref{prp:two-bottom}, since $qg=0$. For the incoming classes $\gamma_j\in\Ext^1_{\A}(S_j,T_j)$ take the extension
\[
 0\to R\xrightarrow{i}E\to S_1\oplus S_2\to0,
 \qquad [E]=((qt)_*\gamma_1,q_*\gamma_2).
\]
By \lemref{lem:torsion-codetect} choose $h:E\to T_1$ with $hiqt\ne0$. Set $b=hiq$. Then
\[
 (bt)f=(tb)g=0,\qquad t(bt)=(tb)t,\qquad
 (bt)_*\gamma_1=(tb)_*\gamma_2=0,
\]
since $i_*[E]=0$. The outgoing arrow kills $T_2$. Thus $bt,tb$, extended by zero, define a diagram endomorphism nonzero at the first vertex and zero at the third. Its lift by \lemref{lem:lift-evaluation} contradicts transitivity.

Changing the middle section by $c:JH_1\to T_1$ sends $(f,g)$ to $(f-ca,g+tc)$. For epic $t$, projectivity gives $tc=-g$. The first assertion with this choice yields $\Coker(t(f-ca))=\Coker(tf+ga)=0$.
\end{proof}

The two individual components can be proper even when all the local epimorphism tests in \prpref{prp:two-bottom-path} hold. For example, take $H=\ell^2(\N)$, $De_n=n^{-1}e_n$, $S=\operatorname{Coker}_{\A}(JD)$ and the canonical epimorphism $q:JH\to S$. Use $J(H\oplus H)$ at the first vertex, $JH\oplus S^2$ at the middle vertex and $S^2$ at the last, with zero return arrow. In the displayed splittings put
\[
 a(x,y)=y,\qquad f(x,y)=(qx,0),\qquad
 g(z)=(0,qz),\qquad t=1_{S^2}.
\]
Here the notation specifies matrices of morphisms in $\A$. The two-step map $tf+ga=q\oplus q$ is epic. It factors through the row $(tf,g)$ after every change of middle section, while $f$ and $g$ in the displayed section each have nonzero cokernel. The diagram splits into two nonzero coordinate diagrams: one uses the first coordinate at the initial vertex and the first torsion coordinate thereafter; the other uses the second initial coordinate, the middle Hilbert part and the second torsion coordinate. Thus these local tests alone do not certify transitivity.

\begin{thm}\label{thm:inward-ray-maximal}
For a one-sided infinite path whose arrows eventually point towards its finite end, $\mathcal U_Q$ admits no proper preserving thick enlargement. For the uniform orientation $n+1\to n$, a bounded complex $X$ belongs to $\mathcal U_Q$ precisely when $\operatorname{Fib}(X\to\operatorname{const}X_0)$ has finite-dimensional Hilbert left cohomology at each vertex. The morphism is given by the paths to the terminal vertex $0$.
\end{thm}

\begin{proof}
For the uniform orientation the finitely presented indecomposables are the finite intervals: every finite sum of path projectives has finite total dimension, and representations of a finite directed path decompose into intervals. The projectives are $[0,j]$; none is an almost split target up to shift, since its corresponding path injective has infinite support and is not finitely presented. Each interval $[i+1,j]$, $0\le i<j$, has presentation $P_i\to P_j$ and finite-dimensional translate $\ker(I_i\to I_j)=[i,j-1]$. Thus by \cite[Theorem 7.5]{BLP} the classical tests, up to shifts, are precisely the two-term tests whose values on $X$ are shifts of the cones of the path maps $X_j\to X_i$. The classical derived category is hereditary, so no further indecomposable targets occur.

For any bounded vertex complex $G$, $\operatorname{const}G$ has contractible tests and lies in $\mathcal U_Q$. In a preserving thick subcategory $\mathcal V\supseteq\mathcal U_Q$, consider its full thick subcategory $\mathcal W$ of objects evaluating to zero at $0$ in $\K^b(\hb)$. On $\mathcal W$, testing the paths $j\to0$ gives closed vertex differentials: the test complex is homotopy equivalent, up to shift, to the vertex complex at $j$. Having closed differentials is invariant under bounded Hilbert chain homotopy equivalence, by the vertex decomposition into Hilbert and torsion cohomology. On ordinary representations in $\mathcal W$ the remaining tests force all finite path images to be closed.

Every object of $\mathcal W$ has pointwise finite-dimensional Hilbert cohomology. To verify this, apply continuous duality to $\mathcal W$. On the outward ray its image is again thick, all vertex complexes have closed differentials, and ordinary representations have closed path images by the Hilbert closed-range theorem. The interval argument in \thmref{thm:outward-ray-maximal} needs only these two closedness properties and closure under summands and cones. In particular its quotient by the subspaces $D_i$ is a summand by the explicit section there. We do not need the dual of $\mathcal W$ to contain the classical category. Together with \prpref{prp:split-evaluations} this gives the assertion, also after dualizing back.

For $X\in\mathcal V$, form the triangle
\[
 F\longrightarrow X\longrightarrow\operatorname{const}X_0\longrightarrow F[1].
\]
Since $F_0\simeq0$ and $\operatorname{const}X_0\in\mathcal U_Q\subseteq\mathcal V$, we have $F\in\mathcal W$. Thus $F$ has pointwise finite-dimensional Hilbert cohomology and belongs to $\mathcal U_Q$ by the path tests. Thickness gives $X\in\mathcal U_Q$.

Let $\mathcal F\subseteq\K^b(\hb)$ be the thick subcategory of complexes isomorphic to bounded complexes of finite-dimensional spaces. Finite-dimensional algebraic cohomology implies closed differential ranges by the finite-dimensional supplement argument of \thmref{thm:relative-AR}. Orthogonal splitting then gives membership in $\mathcal F$. For $j>i>0$, the octahedral triangle reads
\[
 \Cone(X_j\to X_i)\to\Cone(X_j\to X_0)\to\Cone(X_i\to X_0)\to\Cone(X_j\to X_i)[1].
\]
Hence the interval tests give
\[
 X\in\mathcal U_Q
 \iff \Cone(X_j\to X_i)\in\mathcal F\ (j>i\ge0)
 \iff F_j[1]\in\mathcal F\ (j>0).
\]
In particular every constant diagram passes these tests. For an eventually inward orientation, apply \lemref{lem:tree} on the finite initial segment with its last vertex fixed and transport the classical image by \prpref{prp:classical}.

\end{proof}

\begin{lem}\label{lem:finite-Dynkin-window}
Let $Q$ be strongly locally finite. Suppose a Hilbert representation $X$ has the property that $C_P(X)$ has closed differential ranges for every bounded complex $P$ of finite sums of path projectives. On every finite full path-convex Dynkin subquiver $S$, the restriction $X|_S$ is a finite sum of ordinary indecomposable classical representations with Hilbert multiplicity spaces.
\end{lem}

\begin{proof}
For a bounded complex $P$ of finite sums of path projectives on $S$, replace $P_v^S$ by $P_v^Q$ and retain its path matrices. The resulting complex $\widetilde P$ has the same differential identities. By evaluation adjunction there is a bounded isomorphism in each degree, compatible with differentials,
\[
 \operatorname{Hom}^\bullet_S(P,X|_S)\simeq
 \operatorname{Hom}^\bullet_Q(\widetilde P,X).
\]
Thus all these tests on the restriction have closed differentials.

Reflect the finite diagram successively at sinks. At every stage each vertex evaluation of the fully reflected complex is a test of the preceding form. Initially the tests are $P_v^S$. On reflecting at $v$, take the cone of the map from its representing complex to the sum of those for its incoming neighbors: contravariant total Hom turns this cone into the fiber of the incoming row. The new arrows are represented by the corresponding inclusions into the cone, with the fiber signs. This proves the assertion inductively using bounded complexes of finite path projectives. In particular every reflected evaluation has closed differentials.

At each reflection of the remaining ordinary representation the row has closed range, since its fiber is a vertex direct summand of the fully reflected complex in the homotopy category. Split off the shifted vertex simple with its Hilbert cokernel multiplicity and retain the ordinary kernel reflection, as in \thmref{thm:finite-Dynkin-maximal}. There is no finiteness assumption on this multiplicity. The finite Dynkin sequence of kernel reflections kills the remainder by the filtered-union argument of that theorem. Undo the reflections. Each extracted object is the tensor of its multiplicity space with a reflected classical indecomposable, since the finite cone constructions commute with this tensor. The classical factor is a shift of an indecomposable stalk by heredity. Only degree zero can survive in a direct sum isomorphic to the original stalk. Full faithfulness on stalks gives the asserted isomorphism of Hilbert representations.
\end{proof}

\begin{thm}\label{thm:zigzag-ray}
Let $Q$ be a one-sided infinite path with infinitely many changes of orientation. Then $\mathcal U_Q$ is the largest full thick subcategory containing the classical image and preserving its right almost split morphisms. Explicitly,
\[
 X\in\mathcal U_Q\iff \hl n(X_v)\in J(\fd)\quad(v\in Q_0,\ n\in\Z).
\]
\end{thm}

\begin{proof}
Both directed reachability sets at any vertex are finite. The projective tests force closed vertex differentials, so it suffices by \prpref{prp:split-evaluations} to consider an ordinary representation $X$ in a preserving thick subcategory $\mathcal V$. Those same tests and the finite projective presentations identify $\mathcal U_Q$ with the bounded objects having finite-dimensional Hilbert left cohomology at each vertex.

Split off one-dimensional interval summands with finite support as follows. Enumerate the finite intervals in a sequence visiting each infinitely often. At each visit split off one copy of the interval from the current complement if possible. The associated projections on $X$ annihilate one another in both orders. Only finitely many selected intervals pass through any fixed vertex. Otherwise take a subsequence through that vertex and form a positive weighted sum of its projections converging in norm at every vertex, as in \thmref{thm:outward-ray-maximal}. Its component there is compact of infinite rank, and its cone contradicts the vertex test. The unweighted sum of all selected projections is therefore finite at each vertex and is an idempotent endomorphism of $X$. Its complement $Z$ is in $\mathcal V$ and has no finite interval summand. Indeed, a summand of $Z$ would be a summand of every successive complement; infinitely many visits to its type would give infinitely many selections through the same vertex.

Number the vertices from $0$ upwards. Since each $I_v$ is finite-dimensional, all classical indecomposables are almost split targets up to shift by \cite[Theorem 7.5]{BLP}. Each bounded finite path projective complex splits up to homotopy into shifted resolutions of these targets. Thus the hypothesis of \lemref{lem:finite-Dynkin-window} holds, and $Z|_{[0,n+1]}$ splits as intervals with Hilbert multiplicities. Every nonzero interval summand must meet $n+1$: otherwise its coordinate projection extends by zero across the sole exterior edge, giving a finite interval summand globally after choosing a line in the multiplicity space. Consequently an arrow $n\to n+1$ is a closed embedding and an arrow $n+1\to n$ is a split surjection.

These conditions yield a decomposition of $Z$ into half-infinite intervals with Hilbert multiplicities. Start with $B_0=Z_0$. At a forward arrow transport the preceding decomposition by the embedding and add the orthogonal complement of its range as $B_{n+1}$. At a backward arrow transport by a bounded right inverse and add the kernel as $B_{n+1}$. The resulting coordinate maps from $\bigoplus_{i=0}^n B_i$ onto $Z_n$ are bounded isomorphisms by finite induction and intertwine all arrows with the inclusions or projections. If any $B_i$ were infinite-dimensional, a compact infinite-rank operator on this interval summand, zero elsewhere, would violate the vertex test on its cone. All $B_i$ are therefore finite-dimensional. The selected finite intervals were locally finite, so $X$ itself is pointwise finite-dimensional. This proves $\mathcal V\subseteq\mathcal U_Q$.
\end{proof}

\begin{thm}\label{cor:two-sided-windows}
Let $Q$ be a locally finite tree of type $A_\infty^\infty$, $A_\infty$ or $D_\infty$. Suppose each vertex has only finitely many predecessors along directed paths. Then $\mathcal U_Q$ admits no proper preserving thick enlargement. In particular this holds for a two-sided path changing direction infinitely often at both ends.
\end{thm}

\begin{proof}
Each $I_v$ has finite support and is finitely presented. Thus all classical indecomposables are almost split targets up to shift by \cite[Theorem 7.5]{BLP}. Indeed, the translate of a nonprojective indecomposable is a subobject of a finite sum of these injectives. Every bounded complex $P$ of finite sums of path projectives is homotopy equivalent to a finite sum of shifted projective resolutions of these targets by heredity. Applying $C_{-}(X)$ gives a Hilbert chain homotopy equivalence. Thus \corref{cor:relative-closed-class} gives the hypothesis of \lemref{lem:finite-Dynkin-window} on every finite connected subtree. No finiteness of successor sets is required. The projective tests and \prpref{prp:split-evaluations} reduce the assertion to pointwise finite dimensionality of every Hilbert representation $X$ in a preserving thick subcategory $\mathcal V\supseteq\mathcal U_Q$.

Suppose $\dim X_v=\infty$. Exhaust $Q$ by finite connected subtrees $S_n$ containing $v$. On $S_n$ choose an indecomposable $M$ with $M_v\ne0$ and infinite Hilbert multiplicity $K$ in $X|_{S_n}$. Project onto $M\otimes\C e$ for a unit vector $e\in K$ along the remaining summands and $M\otimes e^\perp$. Extend the resulting family $p_n$ by zero off $S_n$. We may arrange
\[
 p_n(v)p_i(v)=p_i(v)p_n(v)=0\qquad(i<n).
\]
Indeed the first equations require $e$ to be orthogonal to the finitely many multiplicity coordinates of bases of the preceding ranges in this decomposition. For the reverse products require $p_i(v)(m\otimes e)=0$ for each element $m$ of a basis of $M_v$, in the chosen summand coordinates. These are finitely many scalar conditions since $p_i(v)$ has finite rank.

Choose $b_n>0$ with $b_n\max_{u\in S_n}\|p_n(u)\|\le2^{-n}$. Then $L_u=\sum_n b_np_n(u)$ is compact, and $L_v$ has infinite rank. For each arrow $a:u\to w$ the error
\[
 R_a=L_wX_a-X_aL_u
\]
has finite rank, since every sufficiently large window contains $a$. Let $N$ be the subrepresentation generated by the images of the $R_a$. Explicitly,
\[
 N_z=\sum_{a:u\to w,\ p:w\rightsquigarrow z} X_p(\operatorname{ran}R_a).
\]
This is a finite sum at each $z$ by the predecessor hypothesis. Hence $N\in\mathcal U_Q$ and $X/N\in\mathcal V$ by the vertexwise split quotient sequence. Writing $q:X\to X/N$, we obtain a morphism $(q_uL_u)_u:X\to X/N$. At $v$ it is compact of infinite rank since $\dim N_v<\infty$. Its cone belongs to $\mathcal V$ and fails the projective test at $v$, a contradiction.
\end{proof}

\begin{thm}\label{thm:mixed-line}
Suppose a two-sided path has exactly one end along which a directed path comes in from infinity. If there is a sink, then $\mathcal U_Q$ admits no proper preserving thick enlargement.
\end{thm}

\begin{proof}
Take the first sink encountered from the incoming end as $0$. Then the incoming tail is $\cdots\to-1\to0$ and $1\to0$. Each $k>0$ has finitely many predecessors. Write $P_k=P_k(\C)$ and let $L(G)$ be constant with value $G\in\K^b(\hb)$ on $k\le0$ and zero elsewhere. For a bounded complex $P$ of finite sums of path projectives, the complex $\nu P$ has bounded support on the right. For $r\ll0$ we have
\[
 C_P(L(G))\simeq ((\nu P)_r)^\vee\otimes_{\C}G .
\]
Indeed both sides evaluate $P_k$ as $G$ for $k\le0$ and as zero for $k>0$, with the same path maps. If $P$ represents a classical almost split target, $\nu P$ has finitely presented cohomology, hence vanishes in cohomology sufficiently far to the left. Thus $L(G)\in\mathcal U_Q$. Conversely, if $(\nu P)_r$ is acyclic for $r\ll0$, then $\nu P$ has finite-dimensional total cohomology. Decomposing $P$ into shifts of indecomposables and applying \cite[Theorem 7.5]{BLP} shows that each summand is an almost split target up to shift.

Let $X$ belong to a preserving thick enlargement $\mathcal V$. Put $G=\Cone(X_1\to X_0)$. Define $Z_i=\Fib(X_i\to X_0\to G)$ for $i\le0$ and $Z_i=X_i$ for $i>0$, with the induced arrows on each side. At $1\to0$ use the homotopy equivalence
\[
 X_1\longrightarrow\Fib(X_0\to G),\qquad
 x\longmapsto (X_{1,0}x,0,x)
\]
from the proof of \thmref{thm:reflect}. The fiber projections and the identities give a map $Z\to X$. Its cone is isomorphic to $L(G)$ by the natural fiber triangle on the left and contractibility on the right, using \lemref{lem:lift-evaluation}. Hence $Z\in\mathcal V$.

For $i\le0$ replace $P_i$ by
\[
 T_i=\Cone\bigl(P_0\xrightarrow{(p_i,-p_1)}P_i\oplus P_1\bigr),
\]
where the maps come from the paths to $0$. Put $T_i=P_i$ for $i>0$. These replacements are functorial on path projectives. Along the left tail use the path maps on $P_i$ and identities on $P_0,P_1$. For the map $P_0\to P_1$ use $T_0\to P_1$ induced by $(p_1,1)$. The inclusions $P_i\to T_i$ are natural. For $i\le0$ the induced map is the projection
\[
 C_{T_i}(Z)\simeq\Fib\bigl(Z_i\oplus Z_1
 \xrightarrow{(Z_{i,0},-Z_{1,0})} Z_0\bigr)\longrightarrow Z_i .
\]
Its kernel is $\Fib(-Z_{1,0})$, which is contractible. The projection is split on graded spaces, hence a homotopy equivalence. Moreover $(\nu T_i)_r$ is acyclic for $r\ll0$, by cancellation of the two left-tail terms. For every bounded finite path projective complex $P$, totalizing the replacements gives $\widetilde P$ with
\[
 C_{\widetilde P}(Z)\simeq C_P(Z),\qquad
 (\nu\widetilde P)_r\simeq0\quad(r\ll0)
\]
by finite filtration. Thus all finite projective tests on $Z$ have closed differentials.

In particular $Z$ splits into shifted Hilbert representations in $\mathcal V$, each with an isomorphism on $1\to0$. For such a summand $W$ the preceding argument gives the finite window decompositions of \lemref{lem:finite-Dynkin-window}. If $W_v$ is infinite-dimensional, choose the windows in the proof of \thmref{cor:two-sided-windows} to contain $v,0,1$ and their neighbors. The resulting family $L_k$ has compact infinite-rank component at $v$ and finite-rank errors $R_a$. On the left tail restrict $W_l$ for $l<0$ to
\[
 Y_l=\bigcap_{l\le k<0}\ker(R_{k\to k+1}W_{l,k}),
\]
leaving the other spaces unchanged. This gives a subrepresentation $Y$ of pointwise finite codimension. On the right let $N$ be generated by the images of the errors on arrows between positive vertices. From the start choose each window to contain all predecessors of $1$. Every arrow on the right whose target reaches $1$ then lies in every window. Thus $N_1=N_0=0$, and $N$ is pointwise finite-dimensional by finiteness of predecessor sets on the right. With $j:Y\to W$ and $q:W\to W/N$ we get
\[
 (q_w L_w j_w)Y_a-(W/N)_a(q_uL_uj_u)=q_wR_aj_u=0\quad(a:u\to w).
\]
Indeed $R_aj_u=0$ on the left, $q_wR_a=0$ on the right and $R_{1\to0}=0$. Both $W/Y$ and $N$ belong to $\mathcal U_Q$ since each test uses finitely many vertices. Hence this is a morphism in $\mathcal V$. Its component at $v$ is still compact of infinite rank, since $j_v$ has finite codimension and $q_v$ finite kernel. Its cone still has an isomorphism on $1\to0$ in the homotopy category, so the $T_v$ test detects the nonclosed range, a contradiction. Hence $Z\in\mathcal U_Q$, and the fiber triangle gives $X\in\mathcal U_Q$.
\end{proof}

On the uniformly oriented two-sided path, a finite presentation is zero sufficiently far to the left and constant sufficiently far to the right. Restricting to a finite interval between those endpoints and extending back by zero on the left and by identities on the right identifies the finitely presented indecomposables as $P_i$ and the finite intervals $M_{ij}=[i,j-1]$ for $i<j$. The projective $P_i$ has no classical almost split triangle ending at it since $I_i$ extends infinitely to the left. For $M_{ij}$ the presentations and Nakayama maps are
\[
 0\to P_j\to P_i\to M_{ij}\to0,\qquad
 I_j\twoheadrightarrow I_i,\qquad \ker(I_j\to I_i)=[i+1,j].
\]
Thus $M_{ij}$ is an almost split target by \cite[Theorem 7.5]{BLP}. Its test on $X$ is, up to shift, $\Cone(X_i\to X_j)$. By the octahedral triangle for path composites and thickness of $\K^b(\fd)$ in $\K^b(\hb)$,
\[
 X\in\mathcal U_Q
 \iff \Cone(X_j\to X_{j+1})\in\K^b(\fd)\quad\text{for every }j\in\Z,
\]
where $\K^b(\fd)$ denotes its essential image.

\begin{lem}\label{lem:finite-deaths}
Let $\mathcal V\supseteq\mathcal U_Q$ be a preserving full thick subcategory on the uniformly oriented line, and let $X\in\mathcal V$. Fix $a\in\Z$. On $n\ge a$ put
\[
 F_n^a=\Cone(X_a\to X_n).
\]
These complexes split into graded Hilbert spaces, and all the induced path maps on their cohomology have closed range. In each degree $q$ and at each $b\ge a$,
\[
 \dim\bigcup_{n\ge b}\ker\bigl(H^q F_b^a\to H^q F_n^a\bigr)<\infty .
\]
Here $H^q$ denotes ordinary cohomology of a complex with closed differential ranges.
\end{lem}

\begin{proof}
The first assertion follows from the interval tests and the triangles
$F_b^a\to F_n^a\to F_n^b\to F_b^a[1]$. Indeed, between split complexes the cone splits into Hilbert stalks precisely when the maps on cohomology have closed range.

Put $K_n=X_{\min(n,a)}$ with identity arrows after $a$. The path maps give a triangle on the full line
\[
 K\longrightarrow X\xrightarrow{u} F\xrightarrow{\delta} K[1].
\]
Here $F$ is zero up to homotopy on $n\le a$ and agrees with $F^a$ thereafter. By \prpref{prp:split-evaluations} we may use its graded cohomology diagram. For a finite interval $I=[c,d]$ with $c>a$ the presentation $P_{d+1}\to P_c$ gives
\[
 \HHom(I,K[t])=0\quad(t\in\Z),
\]
since $K_c\to K_{d+1}$ is the identity.

Suppose the asserted union is infinite-dimensional somewhere. Apply the interval selection in the proof of \thmref{thm:outward-ray-maximal} to the first such vertex $b$ in degree $q$. This gives pairwise annihilating projections $e_l$ onto shifted finite intervals through $b$, each of rank one there. They extend by zero to the line. Thus $\delta e_l=0$ for all $l$.

We check that the sum can be chosen to retain this vanishing. Represent $\delta$ by a cocycle in the arrow complex of \lemref{lem:derived-arrow-complex} and choose cochains $h_l$ with $d h_l=\delta e_l$ there. Enumerate the vertex and arrow coordinates. Choose $c_l>0$ so that the first $l$ coordinates of both $c_l e_l$ and $c_l h_l$ have norms at most $2^{-l}$. The sums converge in each coordinate and the differential uses only finitely many coordinates at a time. Hence $e=\sum_l c_l e_l$ satisfies $\delta e=0$. Exactness gives $s:F\to X$ with $us=e$.

The interval test $C=\Cone(-_a\to -_b)$ kills $K$, so $C(u)$ identifies $C(su)$ with $C(e)$. The factorization takes place in the ambient category. Since $\mathcal V$ is full, $su$ is an endomorphism in $\mathcal V$ even if $F\notin\mathcal V$. Since $F_a\simeq0$, $C(e)$ acts on $H^q F_b$ by a compact operator of infinite rank, with eigenvalues $c_l$ on the independent interval lines. Its cone fails the closed-range test, whereas $\Cone(su)\in\mathcal V$. This proves the lemma.
\end{proof}

\begin{prp}\label{prp:bilateral-semifredholm}
On the uniformly oriented two-sided path, let $\mathcal V\supseteq\mathcal U_Q$ be a preserving full thick subcategory. Every Hilbert representation in $\mathcal V$ belongs to $\mathcal U_Q$. More generally, this holds for every object of $\mathcal V$ whose vertex differentials have closed range.
\end{prp}

\begin{proof}
Let $X=(X_i,a_i)$ be a Hilbert representation in $\mathcal V$. Write $a_{ik}$ for its path maps. They have closed range by the interval tests. Suppose $K=\ker a_j$ is infinite-dimensional. For $n\ge1$ put $i=j-n$. We construct an endomorphism $p_n$ on $[i,j]$ with rank at most one at each vertex, image at $j$ in $K$, and
\[
 p_n(j)|_K=x_n\otimes x_n^*
\]
for an orthonormal sequence $(x_n)$ in $K$.

Choose $b$ minimal in $[i,j]$ with $\dim(K\cap\operatorname{ran}a_{bj})=\infty$, using $a_{jj}=1$. Put $M=0$ if $b=i$ and $M=\operatorname{ran}a_{b-1,j}$ otherwise. Take a unit vector $x_n\in K\cap\operatorname{ran}a_{bj}$ orthogonal to $M\cap K$ and the preceding vectors. This is possible by minimality. The sum $M+K$ is closed, since for $b>i$ it equals $a_j^{-1}(\operatorname{ran}a_{b-1,j+1})$. Thus $m+k\mapsto x_n^*(k)$ is well defined and bounded on $M+K$ by the open mapping theorem. Extend it to $\lambda$ on $X_j$. Lift $x_n$ to $z_b\in X_b$ and put
\[
 p_n(k)=(a_{bk}z_b)\otimes(\lambda a_{kj})\quad(b\le k\le j),
 \qquad p_n(k)=0\quad\text{otherwise}.
\]
The equation at $b-1$ when $b>i$ follows from $\lambda M=0$. At $j$ it follows from $a_jx_n=0$. Thus on the full line only the equation at $i-1$ can fail.

Choose $c_n>0$ with $c_n\max_k\|p_n(k)\|\le2^{-n}$. For $L_k=\sum_n c_np_n(k)$ each $R_k=L_{k+1}a_k-a_kL_k$ has finite rank and $R_k=0$ for $k\ge j-1$. Put
\[
 Y_l=\bigcap_{k\ge l}\ker(R_k a_{lk}).
\]
Only finitely many conditions occur at each $l$, so $Y$ is a closed subrepresentation with pointwise finite-dimensional quotient. Hence $Y\in\mathcal V$ and $L|_Y:Y\to X$ is a morphism. At $j,j+1$ we have $Y=X$. Thus on the one-arrow test the defining square for $L|_Y$ has equal horizontal maps $a_j$ and vertical maps $L_j,0$. Interchanging the two cone directions identifies the test of its cone with the cone of the induced map of arrow tests. On the kernel $K$ this map is the compact infinite-rank diagonal $\sum_n c_n x_n\otimes x_n^*$. Both arrow tests split by closed range, so this cone has a nonclosed differential up to homotopy, a contradiction.

Thus every kernel is finite-dimensional. Continuous duality followed by $k\mapsto-k$ carries all interval tests to shifted dual interval tests and preserves $\mathcal U_Q$. Applying the argument to the transported subcategory gives finite-dimensional cokernels. The interval criterion proves the assertion for stalks. Now apply \prpref{prp:split-evaluations}.
\end{proof}

\begin{thm}\label{thm:uniform-line}
For the uniformly oriented two-sided path, $\mathcal U_Q$ admits no proper preserving thick enlargement.
\end{thm}

\begin{proof}
Take $X\in\mathcal V$ as in \lemref{lem:finite-deaths}. We construct a map $X\to\operatorname{const}G$ whose cone has closed differential ranges at every vertex. Work first on the ray $n\ge0$ with the triangle
\[
 \operatorname{const}X_0\longrightarrow X|_{[0,\infty)}
 \longrightarrow F^0\xrightarrow{\delta}\operatorname{const}X_0[1].
\]
Write $F^0$ as its graded Hilbert diagram. In each degree let $D_n$ be the union of the kernels of all future path maps from $n$. By \lemref{lem:finite-deaths} each $D_n$ is finite-dimensional. As in the proof of \thmref{thm:outward-ray-maximal}, the quotient has closed embeddings as arrows, and lifting the successive complements gives a splitting
\[
 F^0\simeq D\oplus\bigoplus_{r\ge1}P_r(B_r).
\]
The $B_r$ are graded Hilbert spaces in a common finite range of degrees. The displayed sum is finite at each vertex. The diagram $D$ is a locally finite sum of shifted finite intervals. Indeed, at the first occupied vertex all vectors die by a common finite stage. Split off intervals through that vertex as in \thmref{thm:outward-ray-maximal} until it vanishes, and proceed to the next vertex. Only finitely many splittings affect any fixed vertex. Thus $\delta|_D=0$. For clarity, the arrow complex from this locally finite sum is the product of the individual arrow complexes, and each finite interval has zero shifted Hom to a constant diagram.

The restriction of $\delta$ to $P_r(B_r)$ is given by a chain map $h_r:B_r\to X_0[1]$ by projective adjunction. Choose $w_r\ge1$ with $\sum_r\|h_r\|^2/w_r^2<\infty$ and set
\[
 C=\bigoplus_{r\ge1}^{\ell^2} B_r,\qquad
 h:C\to X_0[1],\qquad h((b_r))=\sum_r w_r^{-1}h_r b_r .
\]
Let $j:F^0\to\operatorname{const}C$ kill $D$ and send the $r$-th summand into the $r$-th coordinate by multiplication by $w_r$. This is bounded at each vertex. The same product calculation gives $\delta=(\operatorname{const}h)j$. Put $G=\Fib(h)$ and identify the middle object of the first triangle with $\Fib(\delta)$ by rotation, compatibly with the identity maps on the two end terms. The equality $\delta=(\operatorname{const}h)j$ can be realized by using the displayed chain representative of the composite on the graded model. The induced fiber map gives
\[
 \begin{CD}
 \operatorname{const}X_0 @>>> X|_{[0,\infty)} @>>> F^0 @>{\delta}>> \operatorname{const}X_0[1]\\
 @V{1}VV @V{f}VV @V{j}VV @V{1}VV\\
 \operatorname{const}X_0 @>>> \operatorname{const}G @>>> \operatorname{const}C @>{\operatorname{const}h}>> \operatorname{const}X_0[1].
 \end{CD}
\]
On the fiber models $f$ is $j\oplus1$ on graded terms. Projecting its cone onto $\Cone(j)$ has contractible kernel $\Cone(1_{\operatorname{const}X_0})$. At $0$ the first horizontal arrow in the top row is the identity, so $f_0$ is the first map of the bottom triangle. Thus $\Cone(f_n)$ has closed differential ranges for $n\ge0$, since the image of $j_n$ is a finite coordinate sum.

Extend the evaluation diagram of $f$ to negative vertices by the paths to $0$ and lift it by \lemref{lem:lift-evaluation}. Only its vertex maps are needed below. For $i<0$ write $K_i=F_0^i$. The octahedral triangle at $i$ is
\[
 K_i\longrightarrow\Cone(f_i)\longrightarrow C
 \xrightarrow{\gamma_i} K_i[1],\qquad
 \gamma_i:C\xrightarrow{h}X_0[1]\longrightarrow K_i[1]
\]
up to sign. Both $C$ and $K_i$ split into Hilbert stalks. On the first $n$ coordinates of $C$, the image of $H^q\gamma_i$ is the image of the boundary from $F_n^0$ in
\[
 K_i\longrightarrow F_n^i\longrightarrow F_n^0\longrightarrow K_i[1],
\]
because $j_n$ maps onto those coordinates and the connecting map for the two successive paths is, up to sign,
\[
 F_n^0\xrightarrow{\delta_n}X_0[1]\longrightarrow K_i[1]
 =F_0^i[1],\qquad \delta_n=h j_n .
\]
Thus the image from each finite coordinate sum is contained in
$\bigcup_{n\ge0}\ker(H^{q+1}F_0^i\to H^{q+1}F_n^i)$.
This space is finite-dimensional by \lemref{lem:finite-deaths} with starting point $i$. Density of the finite coordinate sums now gives finite rank on all of $H^q C$. Thus $\Cone(f_i)$ also has closed differential ranges.

The constant diagram belongs to $\mathcal U_Q$. Hence $\Cone(f)\in\mathcal V$, and \prpref{prp:bilateral-semifredholm} puts it in $\mathcal U_Q$. The triangle gives $X\in\mathcal U_Q$.
\end{proof}

\begin{cor}\label{cor:infinite-dynkin-max}
For every orientation of $A_\infty$, $A_\infty^\infty$ or $D_\infty$, the subcategory $\mathcal U_Q$ admits no proper preserving thick enlargement.
\end{cor}

\begin{proof}
For a two-sided path, \thmref{cor:two-sided-windows}, \thmref{thm:mixed-line} and \thmref{thm:uniform-line} leave only two incoming ends. A finite sequence of sink and source reflections makes all arrows point towards $0$. Indeed the two tails are fixed, and on a finite intervening segment one can interchange adjacent opposite signs by reflecting at their common vertex. Sorting the signs gives a single sink, which we relabel as $0$.

We treat the orientation $\cdots\to-1\to0\leftarrow1\leftarrow\cdots$ directly. Up to shifts the tests are the path cones within each open half and the cones
\[
 B_{ij}(X)=\Cone\bigl(X_i\oplus X_j\xrightarrow{(X_{i,0},-X_{j,0})}X_0\bigr)
 \qquad(i<0<j).
\]
Indeed all finitely presented indecomposables are finite intervals. Those with $0$ as an endpoint are projective and their injectives have infinite support. For $[i,k]$ with $k<0$ the Nakayama kernel of $P_{k+1}\to P_i$ is finite-dimensional exactly when $k<-1$, and the positive half is symmetric. For $i<0<j$ the presentation $P_0\to P_i\oplus P_j$ has Nakayama kernel supported on the finite interval between $i$ and $j$. Apply \cite[Theorem 7.5]{BLP}.

Let $X\in\mathcal V\supseteq\mathcal U_Q$ with $\mathcal V$ preserving. Write
\[
 A=X_{-1}\xrightarrow{f} C=X_0\xleftarrow{g}B=X_1,
 \qquad G=\Cone(g),\quad H=\Cone(f).
\]
Let $J$ be the sum of the constant diagram $G$ on $i\le0$ and the constant diagram $H$ on $i\ge0$, both extended by zero. All its tests are contractible. Write $j_g:C\to G$, $j_f:C\to H$ for the inclusions. Define
\[
 t_i=\begin{cases}
 j_g X_{i,0}&i<0,\\
 (j_g,j_f)&i=0,\\
 j_f X_{i,0}&i>0 .
 \end{cases}
\]
The $t_i$ need not commute with the two central arrows. Form $Z_i=\Cone(t_i)$ with the induced arrows away from $0$. At the two central arrows take
\[
 \begin{aligned}
 G\oplus A[1]&\longrightarrow G\oplus H\oplus C[1],
 & (u,a)&\longmapsto (u,(0,-a),fa),\\
 H\oplus B[1]&\longrightarrow G\oplus H\oplus C[1],
 & (v,b)&\longmapsto ((0,-b),v,gb).
 \end{aligned}
\]
These are chain maps by the cone differential. Each is a degreewise split injection with contractible cokernel $\Cone(1_C)$. For the first the quotient map is
$(u,(c,a),d)\mapsto(c,d+fa)$, and for the second it is $((c,b),v,d)\mapsto(c,d+gb)$. Thus both central arrows are homotopy equivalences. The sequence
\[
 0\to J\to Z\to X[1]\to0
\]
is split at each vertex in each degree and hence strictly exact degreewise, so $Z\in\mathcal V$.

For any $Z'$ with both central arrows invertible in $\K^b(\hb)$, cancellation in $B_{i,1}(Z')$ and $B_{-1,j}(Z')$ gives
\[
 B_{i,1}(Z')\simeq Z'_i[1],\qquad B_{-1,j}(Z')\simeq Z'_j[1].
\]
This also detects $Z'_0$, which is isomorphic to $Z'_{-1}$. Thus $Z$ has closed vertex differentials. By \prpref{prp:split-evaluations} it suffices to treat each ordinary summand $W$ up to shift. Its central arrows are isomorphisms. All finite projective tests on $W$ have closed differentials. Indeed the missing projective tests are evaluations, and a path ending at $0$ factors through a central isomorphism. The other interval tests were listed above.

If $W_v$ is infinite-dimensional, apply \lemref{lem:finite-Dynkin-window} on intervals $[-n,n]$ containing $v,-1,0,1$. As in \thmref{cor:two-sided-windows} obtain compact $L_u$ with $L_v$ of infinite rank and finite-rank errors $R_a=L_{t(a)}W_a-W_aL_{s(a)}$, zero at the central arrows. Put
\[
 Y_u=\bigcap_{p:u\rightsquigarrow w,\ a:w\to z}\ker(R_aW_p)
\]
including trivial paths. There are only finitely many conditions at each $u$ since the lengths of paths from $u$ are at most $|u|$. Thus $Y$ is a subrepresentation of pointwise finite codimension with $Y_{-1}=W_{-1}$, $Y_0=W_0$, $Y_1=W_1$. We have $W/Y\in\mathcal U_Q$, so $Y\in\mathcal V$. Now $L|_Y:Y\to W$ is a morphism with compact infinite-rank component at $v$. Its cone still has both central arrows invertible up to homotopy. The preceding cancellation detects the nonclosed differential at $v$, a contradiction. Hence $Z\in\mathcal U_Q$ and the triangle gives $X\in\mathcal U_Q$.

For $D_\infty$ only an incoming tail remains. Use \lemref{lem:tree} on a finite initial tree, fixing its vertex on the uniform tail, to create a sink of valency two before the fork. The proof of \thmref{thm:mixed-line} applies with a finite tree on the right attached by $1\to0$. For each vertex $k$ in the finite right tree set $T_k=P_k$. If $k$ reaches $0$, the map $P_0\to P_k$ factors through $P_1$, so use $T_0\to P_1\to P_k$. All windows can contain the whole right tree and only left boundary errors occur. Each window is finite Dynkin. This proves the assertion. The one-sided cases were proved above.
\end{proof}

\subsection{An application to the invariant subspace problem}

Assume $T\in B(H)$ on an infinite-dimensional separable Hilbert space has only the closed invariant subspaces $0$ and $H$. The counterexample announced in \cite[Theorem 1.1]{ClaudeISP} would supply such an operator on $\ell^2$. The following arguments use only the invariant subspace hypothesis on $T$. Write $\{T\}'$ for its commutant. For every $0\ne B\in\{T\}'$,
\[
 \ker B=0,\qquad \overline{\operatorname{ran}B}=H,
\]
since both subspaces are $T$-invariant. In particular $\{T\}'$ has no nontrivial idempotent, and it contains the nonscalar operator $T$.

\begin{prp}\label{prp:isp-finite-rank}
Let $A$ be a nonzero polynomial in $T$ and $0\ne B\in\{T\}'$. For bounded finite-rank operators $E,F$ on $H$,
\[
 \dim_{\C}\bigl(\operatorname{ran}(A+E)\cap\operatorname{ran}(B+F)\bigr)=\infty .
\]
In particular these ranges cannot give a transitive pair as in \thmref{thm:pair}.
\end{prp}

\begin{proof}
The subspace $L=\ker(EB)\cap\ker(FA)$ has finite codimension. Since $AB=BA$ and $A,B$ are injective,
\[
 AB(L)=(A+E)B(L)=(B+F)A(L)
 \subseteq \operatorname{ran}(A+E)\cap\operatorname{ran}(B+F)
\]
is infinite-dimensional. For $0\ne x$ in the intersection and $0\ne\ell\in H^\vee$, the rank-one operator $x\ell$ preserves both ranges and is nonscalar.
\end{proof}

The same operator gives a two-degree example on the Kronecker quiver. Choose $\lambda\in\sigma(T)$ and set $D=T-\lambda I$. Then $D$ is injective with dense nonclosed range by the bounded inverse theorem. For $M=(D,DT):H\rightrightarrows H$, the equations
\[
 VD=DU,\qquad VDT=DTU
 \quad\Longleftrightarrow\quad U=V\in\{T\}'
\]
use injectivity and density of $D$. Thus $M$ is indecomposable. The reflected complex at the sink has differential $D(I,T)$, so its degree-zero and degree-one left cohomology there are
\[
 J\{(-Ty,y):y\in H\},\qquad [H\xrightarrow D H],
\]
respectively. Both are nonzero, and reflection preserves the commutant. For the unreflected pair $(I,T)$ of \cite[Proposition 3.1]{EWstrong}, the regular Kronecker test with pencil $T-\lambda I$ fails the closed-range criterion in \thmref{prp:relative-criterion}.

\section{Nonadditivity on quasi-Fredholm stalks}\label{sec:quasi-stalk}

The reduced Euler counterexample in \prpref{prp:reduceddefect} concerns general complexes. The obstruction already occurs for actual four-subspace systems and forces a negative answer for any additive invariant required to recover all their quasi-Fredholm defects.

\begin{thm}\label{thm:quasi-stalk}
There is a strict short exact sequence $0\to X\to X'\to F\to0$ of four-subspace representations such that both $X$ and $X'$ are quasi-Fredholm, $F$ is finite-dimensional, and
\[
 \rho(X)=-\frac23,\qquad \rho(X')=0,\qquad \rho(F)=1.
\]
In particular no additive invariant on a full triangulated category containing all quasi-Fredholm stalks can recover their defects.
\end{thm}

\begin{proof}
Take $K=\ell^2(\N)$ and $De_n=(2n)^{-1}e_n$. Choose a unit vector $w\notin\operatorname{ran}D$, and put $L=w^\perp$. Since $D$ is self-adjoint and injective and $w\notin\operatorname{ran}D$, $D(L)$ is dense in $K$. The operator $D-I$ is boundedly invertible.

Let $X'$ be the system in $K\oplus K$ with subspaces $K\oplus0$, $0\oplus K$, $\operatorname{graph}D$, and the diagonal, in this order. Let $X$ be the system obtained by intersecting each of these four subspaces with $L\oplus K$. The inclusion is strict at each vertex, and its quotient $F$ has center of dimension one and leaf dimensions $(1,0,1,1)$. The induced maps of the leaves into the quotient center are injective because the subspaces of $X$ were defined by intersection. For a finite-dimensional system the defect is the sum of its leaf dimensions minus twice its center dimension. Thus $\rho(F)=1$.

Since $\ker D=\ker(D-I)=0$, all pair intersections vanish. All pair sums in $X'$ are dense. In $X$ write $E_i$ for the restricted leaves and $H=L\oplus K$. Then
\[
 \begin{aligned}
 E_1+E_2=E_2+E_3=E_2+E_4&=H, &
 E_1+E_3&=L\oplus D(L),\\
 E_1+E_4&=L\oplus L, &
 \sigma(E_3+E_4)&=L\oplus(D-I)L,
 \end{aligned}
\]
where $\sigma(u,v)=(u,v-u)$. Since $\overline{D(L)}=K$ and $D-I$ is invertible, the last two sums have codimension one. Thus
$\rho(X)=-2/3$, $\rho(X')=0$ and $\rho(X)+\rho(F)=1/3\ne\rho(X')$.
\end{proof}

\section{Maximality for general quivers}\label{sec:questions}

Call a full thick subcategory containing the classical image \emph{preserving} if it preserves all classical right almost split morphisms. Write $Q=\coprod_\lambda Q_\lambda$. For the inclusion $i_\lambda$ of a component,
\[
 i_{\lambda!}i_\lambda^*Z\mid Z,\qquad
 Z\in\mathcal U_Q\iff i_\lambda^*Z\in\mathcal U_{Q_\lambda}
 \quad\text{for all }\lambda,
\]
where $i_{\lambda!}$ denotes extension by zero and $\mid$ denotes a direct summand. Each classical indecomposable lies on one component. Thus \corref{cor:relative-closed-class} gives
\[
 \mathcal U_Q\text{ is maximal among preserving thick subcategories}
 \iff
 \mathcal U_{Q_\lambda}\text{ is maximal for all }\lambda .
\]
Indeed, a proper enlargement restricts to one on some component. Conversely, impose the given enlargement on that component and membership in $\mathcal U_{Q_\mu}$ on every other component. This settles arbitrary unions of Dynkin, infinite Dynkin and two-arrow Kronecker components by Theorems~\ref{thm:finite-Dynkin-maximal} and~\ref{thm:Kronecker-maximal} and \corref{cor:infinite-dynkin-max}.

Let $Q$ be strongly locally finite. For $M$ of finite total dimension and $Z\in\D_H^b(Q)$ put
\[
 B_M(Z)=\Cone\left(
 \bigoplus_{a:u\to v} Z_u\otimes DM_v
 \xrightarrow{\partial_M}
 \bigoplus_v Z_v\otimes DM_v\right),\qquad
 \partial_M|_a=\iota_v(Z_a\otimes1)-\iota_u(1\otimes DM_a),
\]
where $D$ is complex linear duality and $\iota_v$ is the summand inclusion. In particular,
\[
 B_{S_v}(Z)=\Cone\left(\bigoplus_{a:u\to v}Z_u\xrightarrow{(Z_a)_a}Z_v\right).
\]
For a bounded Hilbert complex $C$ write $H^qC=\ker d_C^q/\operatorname{ran}d_C^{q-1}$ and put
\[
 \gamma(d)=\inf_{\substack{\xi\perp\ker d\\\|\xi\|=1}}\|d\xi\|,
 \qquad \inf\varnothing=+\infty.
\]
By the bounded inverse theorem, $\gamma(d)>0$ if and only if $\operatorname{ran}d$ is closed.

\begin{thm}\label{thm:row-tests}
Let $\mathcal V$ be a full thick subcategory containing the classical image. Then
\begin{align*}
 Z\in\mathcal U_Q
 &\iff \dim_\C H^q B_{S_v}(Z)<\infty
       \quad(v\in Q_0,\ q\in\Z),\\
 \mathcal V\text{ is preserving}
 &\iff \gamma(d^q_{B_M(Z)})>0
       \quad(Z\in\mathcal V,\ \dim M<\infty,\ q\in\Z).
\end{align*}
\end{thm}

\begin{proof}
Dualizing the path presentation of $DM$ gives
\[
 0\to M\to I^0=\bigoplus_v I_v\otimes M_v
 \longrightarrow I^1=\bigoplus_{a:u\to v}I_u\otimes M_v\to0.
\]
For $P(M)=\nu^{-1}[I^0\to I^1]$ in degrees $0,1$, adjunction gives
\[
 \nu P(M)\simeq M,\qquad
 C_{P(M)}(Z)=\HHom^\bullet_{\HH_Q}(P(M),Z)\simeq B_M(Z).
\]
By \cite[Proposition 1.15 and Theorem 7.5]{BLP}, an indecomposable $P$ in the bounded homotopy category of finite sums of path projectives is an almost split target precisely when $\nu P$ has finite-dimensional total cohomology. Thus the $P(M)$ give all tests up to shifts and finite sums, by uniqueness of bounded injective resolutions up to homotopy. Thus for each $Z$ the classical closed-range tests are equivalent to closedness of the differential ranges of all $B_M(Z)$. Apply \corref{cor:relative-closed-class}.

For the first, use a composition series of $M$ and the termwise split sequences
\[
 0\to M'\to M\to M''\to0
 \quad\Longrightarrow\quad
 0\to B_{M''}(Z)\to B_M(Z)\to B_{M'}(Z)\to0 .
\]
The factors are vertex simples since the support is finite and acyclic. Apply the cohomology sequence.
\end{proof}

Fix $X\in\D_H^b(Q)$. Let $\mathcal T_X$ consist of the diagrams $Z$ given by finite upper triangular block matrices
\[
 d_v=(d_v^{ij})_{i\le j},\qquad A_a=(A_a^{ij})_{i\le j},\qquad
 d_v^2=0,\qquad d_v A_a=A_a d_u\quad(a:u\to v).
\]
Each diagonal diagram is a shift of $X$ or a complex in $\mathcal U_Q$, as tested by \thmref{thm:row-tests}. We include isomorphic objects in $\mathcal T_X$.

\begin{prp}\label{prp:matrix-maximality}
A proper preserving thick enlargement of $\mathcal U_Q$ exists if and only if some bounded complex $X$ satisfies
\[
 \begin{aligned}
 &\dim_\C H^q B_{S_v}(X)=\infty &&\text{for some }v,q,\\
 &\gamma(d^p_{B_M(Z)})>0 &&\text{for every }Z\in\mathcal T_X,\ \dim M<\infty,\ p\in\Z.
 \end{aligned}
\]
\end{prp}

\begin{proof}
We claim that
\[
 \operatorname{thick}(\mathcal U_Q\cup\{X\})
 =\{W:W\mid Z\text{ for some }Z\in\mathcal T_X\}.
\]
The block filtration gives $\mathcal T_X\subseteq\operatorname{thick}(\mathcal U_Q\cup\{X\})$. For the reverse inclusion, $\mathcal T_X$ is closed under finite sums and shifts. By \lemref{lem:derived-arrow-complex}, a morphism $Y\to Z$ in $\mathcal T_X$ is represented by $(f,h)$ with
\[
 d_Z f=f d_Y,\qquad d_{Z_v}h_a+h_a d_{Y_u}=f_vY_a-Z_af_u .
\]
On $C_v=Z_v\oplus Y_v[1]$ put
\[
 d_{C_v}=\begin{pmatrix}d_{Z_v}&f_v\\0&-d_{Y_v}\end{pmatrix},
 \qquad C_a=\begin{pmatrix}Z_a&-h_a\\0&Y_a\end{pmatrix}.
\]
Indeed $d_{C_v}C_a=C_a d_{C_u}$ by the second identity. In $0\to Z\to C\to Y[1]\to0$ the graded section $s_v=(0,1)^{\mathsf t}$ satisfies
\[
 d_Cs-sd_{Y[1]}=\binom f0,\qquad
 s_vY_a-C_as_u=\binom{h_a}0 .
\]
Thus the boundary of $1_{Y[1]}$ is $(f,h)$ up to the rotation sign, so $\Cone(f,h)\simeq C\in\mathcal T_X$. The claim follows by extending maps between summands by zero on their complements.

Closed differential ranges pass to homotopy summands by the Hilbert and torsion decomposition. The two conditions now say precisely that $X\notin\mathcal U_Q$ and $\operatorname{thick}(\mathcal U_Q\cup\{X\})$ preserves the classical right almost split morphisms, by \thmref{thm:row-tests}.
\end{proof}

\subsection{The Euclidean case}

Throughout this subsection $Q$ is finite and acyclic, $\mathcal V$ is preserving and $X\in\mathcal V$ is a Hilbert representation. For a finite-dimensional representation $T$, write
\[
 [T,X]=\HHom_Q(T,X),\qquad [T,X]^1=\Ext^1_{\HH_Q}(T,X)
\]
and similarly with the arguments reversed. All these spaces are Hilbert spaces with the subspace or quotient norms of the arrow complexes. Indeed, all classical indecomposables are tests, and the dual calculation follows from the Nakayama pairing in Section~\ref{sec:further}. In particular, for nonprojective indecomposable $T$,
\[
 ([T,X]^1)^\vee\simeq[X,\tau T].
\]

\begin{lem}\label{lem:orthogonal-obstruction}
Let $T$ be finite-dimensional, indecomposable and nonprojective. There cannot be sequences of monomorphisms $f_i:T\to X$ and surjections $g_i:X\to\tau T$ such that, at every vertex, the images of the $f_i$ are pairwise orthogonal and the images of the $g_i^*$ are pairwise orthogonal.
\end{lem}

\begin{proof}
Choose an arrow family $b$ representing $0\ne[b]\in[T,\tau T]^1$. Choose vertexwise left inverses $l_i$ of $f_i$ and right inverses $r_i$ of $g_i$ using orthogonal complements. Then
\[
 l_if_j=\delta_{ij}1_T,\qquad g_jr_i=\delta_{ij}1_{\tau T}.
\]
For $a:u\to v$ put $C_a=\sum_i c_i r_{i,v}b_a l_{i,u}$, choosing $c_i>0$ so that the series converge absolutely in norm. Each $C_a$ is compact. For the self-extension $E$ with arrows
$\left(\begin{smallmatrix}X_a&C_a\\0&X_a\end{smallmatrix}\right)$ the connecting map satisfies
\[
 \partial:[T,X]\to[T,X]^1,\qquad
 f\longmapsto[(C_af_u)_a],\qquad
 (g_j)_*\partial f_i=\delta_{ij}c_i[b].
\]
The map $f\mapsto(C_af_u)_a$ is compact since $Q$ is finite and each $T_u$ is finite-dimensional. Passage to the Hilbert quotient preserves compactness. The diagonal identities, applied to any finite linear relation among the $\partial f_i$, give linear independence. But $E\in\mathcal V$ and
$\operatorname{ran}\partial=\ker([T,X]^1\to[T,E]^1)$ is closed, a contradiction.
\end{proof}

Now suppose $Q$ is Euclidean. We use the defect criterion, separation and the description of the regular tubes in \cite[\S\S7--9]{CB}. A simple in the regular category will be called a regular simple.

\begin{lem}\label{lem:regular-finite-pairing}
For preinjective $I$, preprojective $P$ and regular $R,S$ of finite dimension,
\[
 \dim[I,X],\ \dim[X,P],\ \dim[P,X]^1<\infty .
\]
There is a finite-codimensional subspace $L\subseteq[R,X]$ with $[X,S]L=0$.
\end{lem}

\begin{proof}
For each classical indecomposable $U$ let $l:U\to E$ be the left almost split map, using $U\to U/\operatorname{soc}U$ at an indecomposable injective. Then
\[
 \dim [U,X]/([E,X]l)<\infty .
\]
Indeed the left almost split property holds in $\mathcal V$ by the triangle argument of \thmref{prp:relative-criterion}. For an indecomposable injective $I_v$ a monomorphism has closed vertex images by finite dimensionality and splits by strict injectivity. A nonsection therefore has nonzero kernel, which contains the essential simple socle. Every nonzero class therefore gives a section. Infinitely many independent classes would split off successive copies of $U$ from $X$. Indeed, with $D_U(X)=[U,X]/([E,X]l)$, additivity gives
\[
 X\simeq U\oplus X'\quad\Longrightarrow\quad
 D_U(X)\simeq\End(U)/\operatorname{rad}\End(U)\oplus D_U(X')
 \simeq\C\oplus D_U(X').
\]
The complement still belongs to $\mathcal V$. The resulting pairwise annihilating finite-rank projections $e_i$ yield an endomorphism $\sum_i c_i e_i$ with $c_i>0$ and $\sum_i c_i\|e_i\|<\infty$. At a vertex of $U$ it is compact of infinite rank, contradicting the vertex test on its cone.

Write $I=\tau^a I_i$, $a\ge0$, for an indecomposable preinjective. By separation every nonzero successor is preinjective. A nonzero map $\tau^a I_i\to\tau^b I_j$ requires $b\le a$. Otherwise applying $\tau^{-a}$ in the finite-dimensional derived category gives a nonzero map from $I_i$ to a noninjective indecomposable, impossible since quotients of injectives are injective by heredity. For $a=b$ a nonisomorphism requires a path of positive length from $j$ to $i$, by the injective adjunction. Thus a chain of nonzero nonisomorphisms starting at $I$ has length less than $(a+1)|Q_0|$. Iteration of the finite-codimension assertion gives $\dim[I,X]<\infty$. Duality preserves the two almost split properties together by \thmref{prp:relative-criterion} and its dual, giving $\dim[X,P]<\infty$. For nonprojective preprojective $P$ apply $([P,X]^1)^\vee\simeq[X,\tau P]$. For projective $P$ the extension group vanishes.

By additivity take $R,S$ indecomposable regular of regular lengths $r,s$. Iterating the codimension assertion $n$ times gives
\[
 [R,X]=F_n+L_n,\qquad \dim F_n<\infty,\qquad
 L_n=\sum_{p:R\to R_n}[R_n,X]p,
\]
where $p$ ranges over length-$n$ paths of components of the left almost split maps. All intermediate terms are regular in the same tube by extension closure and tube orthogonality. Write $p=h_n\cdots h_1\ne0$ and let $a_i,b_i$ be the regular lengths of $\ker h_i,\Coker h_i$, respectively. Each $h_i$ is a nonisomorphism, so $a_i+b_i\ge1$. By uniseriality $\ker h_i$ is properly contained in the preceding image, since the composite survives. Thus
\[
 \ell(\operatorname{im}p)=r-\sum_i a_i>0,\qquad
 \ell(R_n/\operatorname{im}p)=\sum_i b_i\ge n-r+1 .
\]
For $n\ge r+s$ and $k:R_n\to S$ we have
$\ell(\ker k)\ge\ell(R_n)-s>\ell(\operatorname{im}p)$.
Uniseriality gives $kp=0$. Hence $[X,S]L_n=0$ as required.
\end{proof}

\begin{lem}\label{lem:tube-alternative}
For each regular tube $\mathcal R$ at least one of the following bounds holds.
\[
 \dim[R,X]<\infty\quad(R\in\mathcal R),\qquad
 \dim[R,X]^1<\infty\quad(R\in\mathcal R).
\]
\end{lem}

\begin{proof}
Otherwise, by regular composition series and duality there are regular simples $S,U$ in the tube with
$\dim[S,X]=\dim[X,U]=\infty$.
Write $p$ for the period and $S=\tau^d U$ with $0\le d<p$. Take $T$ of regular top $\tau^{-1}U$ and length $d+2$. By \cite[\S8, Lemma 2]{CB},
\[
 \operatorname{soc}_{\rm reg}T=\tau^{d+1}(\tau^{-1}U)=S,\qquad
 \operatorname{top}_{\rm reg}(\tau T)=U .
\]
This includes $p=1$.

Write $0\to S\to T\to R\to0$ with class $\eta$. In
\[
 [T,X]\longrightarrow[S,X]\xrightarrow{\partial}[R,X]^1
\]
the map $\partial$ has finite rank. Indeed for $g:X\to\tau R$,
$g_*\partial(f)=(gf)_*\eta$ vanishes for all $f$ in a fixed finite-codimensional subspace by \lemref{lem:regular-finite-pairing}. Naturality gives
\[
 \langle\partial(f),g\rangle
 =\langle g_*\partial(f),1_{\tau R}\rangle=0 .
\]
The pairing separates classes because the test differential has closed range. Hence $\partial$ vanishes on that subspace, and $\operatorname{im}([T,X]\to[S,X])=\ker\partial$ is infinite-dimensional.

For a noninjective $f:T\to X$ decompose its finite-dimensional image as $I\oplus R'$ with $I$ preinjective and $R'$ regular, by separation. The kernel of the projection composite $T\to R'$ contains $\ker f\ne0$. It is regular since the regular category is closed under kernels of maps between its objects. It therefore contains $S$, whence
\[
 f|_S\in\sum_{\substack{J\ {\rm indecomposable\ preinjective}\\
                         \dim J\le\dim T}} [J,X][S,J].
\]
This sum is finite-dimensional by \lemref{lem:regular-finite-pairing} and finiteness of the preinjectives of bounded dimension. We can therefore choose a monomorphism even after imposing finitely many linear conditions on $[T,X]$. Successively requiring orthogonality to the preceding vertex images gives the $f_i$ of \lemref{lem:orthogonal-obstruction}. The argument for monomorphisms uses only infinite-dimensional Hom from the regular socle of the prescribed uniserial. Over $Q^{\rm op}$ that socle for $(\tau T)^\vee$ is $U^\vee$, and $[U^\vee,X^\vee]\simeq[X,U]$. Thus we obtain monomorphisms $(\tau T)^\vee\to X^\vee$ with pairwise orthogonal vertex images. Dualizing gives the required surjections $g_i$, a contradiction.
\end{proof}

\begin{thm}\label{thm:euclidean-max}
For every finite acyclic Euclidean quiver the classical image is the largest preserving thick subcategory.
\end{thm}

\begin{proof}
By the vertex tests and \prpref{prp:split-evaluations} it suffices to prove $\dim X<\infty$. Choose an extending vertex $e$. By \prpref{prp:classical} a sink reflection transports the preserving subcategory and the classical image. Reflect the vertices preceding $e$ in a sink ordering, then apply degree splitting in the new category. It suffices to establish the result for all stalk summands in the reflected category, since the inverse reflections preserve the classical image. We may therefore assume that $e$ is a sink and that $X$ is concentrated in degree zero. Put $P=P_e$ and let $L$ be the indecomposable of dimension $\dim P+\delta$, where $\delta$ is the minimal imaginary root. By \cite[\S9, Construction and Lemma 1]{CB}, $P,L$ are preprojective bricks and
\[
 [L,P]=[L,P]^1=0,\qquad [P,L]=\C\alpha\oplus\C\beta .
\]
Every nonzero $\theta=s\alpha+t\beta$ is monic with regular indecomposable cokernel $R_\theta$. Write
\[
 H=[L,X],\qquad K=[P,X]=X_e,\qquad
 A=\alpha^*,\quad B=\beta^*:H\to K
\]
where the stars denote precomposition. The exact sequence
\[
 0\to[R_\theta,X]\to H\xrightarrow{sA+tB}K
 \to[R_\theta,X]^1\to[L,X]^1\to0
\]
and \lemref{lem:tube-alternative} show that every nonzero coefficient pair gives a semi-Fredholm operator. In detail, $\ker(sA+tB)=[R_\theta,X]$ and $\Coker(sA+tB)\hookrightarrow[R_\theta,X]^1$. The range is closed since it is the kernel of the continuous connecting map into a Hilbert space. The tube may vary with $\theta$. The semi-Fredholm index, with values in $\Z\cup\{\pm\infty\}$, is locally constant. Indeed after splitting the invertible part, a small perturbation reduces by elimination to a map from the original kernel to the original cokernel, one of which is finite-dimensional. Connectedness of $\mathbb P^1(\C)$ now gives either finite kernels throughout or finite cokernels throughout.

For operators $U,V$ write $D_n(U,V)$ for the $n$ by $n+1$ band matrix with $U$ on the diagonal and $-V$ on the superdiagonal. We claim
\[
 \dim\Coker D_n(A,B)<\infty,\qquad
 \dim\Coker D_n(A^\vee,B^\vee)<\infty\qquad(n\ge1).
\]
Consider the two presentations
\[
 \begin{aligned}
 0\to P^n&\xrightarrow{D_n(\alpha,\beta)^{\mathsf t}}L^{n+1}\to U_n\to0,\\
 0\to P^{n+1}&\xrightarrow{D_n(\alpha,\beta)}L^n\to V_n\to0 .
 \end{aligned}
\]
Since $P=S_e$ and $\alpha_e,\beta_e$ are independent, both maps are monic. Both cokernels are bricks. Indeed $[L,P]=[L,P]^1=0$ gives unique lifts of endomorphisms to the presentations by applying $[L,-]$. For the first presentation the two coefficient matrices are the inclusions $J_0,J_1:\C^n\to\C^{n+1}$ into the first and last $n$ coordinates, up to sign. A lift consists of complex matrices $C,D$ with $DJ_i=J_iC$. Comparing their common columns gives
\[
 C_{1,j+1}=C_{n,j}=0,\qquad C_{k+1,j+1}=C_{k,j}
 \quad (1\le j,k<n).
\]
Thus $C$ and $D$ are the same scalar times the identity. Transposition treats the other presentation. Writing $p=\dim P$, we have
\[
 \dim U_n=p+(n+1)\delta,\qquad \dim V_n=n\delta-p,\qquad
 \langle\delta,p\rangle=-1.
\]
Since $\langle\delta,\delta\rangle=0$, the defects are $-1$ and $1$, respectively. Thus $U_n$ is preprojective and $V_n$ preinjective. Applying $[-,X]$ gives
\[
 \Coker D_n(A,B)\hookrightarrow[U_n,X]^1,\qquad
 \ker\bigl(D_n(A^\vee,B^\vee)^\vee\bigr)\simeq[V_n,X].
\]
Here the second operator is the transpose band $H^n\to K^{n+1}$. Its range is the kernel of the continuous connecting map to $[V_n,X]^1$. By the closed-range theorem and reflexivity,
\[
 \dim\Coker D_n(A^\vee,B^\vee)=\dim[V_n,X]<\infty,\qquad
 \dim\Coker D_n(A,B)\le\dim[U_n,X]^1<\infty
\]
by \lemref{lem:regular-finite-pairing}.

Choose $(U,V)=(A,B)$ or $(A^\vee,B^\vee)$ so that every nontrivial pencil has finite kernel. By \lemref{lem:long-pencil}, $E_n=\ker D_n(U,V)$ is finite-dimensional for $n\gg0$. Put $E_0=\operatorname{dom}U$. Regard $D_n=D_n(U,V)$ as a two-term complex, with $D_0=(\operatorname{dom}U\to0)$. Let $p,q$ delete the last and first coordinates, respectively, in each degree. The overlap of two consecutive windows gives
\[
 0\to D_{n+1}\xrightarrow{(p,q)}D_n\oplus D_n
 \xrightarrow{(q,-p)}D_{n-1}\to0\quad(n\ge1).
\]
Indeed two strings glue precisely when their common coordinates agree. Hence
\[
 E_n^{\,2}\longrightarrow E_{n-1}\longrightarrow\Coker D_{n+1}
\]
is exact, including $n=1$. Hence
\[
 \dim E_{n-1}\le2\dim E_n+\dim\Coker D_{n+1},\qquad
 \dim\operatorname{codom}U\le2\dim E_0+\dim\Coker D_1 .
\]
Descending from any sufficiently large $n$ gives finiteness of both spaces. In particular $\dim X_e<\infty$.

The subrepresentation generated by $X_e$ is finite-dimensional. Its quotient lies in $\mathcal V$ and is supported on the Dynkin quiver $Q\setminus\{e\}$. The subcategory of objects there whose zero extensions belong to $\mathcal V$ is preserving: every finite path projective test lifts by retaining its path matrices, as in \lemref{lem:finite-Dynkin-window}. Thus \thmref{thm:finite-Dynkin-maximal} makes the quotient finite-dimensional.
\end{proof}

\subsection{The Tits form}

\begin{cor}\label{cor:tits-obstruction}
If $Q$ admits a proper preserving thick enlargement, then some finite connected full subquiver $S$ admits a vector $d\in\N^{S_0}$ with
\[
 q_S(d)=\sum_{v\in S_0}d_v^2-\sum_{a:u\to v\text{ in }S}d_ud_v<0.
\]
If $Q$ is finite, the enlargement contains a Hilbert representation supported on such an $S$, with infinite-dimensional space at every vertex of $S$.
\end{cor}

\begin{proof}
Suppose all finite restrictions are nonnegative. By the Dynkin and Euclidean classification \cite[\S4]{CB}, every finite connected full subquiver is Dynkin or Euclidean. A Euclidean subquiver cannot have a neighbor outside it. Indeed, for its null root $\delta$ and an adjacent vertex $w$,
\[
 q(2\delta+e_w)=1-2\sum_{v\sim w}m_{vw}\delta_v<0
\]
with $m_{vw}$ the edge multiplicity. Every infinite component is therefore exhausted by finite Dynkin trees. It is a path or has one trivalent vertex with two arms of length one, by the finite Dynkin list. Apply \thmref{thm:finite-Dynkin-maximal}, \corref{cor:infinite-dynkin-max} and \thmref{thm:euclidean-max} componentwise.

For finite $Q$ choose an infinite-dimensional stalk by \prpref{prp:split-evaluations}. Factor out the finite-dimensional subrepresentation generated by all finite-dimensional vertex spaces. Take a nonzero connected component of the remaining support. Its zero extension is a summand. The lifted path tests used in \thmref{thm:euclidean-max} apply to any full subquiver, since each path matrix still acts on the zero extension by the original matrix. Hence the support can be neither Dynkin nor Euclidean.
\end{proof}

\subsection{A necessary condition for multiple arrows}

\begin{prp}\label{prp:wild-rows}
Let $m\ge3$ and suppose a preserving thick subcategory for the $m$-arrow Kronecker quiver contains an infinite-dimensional Hilbert representation $(A_1,\ldots,A_m):H\rightrightarrows K$. For $W\subseteq\C^m$ of dimension $k\ge1$ with basis $w_1,\ldots,w_k$ put
\[
 A(w)=\sum_i w_i A_i,\qquad L_W=(A(w_1),\ldots,A(w_k)):H^k\to K.
\]
There exists $t\in\{1,\ldots,m\}$ such that all $L_W$ have closed range and
\[
 (\dim\ker L_W,\dim\Coker L_W)=
 \begin{cases}
  (\text{finite},\infty)& k<t,\\
  (\infty,\text{finite})& k\ge t .
 \end{cases}
\]
\end{prp}

\begin{proof}
Both vertex spaces are infinite-dimensional by the support argument of \corref{cor:tits-obstruction}. The row is a path matrix, hence a classical test differential. Independence of the $w_i$ allows an arbitrary off-diagonal row $C:H^k\to K$ in the corresponding test on a self-extension. As in \prpref{prp:Kronecker-pencil},
\[
 \operatorname{ran}
 \begin{pmatrix}L_W&C\\0&L_W\end{pmatrix}
 \text{ closed for all }C
 \quad\Longrightarrow\quad L_W\text{ semi-Fredholm}.
\]
The index is constant on the connected Grassmannian, by local choice of bases. The full row has finite cokernel, since its orthogonal complement splits off at the sink. If its kernel were finite too, sink reflection would give a representation with just one infinite-dimensional vertex, contrary to the same support argument.

Suppose all $k$-rows are Fredholm for some $k<m$. Fix $W_0$ of dimension $k-1$ and put $G=K/\operatorname{ran}L_{W_0}$, taking the zero row for $k=1$. Indeed $L_{W_0}$ has closed range and finite kernel by restriction of a Fredholm row to a closed subspace. Splitting off its invertible part gives
\[
 \pi A(w):H\to G\ \text{Fredholm for every }w\notin W_0,
 \qquad \pi:K\to G.
\]
Choose $u,v$ independent modulo $W_0$ and a parametrix $B$ for $\pi A(u)$. Then $B\pi A(v)-zI$ is Fredholm for every $z\in\C$, contradicting the nonempty spectrum in the Calkin algebra. Thus no row is Fredholm. The assertion follows from $\operatorname{ran}L_W\subseteq\operatorname{ran}L_{W'}$ for $W\subseteq W'$.
\end{proof}

\subsection{Restrictions to two arrows}

Write $A=A(u)$ and $B=A(v)$ for independent coefficient vectors $u,v$.
Let $P(j)$ denote the pair of inclusions
\[
 \C^j\rightrightarrows\C^{j+1},\qquad x\longmapsto(x,0),\ (0,x)
 \qquad(j\ge0).
\]
For a Hilbert space $G$ write $P(j;G)$ for the same pair on $G^j,G^{j+1}$.

\begin{thm}\label{thm:two-arrow-type}
Under the hypotheses of \prpref{prp:wild-rows}, dualize and interchange the vertices if necessary, so that every nonzero coefficient vector gives a map with finite-dimensional kernel. There is an integer $r\ge1$, independent of $u,v$, such that
\[
 \ind D_n(A,B)=
 \begin{cases}
 +\infty&1\le n<r,\\
 -\infty&n\ge r .
 \end{cases}
\]
All these operators have closed range. Moreover, for $G=\ell^2(\N)$,
\[
 (A,B)\simeq F_{u,v}\oplus P(r-1;G)\oplus P(r;G),
 \qquad \dim F_{u,v}<\infty .
\]
The isomorphism is one of bounded representations of the two-arrow quiver.
\end{thm}

\begin{proof}
Put $D_0:H\to0$. Fix $n\ge1$ and suppose $D_{n-1}$ has infinite kernel and finite cokernel for every ordered pair. We show that $D_n$ has the same infinite index sign for every pair.

Put $E=\ker D_{n-1}(A,B)$, $N=K/\operatorname{ran}B$, and let $\pi:K\to N$ be the quotient. For $w\notin\C v$ replace the last equation of $D_n$ by
\[
 Cx_{n-1}-Bx_n=0,\qquad C=A(w).
\]
Denote the resulting matrix by $M_w$ and put
\[
 T_w:E\to N,\qquad x\mapsto\pi Cx_{n-1}.
\]
Splitting off the invertible parts of $D_{n-1}$ and $B$ gives, up to bounded changes of coordinates,
\[
 M_w\simeq I\oplus T_w\oplus
 (0:\ker B\to\Coker D_{n-1}).
\]
In particular $T_w$ has closed range by the path test for $M_w$.

We claim that $M_w$ is semi-Fredholm. Otherwise $\ker M_w$ and
$(\operatorname{ran}M_w)^\perp$ are infinite-dimensional. The last coordinate projection on the latter has finite kernel, isomorphic to $\ker D_{n-1}^*$. Choose unit vectors $y^i$ therein with nonzero pairwise orthogonal last coordinates $y^i_n$ (rows numbered from $1$).

First suppose $w\notin\C u+\C v$. The map $\ker M_w\to H$, $x\mapsto x_{n-1}$, has finite kernel, by successive use of $\dim\ker A,\dim\ker B<\infty$. Choose unit vectors $x^i\in\ker M_w$ with $x^i_{n-1}$ nonzero and pairwise orthogonal. Varying only $C$ in the off-diagonal block of a self-extension, we can arrange
\[
 (\Delta M_w)x^i=(0,\ldots,0,c_i y^i_n)
\]
with a compact perturbation, by taking $c_i>0$ sufficiently small.

If $w=su+tv$ with $s\ne0$, take a finite-codimensional subspace $H_0\subset H$ on which every nontrivial pencil in $A,B$ is injective. Such a subspace follows from the finite cover in \lemref{lem:long-pencil}. For $0\ne x\in\ker M_w\cap H_0^{n+1}$ the vectors $x_0,\ldots,x_{n-1}$ are independent. Indeed $x_0\ne0$, and a first dependence $x_j\in\langle x_0,\ldots,x_{j-1}\rangle=L$ gives $AL\subseteq BL$. The endomorphism $(B|_L)^{-1}A|_L$ then has an eigenvalue, a contradiction. Choose unit vectors $x^i$ of this kind with their coordinate spans mutually orthogonal. Define $\Delta B=0$ and
\[
 \Delta A x^i_j=0\ (j<n-1),\qquad
 \Delta A x^i_{n-1}=s^{-1}c_i y^i_n .
\]
Extend each finite block by zero on the orthogonal complement of the span of its first $n$ vectors and choose $c_i>0$ so that its norm is at most $2^{-i}$. Their sum is compact and gives the same formula for $(\Delta M_w)x^i$.

In either case
\[
 \langle(\Delta M_w)x^i,y^j\rangle
 =\delta_{ij}c_i\|y^i_n\|^2 .
\]
Thus the compression from $\ker M_w$ to $(\operatorname{ran}M_w)^\perp$ is compact of infinite rank. This contradicts the path test on the self-extension, as in \prpref{prp:Kronecker-pencil}.

Consequently $T_w$ is semi-Fredholm for every $0\ne\bar w\in\C^m/\C v$. Its index is constant. If it were finite, choose two independent classes $\bar w_1,\bar w_2$ and a parametrix $S$ for $T_{w_1}$. Then
\[
 ST_{w_2}-zI_E\quad\text{is Fredholm for all }z\in\C,
\]
contrary to the Calkin spectrum on the infinite-dimensional space $E$. Taking $w=u$ and using connectedness of the ordered independent pairs proves the assertion about $D_n$.

By \lemref{lem:long-pencil} the first negative sign occurs at some $r$. For $n\ge r$ the first $r+1$ coordinates of a chain belong to $\ker D_r$ and each additional coordinate is determined modulo $\ker B$. The cokernel of $D_n$ maps onto that of $D_r$ by truncation. This proves the index formula.

For the decomposition put $E_j=\ker D_j$ for $j\ge0$ and $E_{-1}=K$. The first row is $(A,-B)$. For $j\ge1$ the successive kernel reflections have rows $(q,-p):E_j^2\to E_{j-1}$, where $p,q$ delete the last and first coordinates. Their kernels are $E_{j+1}$. The overlap sequence in \thmref{thm:euclidean-max} gives
\[
 0\to\Coker(q,-p)\to\Coker D_{j+1}
 \to(\Coker D_j)^2 .
\]
Hence the first $r-1$ rows have closed range of finite codimension and the next has closed range of infinite codimension and finite kernel. Here a bounded operator of finite algebraic corank has closed range by the open mapping theorem.

At this last step split off the orthogonal cokernel. The row on its range is the quotient of $E_{r-1}^2$ by a finite-dimensional kernel. Taking a finite-dimensional subspace of $E_{r-1}$ containing both coordinate projections of this kernel gives
$P(0;G)\oplus P(1;G)$ up to a finite-dimensional summand. Reversing each preceding reflection replaces $P(j;G)$ by $P(j+1;G)$ and restores only a finite-dimensional sink summand. Indeed the inverse takes the quotient of two copies of $G^{j+1}$ by the overlap $(p,-q)G^j$, giving $G^{j+2}$ with its two coordinate inclusions, up to the order and signs of the arrows. This proves the decomposition.
\end{proof}

For three arrows, after the duality in \thmref{thm:two-arrow-type}, $t=3$ gives $r=1$ and $t=2$ gives $r\ge2$. The theorem concerns each two-arrow restriction separately. It does not give a common decomposition for the three arrows.

\begin{exm}\label{exm:three-arrow-test}
The row and two-arrow conditions together do not suffice for membership in a preserving subcategory. Put
\[
 V=\C^3,\qquad \omega=\sum_{i=1}^3 e_i\otimes e_i,\qquad
 Y(w):V\to (V\otimes V)/\C\omega,\quad x\mapsto [w\otimes x].
\]
Take $X=Y\otimes G$, where $G=\ell^2(\N)$. For every plane $W\subset V$,
\[
 (W\otimes V)\cap\C\omega=0
\]
since $\omega:V^*\to V$ has rank three. Hence the two-arrow row on $Y$ is injective with cokernel of dimension two, whereas the full row is onto with one-dimensional kernel. Thus $t=3$ and each two-arrow restriction of $X$ is $P(0;G)\oplus P(1;G)$, so $r=1$. But
\[
 1_Y\otimes\operatorname{diag}(1,1/2,1/3,\ldots)\in\End(X)
\]
has nonclosed range at both vertices. Its cone fails the vertex tests.
\end{exm}

\subsection{Simultaneous restrictions for three arrows}

The decompositions in \thmref{thm:two-arrow-type} need not yield a single nonscalar endomorphism of the original representation. This holds for every value of $r$, even when all finite-dimensional remainders vanish.

\begin{lem}\label{lem:balanced-planes}
For each $r\ge1$ there is a finite-dimensional three-arrow representation $Y$ with $\End(Y)=\C$, $\dim\Ext^1(Y,Y)\ge2$ and surjective full row such that
\[
 (Y(u),Y(v))\simeq P(r-1)^p\oplus P(r)^q
\]
for all independent $u,v\in\C^3$, with fixed $p,q>0$.
\end{lem}

\begin{proof}
Take $h=r+3$ and set
\[
 (p,q)=
 \begin{cases}(3h,2h)&r=1,\\(h,h)&r\ge2,\end{cases}
 \qquad a=(r-1)p+rq,\quad b=a+p+q .
\]
Then $\lambda=b/a$ satisfies $1+\lambda^2-3\lambda<0$.
Work in the affine space of triples $Y_i:\C^a\to\C^b$.
For subspaces $S,T$ of dimensions $s,t$, the conditions $Y_iS\subset T$ have codimension $3s(b-t)$. Allowing $S,T$ to vary leaves codimension at least
\[
 3s(b-t)-s(a-s)-t(b-t)
 \ \ge\ s(a-s)(3\lambda-1-\lambda^2)
 \quad(0<s\le a,\ t\le\lambda s).
\]
Indeed the left side decreases up to $t=\lambda s$ since $2\lambda s<3s+b$. The bound is strict for $t<\lambda s$. Thus for a general triple every proper subrepresentation with $s>0$ has $t/s>\lambda$. This gives surjectivity of the full row. Applying the slope inequality to the kernel and image of an endomorphism after subtracting an eigenvalue at the source gives $\End(Y)=\C$. Hence
\[
 \dim\Ext^1(Y,Y)=1-a^2-b^2+3ab\ge2 .
\]

We verify the simultaneous rank conditions. For a fixed coefficient line, failure of injectivity has codimension $b-a+1>2$. We may therefore assume all nonzero combinations injective, since the lines form $\mathbb P^2$. Fix a plane with basis $u,v$ and put $A=Y(u)$, $B=Y(v)$. A nonzero chain in $\ker D_r(A,B)$ has $r+1$ independent entries by the first-dependence argument of \thmref{thm:two-arrow-type}. For fixed entries its equations impose $rb$ independent conditions. Projectivizing the entries gives codimension at least
\[
 rb-(r+1)a+1=p+1.
\]
For $n=r-1>0$, a nonzero left null vector of $D_n$ consists of covectors $y_1,\ldots,y_n$ spanning a space of dimension $k\ge1$. The pairs
\[
 (y_1,0),\ (y_2,-y_1),\ldots,(y_n,-y_{n-1}),\ (0,-y_n)
\]
span at least $k+1$ dimensions. Projection to the first factor has rank $k$ and the last nonzero $y_j$ gives a nonzero pair in its kernel. The equations on $A,B$ thus impose at least $(k+1)a$ conditions. The projective rank-$k$ stratum has dimension $k(b+n-k)-1$, so the codimension is at least
\[
 (k+1)a-k(b+n-k)+1
 =q+1+(n-k)(b-a-k)\ge q+1 .
\]
Both bounds exceed $\dim\operatorname{Gr}(2,3)=2$. The ranks are independent of the basis of the plane, since the chain equations are the coefficients of
$A\partial_z f-B\partial_w f=0$ on homogeneous forms, as in \lemref{lem:long-pencil}, and a change of basis is absorbed by a linear change of variables. Thus a general triple has $D_r$ injective and $D_{r-1}$ surjective on every plane.

Truncation gives surjectivity of all earlier rows $D_i$. The successive reflections in \thmref{thm:two-arrow-type} now have no discarded cokernel before the last step. The last row is injective with cokernel of dimension $p$ and source at the preceding vertex of dimension $\dim\ker D_{r-1}=q$. Reversing the reflections gives the stated pair.
\end{proof}

\begin{thm}\label{thm:scalar-all-planes}
For each integer $r\ge1$ there exists an infinite-dimensional transitive three-arrow representation $X$ with surjective full row of infinite-dimensional kernel and
\[
 (X(u),X(v))\simeq P(r-1;G)\oplus P(r;G)
 \qquad (u,v\text{ independent}),\qquad G=\ell^2(\N).
\]
It belongs to no preserving thick subcategory.
\end{thm}

\begin{proof}
Take $Y$ as in \lemref{lem:balanced-planes}. Write
\[
 d(S,T)=(TY_i-Y_iS)_{i=1}^3,\qquad
 \prod_{i=1}^3\HHom(\C^a,\C^b)=\operatorname{ran}d\oplus W
\]
where $\HHom$ denotes the space of linear maps. Choose independent $B,C\in W$. On an orthonormal basis indexed by $j\ge1$ put
\[
 De_j=j^{-1}e_j,\qquad Le_j=j^{-1}e_{j+1},\qquad
 X_i=Y_i\otimes I_G+\epsilon(B_i\otimes D+C_i\otimes L).
\]
The common commutant of $D,L$ is scalar, since commuting with $D$ forces diagonality and commuting with $L$ makes all diagonal entries equal.

Let $\rho$ be projection onto $\operatorname{ran}d$ along $W$. On matrices with entries in $\mathcal B(G)$ write $d_X(S,T)=(TX_i-X_iS)_i$. At $\epsilon=0$ the restriction of $(\rho\otimes1)d_X$ to a fixed complement of $\ker d$ tensored with $\mathcal B(G)$ is invertible onto $\operatorname{ran}d\otimes\mathcal B(G)$. It remains so for small $\epsilon$. Moreover
\[
 d_X(I_a\otimes R,I_b\otimes R)
 =\epsilon\bigl(B\otimes[R,D]+C\otimes[R,L]\bigr)
 \in W\otimes\mathcal B(G).
\]
Since $\ker d=\C(I_a,I_b)$, the projected equation forces every endomorphism to have this diagonal form. The unprojected equation gives $R\in\C I_G$ for $\epsilon\ne0$.

For each orthonormal coefficient pair the unperturbed pair $Z$ has a surjective orbit differential
\[
 (S,T)\longmapsto (TZ_i-Z_iS)_{i=1,2}.
\]
Indeed in finite dimension $\dim\HHom(P(i),P(j))=\max(0,j-i+1)$ by the two inclusions, so the kernel dimension is $(p+q)^2=(b-a)^2$. A finite-dimensional right inverse amplifies to a bounded right inverse. The inverse function theorem on a complement to the kernel therefore makes the orbit under bounded changes of bases open. The unperturbed pairs form a compact subset of this one orbit as the orthonormal frames vary. Thus a single small $\epsilon>0$ works for all frames. Invertible arrow changes preserve $P(j)$ up to isomorphism, as is also seen by realizing its arrows as multiplication by the variables on binary forms of degree $j-1$ for $j>0$. The full row remains onto with infinite kernel, by restriction to the orthogonal complement of its original kernel and $3a>b$.

Finally the classical test for $Y$ has arrow differential
\[
 d_{Y,X}(s,t)=(tY_i-X_i s)_i .
\]
This is a compact perturbation of $d\otimes I_G$. Projection onto $\operatorname{ran}d\otimes G$ is again invertible on the chosen complementary summand and kills the image of $(I_a\otimes x,I_b\otimes x)$, where $I_a\otimes x$ sends $v$ to $v\otimes x$. Thus
\[
 \operatorname{ran}d_{Y,X}\cap(W\otimes G)
 =\{-\epsilon(B\otimes Dx+C\otimes Lx):x\in G\}.
\]
The right side is the range of a compact injection of infinite rank, hence is not closed. This proves the last assertion.
\end{proof}

\begin{prp}\label{prp:no-essential-copies}
Let $Q$ be finite and acyclic, $0\ne Y$ finite-dimensional and $X$ a Hilbert representation. Suppose there are bounded sequences of vertex maps $s_j:Y\to X$, $t_j:X\to Y$ such that
\[
 \|d_{Y,X}s_j\|+\|d_{X,Y}t_j\|\to0,\qquad
 t_js_j\to1_Y,\qquad s_j\to0\ \text{weakly}.
\]
Then $X$ belongs to no preserving thick subcategory. In particular this holds if, up to bounded changes of coordinates, its arrows differ by compact operators from those of $(Y\otimes G)\oplus Z$ for any Hilbert representation $Z$.
\end{prp}

\begin{proof}
Otherwise both arrow differentials have closed range by the classical tests and the dual calculation of Section~\ref{sec:further}. Orthogonal projection onto their kernels changes $s_j,t_j$ by $o(1)$ in norm. We thus have actual morphisms with the same limits. For each fixed $i$, $\|t_i s_j\|\to0$ since $Y$ is finite-dimensional.

Given finitely many pairwise annihilating idempotents with images isomorphic to $Y$, let $e$ be their sum. Then $\|es_j\|\to0$ and $t_j(1-e)s_j\to1_Y$. For large $j$ the idempotent
\[
 (1-e)s_j\bigl(t_j(1-e)s_j\bigr)^{-1}t_j(1-e)
\]
adds another such summand. Beginning with $e=0$ gives infinitely many idempotents $e_i$. Choose $c_i>0$ with $\sum_i c_i\|e_i\|<\infty$. At any vertex of the support of $Y$, $\sum_i c_i e_i$ is compact of infinite rank, contradicting the vertex test on its cone. For the last assertion take the coordinate inclusions and projections of $Y\otimes G$. Compactness gives both error estimates, using adjoints for the projections.
\end{proof}

\subsection{Closed tests without approximate summands}

We now show that all finite-dimensional tests, even on all iterated self-extensions, do not force the sequences of \prpref{prp:no-essential-copies}. We first give the matrix scaling argument needed below. For the general scaling problem see \cite{Franks}.

\begin{lem}\label{lem:scale-strict}
Let $B_i:E\to F$ be finitely many maps of finite-dimensional Hilbert spaces and let $\alpha>0$. Suppose
\[
 \dim\sum_i B_i S>\alpha\dim S\qquad(0\ne S\subseteq E).
\]
Then there are invertible $P,Q$ such that $C_i=QB_iP$ satisfy
\[
 \sum_i C_i^*C_i=I_E,\qquad
 \left\|\sum_i C_iC_i^*\right\|<\alpha^{-1}.
\]
\end{lem}

\begin{proof}
Assume $E\ne0$. Choose $0<t<\alpha^{-1}$ so that $\dim S<t\dim\sum_i B_i S$ for every nonzero $S$, using the finite set of dimension pairs. Put
\[
 M(Z)=\sum_i B_i^*ZB_i,\qquad
 f(Z)=\log\det M(Z)-t\log\det Z\quad(0<Z\le I_F).
\]
The common kernel is zero. We show that $f$ attains its minimum. Along a sequence approaching the singular boundary, pass to a subsequence with convergent orthonormal eigenbases and eigenvalues $e^{-x_1},\ldots,e^{-x_b}$, where $b=\dim F$ and $0\le x_1\le\cdots\le x_b\to\infty$. Write $u_j$ for the limiting basis. From the rows $u_j^*B_i$, in order of increasing $j$, select a basis of $E^*$ greedily. The number selected from groups $j,\ldots,b$ is
\[
 k_j=\dim\{v:B_i v\in\langle u_j,\ldots,u_b\rangle\ \text{for all }i\}
 < t(b-j+1).
\]
Indeed the first $j-1$ groups contribute the rank of the corresponding stacked matrix. Its kernel has dimension $k_j$ and its images under all $B_i$ lie in a space of dimension $b-j+1$. Put $k_{b+1}=x_0=0$. The selected minor for the moving bases stays bounded away from zero. Cauchy--Binet applied to the stack of the $Z^{1/2}B_i$ in the moving output bases gives
\[
 \det M(Z)\ge e^{-C}\exp\!\left(-\sum_{j=1}^b(k_j-k_{j+1})x_j\right).
\]
Consequently
\[
 f(Z)\ge -C+\sum_{j=1}^b\bigl(t(b-j+1)-k_j\bigr)(x_j-x_{j-1})
 \longrightarrow+\infty .
\]
At a minimum $Z$, the variation $Z-\epsilon vv^*$ is feasible for small $\epsilon>0$. Hence
\[
 0\le Df_Z(-vv^*)=v^*\left(tZ^{-1}-\sum_i B_iM(Z)^{-1}B_i^*\right)v.
\]
With $P=M(Z)^{-1/2}$ and $Q=Z^{1/2}$ we get $\sum_i C_i^*C_i=I_E$ and $\sum_i C_iC_i^*\le tI_F$.
\end{proof}

\begin{thm}\label{thm:irrational-tests}
Let $m\ge3$, let $H,K$ be infinite-dimensional and let
$V_i:H\to K$, $W_i:K\to H$ satisfy
\[
 V_i^*V_j=\delta_{ij}I_H,\qquad W_i^*W_j=\delta_{ij}I_K .
\]
Choose $c>0$ with $\alpha=c^2$ irrational and $1<\alpha<2$. Put
$X_i=V_i+cW_i^*$. Let $Z$ be any representation with a finite vertexwise split filtration whose factors are $X$.
\begin{enumerate}
\item For every tuple of scalar matrices $B_i:E\to F$ of the same size,
$\sum_i B_i\otimes Z_i$ has closed range. In particular both $d_{Y,Z}$ and $d_{Z,Y}$ have closed range for every finite-dimensional $Y$.
\item For no nonzero finite-dimensional $Y$ are there uniformly bounded vertex maps $s_j:Y\to Z$, $t_j:Z\to Y$ satisfying
\[
 \|d_{Y,Z}s_j\|+\|d_{Z,Y}t_j\|\to0,\qquad \|t_js_j-1_Y\|\to0 .
\]
\end{enumerate}
\end{thm}

\begin{proof}
Write $B(S)=\sum_i B_i S$. If $\dim B(S)>\alpha\dim S$ for $S\ne0$, apply \lemref{lem:scale-strict}. Then
\[
 \left\|\sum_i (C_i\otimes V_i)x\right\|=\|x\|,\qquad
 \left\|\sum_i C_i\otimes W_i^*\right\|^2
 =\left\|\sum_i C_iC_i^*\right\|<c^{-2},
\]
where the first sum acts on $x\in E\otimes H$. Hence $\sum_i B_i\otimes X_i$ is bounded below. Applying this to $c^{-1}X_i^*=W_i+c^{-1}V_i^*$ shows that the sum is onto if
$\dim\sum_i B_i^*T>\alpha^{-1}\dim T$ for all $0\ne T\subseteq F$.

Choose $S\subseteq E$ minimizing $\dim B(S)-\alpha\dim S$ and set $U=B(S)$. For $S'\supsetneq S$ minimality and irrationality give
\[
 \dim B(S')-\dim U>\alpha(\dim S'-\dim S).
\]
For $0\ne T\subseteq U$ let $S'=\{s\in S:B_i s\perp T\ \text{for all }i\}$. Then $S'\ne S$ and
\[
 \dim T\le\dim U-\dim B(S')<\alpha(\dim S-\dim S')
 =\alpha\dim\sum_i(B_i|_{S\to U})^*T.
\]
Here $(B_i|_{S\to U})^*$ takes values in $S$. The two strict inequalities follow because a nonzero integer multiple of $\alpha$ is never an integer. The restriction tuple on $S\to U$ therefore gives a surjection and the quotient tuple on $E/S\to F/U$ gives a bounded below map. In a vertex splitting of the filtration of $Z$ each of these two operators has the form $D+N$ with $D$ diagonal and $N$ strictly upper triangular. If $DP=I$ or $QD=I$ with diagonal $P$ or $Q$, respectively, then
\[
 (D+N)P(I+NP)^{-1}=I\quad\text{or}\quad
 (I+QN)^{-1}Q(D+N)=I,
\]
since the inverses are finite geometric sums. Consequently, in the coefficient decompositions $S\oplus S^\perp$ and $U\oplus U^\perp$,
\[
 \sum_i B_i\otimes Z_i=\begin{pmatrix}L&*\\0&R\end{pmatrix},
 \qquad \operatorname{ran}L=U\otimes Z_2,\qquad R\text{ bounded below}.
\]
Its range is $(U\otimes Z_2)\oplus\operatorname{ran}R$. To pass to the arrow differential let $J:Y_2^*\to(Y_1^*)^m$ send $\ell$ to $(\ell Y_i)_i$, using linear duals. Let $\pi$ project onto $(\operatorname{ran}J)^\perp$ and let $\iota_i$ be the coordinate inclusions. Identifying maps out of $Y_j$ with tensors, we get
\[
 \operatorname{ran}d_{Y,Z}
 = (\operatorname{ran}J\otimes Z_2)\oplus
 \operatorname{ran}\left(\sum_i (\pi\iota_i)\otimes Z_i\right).
\]
Indeed the first summand is the range of $t\mapsto(tY_i)_i$. Taking adjoints identifies the reverse differential, up to sign, with the forward differential on the opposite quiver. The adjoint filtration in reverse order has diagonal arrows $X_i^*=c(W_i+c^{-1}V_i^*)$. The range argument uses only positive irrationality and thus applies with $\alpha^{-1}$ as well.

For finite-dimensional $D\subset H$ put $J=\sum_i X_iD$ and let $P_J$ be the orthogonal projection. For an orthonormal basis $(e_j)$ of $D$,
\[
 m\dim D-\dim J
 \le\sum_{i,j}\|(1-P_J)V_i e_j\|^2
 \le c^2\sum_{i,j}\|W_i^*e_j\|^2\le\alpha\dim D .
\]
The first inequality uses orthonormality of the $V_i e_j$. Applying the same estimate to the adjoints and passing to the associated graded spaces gives
\[
 \dim\sum_i Z_iD\ge(m-\alpha)\dim D,\qquad
 \dim\sum_i Z_i^*J\ge(m-\alpha^{-1})\dim J
\]
for finite-dimensional subspaces at the respective vertices. Indeed the graded image contains the sum of the images of the graded subspace, and the adjoints use the reversed filtration.

For either differential $d$ in (1), closed range gives $\|u-P_{\ker d}u\|\le C_d\|du\|$. Thus the projections $s'_j,t'_j$ onto the morphism spaces satisfy
\[
 \|t'_js'_j-1_Y\|\le
 \|t'_j-t_j\|\,\|s'_j\|+\|t_j\|\,\|s'_j-s_j\|+\|t_js_j-1_Y\|\to0 .
\]
For large $j$ this splits off $Y$. A summand of dimension $(a,b)$ gives, via its inclusion and the adjoint of its retraction,
\[
 b\ge(m-\alpha)a,\qquad a\ge(m-\alpha^{-1})b .
\]
Both factors exceed one, so $a=b=0$.
\end{proof}

\begin{exm}\label{exm:fock-row}
Take $H=K=\ell^2$ of the finite words on $m$ letters, including the empty word, and set $V_i=W_i=L_i$ with $L_i e_w=e_{iw}$. Write $R_j e_w=e_{wj}$. The commutators
\[
 [L_i^*,R_j]=\delta_{ij}P_{\varnothing},\qquad
 [L_i,R_j^*]=-\delta_{ij}P_{\varnothing}
\]
give $[X_i,R_j+cR_j^*]=0$. Hence $T=R_j+cR_j^*-(1+c)I$ at both vertices is an endomorphism. It is injective since equality in
$\operatorname{Re}\langle R_j x,x\rangle\le\|x\|^2$ requires $R_jx=x$, and the shift has no fixed vector other than zero. Yet
\[
 x_N=N^{-1/2}\sum_{k=0}^{N-1}e_{j^k},\qquad
 \|x_N\|=1,\qquad
 Tx_N=\frac{e_{j^N}-e_{\varnothing}-c e_{j^{N-1}}}{\sqrt N}.
\]
Thus its cone fails the vertex test. The obstruction appears even though all finite iterated self-extensions pass the tests of \thmref{thm:irrational-tests}.
\end{exm}

\subsection{A sufficient condition modulo finite rank}

Let $\mathcal F$ be the ideal of finite-rank maps in $\hb$. We use the algebraic quotient, without taking the norm closure of $\mathcal F$. Write $\overline M$ for the image of a representation in $\Rep(Q,\hb/\mathcal F)$. An arrow family in this quotient always lifts to a representation since $Q$ has no relations.

\begin{prp}\label{prp:finite-rank-brick}
Let $Q$ be finite and acyclic. Suppose $X$ is infinite-dimensional, every iterated vertexwise split extension of $X$ passes all classical closed-range tests, and
\[
 \End_{\Rep(Q,\hb/\mathcal F)}(\overline X)=\C1_{\overline X}.
\]
Then $\operatorname{thick}(\mathcal U_Q\cup\{X\})$ is a proper preserving enlargement of $\mathcal U_Q$.
\end{prp}

\begin{proof}
In the quotient diagram category let $\mathcal B$ consist of objects filtered by $\overline X$ with vertexwise split sequences, including zero. Every map $f:M\to N$ in $\mathcal B$ factors as a vertexwise split epimorphism followed by a vertexwise split monomorphism, with kernel, image and cokernel in $\mathcal B$.

\smallskip\noindent\emph{Filtrations.} A nonzero map $\overline X\to N$ lands in a first filtration step $N_j$ with nonzero composite to $N_j/N_{j-1}$. This composite is invertible. Thus the map splits in $N_j$ and its quotient in $N$ has the remaining factors. For general $M$ restrict $f$ to the first factor $M_1$. If the restriction is zero, apply induction to $M/M_1\to N$ and extend its kernel by $M_1$. Otherwise pass to $M/M_1\to N/f(M_1)$. Write $h$ for the induced map. In vertex splittings, identifying the first factors by $f|_{M_1}$, we have
\[
 f_v=\begin{pmatrix}1&b_v\\0&h_v\end{pmatrix},\qquad
 f_v\begin{pmatrix}1&-b_v\\0&1\end{pmatrix}
 =\begin{pmatrix}1&0\\0&h_v\end{pmatrix}.
\]
The second matrix acts only at the vertex. The projection $M\to M/M_1$ induces $\ker f\simeq\ker h$, the projection $N\to N/f(M_1)$ induces $\Coker f\simeq\Coker h$, and
\[
 0\to f(M_1)\to\operatorname{im}f\to\operatorname{im}h\to0
\]
splits at each vertex. These statements are natural in the arrows since the kernel and image maps are induced by the projections. This proves the claim by induction. All kernels and cokernels here are formed using split maps at the vertices, so no abelian structure on $\hb/\mathcal F$ is needed.

\smallskip\noindent\emph{Lifting to Hilbert spaces.} Let $\mathcal C$ consist of Hilbert representations $M$ with $\overline M\in\mathcal B$. A morphism $f$ in $\mathcal C$ has closed range at every vertex. Indeed the factorization gives vertex maps $g$ with $fgf-f$ of finite rank. Hence
\[
 (1-fg)|_{\operatorname{ran}f}\ \text{has finite rank}.
\]
For $y\in\overline{\operatorname{ran}f}$ continuity gives
\[
 y=fgy+(1-fg)y\in\operatorname{ran}f+\operatorname{ran}(f-fgf)=\operatorname{ran}f.
\]
Conversely a closed-range operator has a bounded generalized inverse, obtained by inverting on the orthogonal complement of the kernel and extending by zero. Thus $f$ has closed range exactly when $\bar f\bar g\bar f=\bar f$ for some $\bar g$. Actual kernels and cokernels now descend to the split vertex kernels and cokernels, so belong to $\mathcal C$, as do extensions and summands.

Choose splittings of the filtration of $\overline M$ and lift its upper triangular arrows with diagonal $X$. This gives an iterated extension $Z$ of $X$ with $\overline Z\simeq\overline M$. For every finite-dimensional $U$ the tests in \thmref{thm:row-tests} therefore satisfy
\[
 \overline{\partial_U(M)}=b\,\overline{\partial_U(Z)}\,a^{-1}
\]
for isomorphisms $a,b$ in $\hb/\mathcal F$ induced by the vertex isomorphisms. The generalized inverse identity is invariant under these changes of coordinates. Hence $M$ passes all the tests.

\smallskip\noindent\emph{Passage to complexes.} Let $f$ be a map between finite sums of shifts of objects of $\mathcal C$. At every vertex it is represented on zero-differential complexes by its degree maps $f^i_v$. Since these have closed range the vertex cones split in $\K^b(\hb)$. Their cohomology representations fit into the natural vertexwise split sequences
\[
 0\to\Coker f^i\to H^i(\Cone f)\to\ker f^{i+1}\to0.
\]
Thus the middle terms belong to $\mathcal C$. By \prpref{prp:split-evaluations} the cone is again a finite sum of shifts from $\mathcal C$. For a retract, the vertex left cohomology objects are summands of Hilbert stalks and their representations belong to $\mathcal C$, so the same splitting applies. This proves thickness. The tests above and \corref{cor:relative-closed-class} give preservation.

For finite acyclic $Q$ all vertex projectives are classical targets. Their tests on $Z\in\mathcal U_Q$ give finite-dimensional vertex cohomology in every degree and closed vertex differential ranges by \thmref{thm:relative-AR} and \corref{cor:relative-closed-class}. Hence \prpref{prp:split-evaluations} identifies $\mathcal U_Q$ with the classical image. It lies in the thick subcategory just constructed since finite-dimensional objects become zero modulo $\mathcal F$. Finally $X\notin\mathcal U_Q$ by an infinite-dimensional vertex evaluation.
\end{proof}

For \thmref{thm:irrational-tests} the remaining hypothesis of \prpref{prp:finite-rank-brick} is the following implication for bounded $S,T$:
\[
 \bigl(TX_i-X_iS\in\mathcal F\ \text{for all }i\bigr)
 \ \Longrightarrow\
 \bigl(S-\lambda I,\ T-\lambda I\in\mathcal F
             \ \text{for some }\lambda\in\C\bigr).
\]
The next theorem excludes the entire family.

\subsection{An obstruction from wandering vectors}

We first record a consequence of preservation for any finite acyclic quiver. If $X$ belongs to a preserving thick subcategory, then
\begin{equation}\label{eq:frclosed}
 (T_v X_a-X_aT_u\in\mathcal F\ \text{for every }a:u\to v)
 \quad\Longrightarrow\quad
 \operatorname{ran}T_v\text{ is closed for every }v .
\end{equation}
Indeed put $D_a=T_vX_a-X_aT_u$ and let
\[
 M_u=\bigcap_{p:u\to w,\ a:w\to v}\ker(D_a X_p),
\]
including trivial paths. These spaces form a closed subrepresentation of finite codimension since there are only finitely many paths. Thus $M$ belongs to the subcategory and $T|_M:M\to X$ is a morphism. The vertex tests on its cone give closed ranges for the restrictions. Adding a finite-dimensional complement at each vertex proves \eqref{eq:frclosed}.

\begin{thm}\label{thm:wandering-rigidity}
Let $m\ge2$ and let $V_i:H\to K$, $W_i:K\to H$ be isometries with
$V_i^*V_j=\delta_{ij}I_H$ and $W_i^*W_j=\delta_{ij}I_K$ on nonzero Hilbert spaces. For any $c\in\C$ put $X_i=V_i+cW_i^*$. Then there exist $S,T$ with
\[
 TX_i-X_iS\in\mathcal F\quad(1\le i\le m),\qquad
 \operatorname{ran} S\ \text{not closed}.
\]
In particular $X$ belongs to no preserving thick subcategory, and
$\End_{\Rep(Q,\hb/\mathcal F)}(\overline X)$ is infinite-dimensional.
\end{thm}

\begin{proof}
Fix a unit vector $\eta\in H$. Choose a unitary $B$ on $H$ carrying $W_1V_1\eta$ to $\eta$ and equal to the identity on the orthogonal complement of the span of these two vectors. Then
\[
 \widetilde W_i=BW_i,\qquad
 \widetilde W_i^*\widetilde W_j=\delta_{ij}I_K,\qquad
 \widetilde W_1V_1\eta=\eta,\qquad
 \widetilde W_i-W_i\in\mathcal F.
\]
Thus replacing all $W_i$ by $\widetilde W_i$ leaves $\overline X$ unchanged.

On $H\oplus K$ put
\[
 U_i=\begin{pmatrix}0&\widetilde W_i\\ V_i&0\end{pmatrix},
 \qquad h=(\eta,0),\qquad \xi=U_2U_1 h .
\]
Then $U_i^*U_j=\delta_{ij}I$ and $U_1^2h=h$. For each word $w$ write $U_w$ for the ordered product, with $U_\varnothing=I$. If $w$ is nonempty, choose $2N>|w|$. Since
\[
 \xi=U_2U_1^{2N+1}h,\qquad U_w\xi=U_wU_2U_1h,
\]
the prefixes of length $|w|+1$ differ at the last letter. Hence $\xi\perp U_w\xi$. Cancelling common prefixes shows that $(e_w)_w=(U_w\xi)_w$ is orthonormal.

Let $P$ project onto $L=\overline{\langle e_w\rangle}$. The even words lie in $H$ and the odd words in $K$. Since $U_i e_w=e_{iw}$ and $U_i^*e_{jw}=\delta_{ij}e_w$,
\[
 (I-P)U_iP=0,\qquad \operatorname{rank}PU_i(I-P)\le1.
\]
For a word $b$ of length two define $Re_w=e_{wb}$ on $L$ and $R=0$ on $L^\perp$. On $L$ right concatenation commutes with left concatenation. Its commutator with the adjoint of the compressed left shift vanishes on every nonempty word. The two block identities therefore give
\[
 [R-P,U_i],\ [R-P,U_i^*]\in\mathcal F .
\]
Write $R-P=S\oplus T$ by parity. Taking the lower left blocks gives
$TV_i-V_iS,\ T\widetilde W_i^*-\widetilde W_i^*S\in\mathcal F$, hence $TX_i-X_iS\in\mathcal F$ for the original arrows.

On $L$ the right shift has no fixed vector other than zero. Consequently $\ker S=H\ominus(L\cap H)$, and
\[
 x_N=N^{-1/2}\sum_{k=0}^{N-1}e_{b^k}\in(\ker S)^\perp,\qquad
 \|x_N\|=1,\qquad Sx_N=N^{-1/2}(e_{b^N}-e_\varnothing).
\]
Thus $\operatorname{ran}S$ is not closed, contradicting \eqref{eq:frclosed} if $X$ belongs to a preserving subcategory. Finally, for every nonzero polynomial $p$, the restriction of $p(S)$ to $\overline{\langle e_{b^k}:k\ge0\rangle}$ is a nonzero polynomial in the unilateral shift and has infinite rank. The class of $(S,T)$ therefore generates a copy of $\C[t]$.
\end{proof}

\begin{cor}\label{cor:reduce-wot}
Every $X$ of \thmref{thm:irrational-tests} passes the classical tests on all its finite iterated self-extensions, but $\operatorname{thick}(\mathcal U_Q\cup\{X\})$ is not preserving.
\end{cor}

\begin{proof}
Apply \thmref{thm:irrational-tests} and \thmref{thm:wandering-rigidity}.
\end{proof}

\begin{prp}\label{prp:one-space}
In the notation of \thmref{thm:irrational-tests} assume $\sum_i V_iV_i^*=I_K$ and $\sum_i W_iW_i^*=I_H$. Set $V=(V_1,\ldots,V_m):H^m\to K$ and $A_{ij}=W_i V_j$. On $H^m$ put
\[
 U=m^{-1/2}[A_{ij}]_{i,j=1}^m,\qquad z=-1/(c\sqrt m),\qquad
 E_z=(I-zU)^{-1}\ker U^*.
\]
Then projection to the source induces an algebra isomorphism
\[
 \End_{\Rep(Q,\hb/\mathcal F)}(\overline X)
 \simeq
 \{S\in\mathcal B(H):(I-P_{E_z})S^{(m)}P_{E_z}\in\mathcal F\}/\mathcal F .
\]
\end{prp}

\begin{proof}
The block identity $U^*U=I$ follows from $A_{ij}^*A_{kl}=\delta_{ik}\delta_{jl}I$. Under $V^*:K\to H^m$ the full row becomes
\[
 M=V^*(X_1,\ldots,X_m)=I+c\sqrt m\,U^*.
\]
Since $|z|<1$, $U^*-zI=U^*(I-zU)$ is onto with kernel $E_z$. Choose $J$ with $MJ=I$ and $JM=I-P_{E_z}$. Writing $T'=V^*TV$, the relation $T'M-MS^{(m)}\in\mathcal F$ forces
\[
 T'\equiv MS^{(m)}J\pmod{\mathcal F},\qquad
 MS^{(m)}P_{E_z}\in\mathcal F .
\]
Conversely this choice of $T'$ works under the second condition, which is equivalent to the displayed compression condition by multiplication by $J$ and $M$. This proves the assertion.
\end{proof}

Conversely any family of $m^2$ isometries $A_{ij}$ with mutually orthogonal ranges summing to $H$ is obtained by taking $K=H^m$, the coordinate inclusions $V_j$ and the rows $W_i=(A_{i1},\ldots,A_{im})$. Thus by \thmref{thm:wandering-rigidity} the algebra in \prpref{prp:one-space} contains a polynomial algebra even when the $A_{ij}$ generate $\mathcal B(H)$ in the weak operator topology, as in \cite{DavidsonFree}. The finite-rank perturbation used in the proof need not preserve the weakly closed algebra.

\subsection{A scalar endomorphism algebra modulo finite rank}

We next show that the scalar hypothesis of \prpref{prp:finite-rank-brick} can be realized separately. All tensor products in the following proof are algebraic.

\begin{lem}\label{lem:diagonal-pair}
Suppose $(x_n),(y_n)$ are bounded scalar sequences, the $x_n$ are distinct, and every nonzero $p\in\C[x,y]$ satisfies $p(x_n,y_n)\ne0$ for all sufficiently large $n$. Put $D_x=\operatorname{diag}(x_n)$ and $D_y=\operatorname{diag}(y_n)$ on $\ell^2(\N)$. Then
\[
 [D_x,S],\ [D_y,S]\in\mathcal F
 \quad\Longrightarrow\quad S\in\ell^\infty(\N)_{\rm diag}+\mathcal F .
\]
\end{lem}

\begin{proof}
Let $L=\C^\N/\C^{(\N)}$ be the space of all sequences modulo finite support. It is a vector space over $k=\C(x,y)$ by pointwise evaluation at $(x_n,y_n)$, since every nonzero denominator is eventually nonzero. A matrix of finite algebraic rank defines a tensor in $L\otimes_\C L$ by taking its column and row factors modulo finite support. Two such matrices give the same tensor precisely when they agree for $i,j$ sufficiently large. Indeed the kernel of the quotient on tensors is the sum of the two subspaces with one finitely supported factor, and the tensor product of the sequence spaces embeds in the space of matrices by outer products.

Let $A,B$ be the tensors of $[D_x,S],[D_y,S]$, respectively. With $a=x\otimes1-1\otimes x$ and $b=y\otimes1-1\otimes y$ one has
\[
 bA=aB.
\]
Now $L\otimes_\C L$ is free over $k\otimes_\C k$ by taking a $k$-basis of $L$ in each factor. The coefficient ring is the localization of $\C[x_1,y_1,x_2,y_2]$ at products of nonzero polynomials in the two separate pairs. The relatively prime elements $x_1-x_2$ and $y_1-y_2$ remain coprime in the sense of divisibility. Euclid's lemma in each free coordinate gives $A=aC$ for some $C\in L\otimes_\C L$.

Lift $C$ to a finite algebraic rank matrix $(c_{ij})$. For some $N$,
\[
 (x_i-x_j)(s_{ij}-c_{ij})=0\qquad(i,j\ge N).
\]
On this tail the two matrices thus agree off the diagonal. Each tail column of $C$ is square summable since it differs from the corresponding column of $S$ in at most one entry. On the finite-dimensional span of these columns finitely many coordinate evaluations determine the norm up to a constant. Those finitely many rows of $C$ are square summable for the same reason. Thus $\sum_{i,j\ge N}|c_{ij}|^2<\infty$, so the tail of $C$ defines a bounded finite-rank operator. Removing the first $N-1$ rows and columns of $S$ changes it by finite rank. The remaining difference is bounded diagonal.
\end{proof}

\begin{thm}\label{thm:explicit-fr-brick}
Let $G=\ell^2(\{1,2,\ldots\})$, $Re_n=e_{n+1}$ and $De_n=2^{-n!}e_n$. The three-arrow representation $Y=(I,R,D):G\rightrightarrows G$ satisfies
\[
 \End_{\Rep(Q,\hb/\mathcal F)}(\overline Y)=\C1_{\overline Y}.
\]
However, no preserving thick subcategory contains $Y$.
\end{thm}

\begin{proof}
The identity arrow gives $T-S\in\mathcal F$. Hence $[S,R],[S,D]\in\mathcal F$. Since $\bar R^{-1}=\overline{R^*}$, we also have $[S,R^*DR]\in\mathcal F$. Put $x_n=2^{-n!}$ and $y_n=x_{n+1}=x_n^{n+1}$. In a nonzero polynomial $\sum a_{ij}x^iy^j$ choose the least $j_0$ occurring and then the least $i_0$ for this $j_0$. We have
\[
 \frac{p(x_n,y_n)}{x_n^{i_0+(n+1)j_0}}\longrightarrow a_{i_0j_0}\ne0 .
\]
By \lemref{lem:diagonal-pair}, $S=\operatorname{diag}(s_n)+F$ with $F\in\mathcal F$. The weighted shift with weights $s_{n+1}-s_n$ has finite rank, so $s_n$ is eventually constant. This proves the equality. The single-arrow path test $D$ fails since $D$ is compact of infinite rank.
\end{proof}

Thus neither of the two hypotheses of \prpref{prp:finite-rank-brick} implies the other. We next prove that both hold for a single representation on every finite connected acyclic quiver of negative Tits value.

\subsection{Simultaneous closed-range tests}

We construct $X=G+K$ in two steps. First we choose a direct sum $G$ of finite-dimensional representations for which the closed-range tests survive every compact arrow perturbation and every finite iterated self-extension (\prpref{prp:compact-test-stability}). We then choose a compact perturbation $K$ which forces all endomorphisms modulo finite rank to be scalar (\lemref{lem:baire-corner}). The first step uses rational independence of the weights. The second uses the strict inequalities in \eqref{eq:negative-weight}.

Throughout the construction $Q$ is finite and acyclic. Assign positive real weights $d_v$ to its vertices, linearly independent over $\mathbb Q$. For tuples of finite-dimensional spaces put
\[
 |E|_d=\sum_v d_v\dim E_v .
\]
Given coefficient maps $C_v:E_v\to F_v$ and $B_a:E_u\to F_v$ for $a:u\to v$, set
\[
 L(X)=\bigoplus_v C_v\otimes I_{X_v}
          +\sum_{a:u\to v} B_a\otimes X_a,\qquad
 L(S)_v=C_v S_v+\sum_{a:u\to v}B_a S_u .
\]
The terms in the first formula occupy the indicated matrix blocks. We call the datum strictly expanding if $|L(S)|_d>|S|_d$ for every nonzero tuple of subspaces $S_v\subseteq E_v$. The adjoint datum on $Q^{\rm op}$ has coefficients $C_v^*,B_a^*$.

\begin{lem}\label{lem:three-blocks}
There are bases in the coefficient spaces in which $L$ is upper triangular with three diagonal data $L_-,L_0,L_+$. The adjoint of $L_-$ and the datum $L_+$ are strictly expanding. The operator $L_0(X)$ is invertible for every Hilbert representation $X$. Empty blocks are allowed.
\end{lem}

\begin{proof}
Take the smallest and largest minimizers $S_-,S_0$ of
$f(S)=|L(S)|_d-|S|_d$. They exist since $f$ takes finitely many values and
\[
 f(S+T)+f(S\cap T)\le f(S)+f(T).
\]
Indeed $L$ preserves sums and $L(S\cap T)\subseteq L(S)\cap L(T)$. The minimizers are therefore closed under sums and intersections, and finite dimensionality gives the two extremal ones. Use the flags $S_-\subseteq S_0\subseteq E$ and $L(S_-)\subseteq L(S_0)\subseteq F$.
For $S\supsetneq S_0$ one has $f(S)>f(S_0)$, proving the assertion for $L_+$. For $0\ne T\subseteq L(S_-)$ the tuple $L_-^*(T)$ is nonzero since the coefficient images span $L(S_-)$. Let $S'$ be the tuple in $S_-$ orthogonal to $L_-^*(T)$. Then $S'\ne S_-$ and
\[
 |T|_d\le |L(S_-)|_d-|L(S')|_d
 < |S_-|_d-|S'|_d=|L_-^*(T)|_d .
\]
In the middle block the source and target have equal weighted dimensions and hence equal dimensions at each vertex. Moreover $|L_0(S)|_d\ge |S|_d$ by minimality, lifting $S$ to a subspace between the two minimizers. If a diagonal coefficient at $v$ had nonzero kernel, take that kernel at $v$, the full source at all strict successors of $v$ and zero elsewhere. Its image has zero component at $v$ and is supported on the strict successors, a contradiction. In a topological ordering the middle block is triangular with invertible diagonal.
\end{proof}

\begin{lem}\label{lem:random-blocks}
Put $n_v(N)=\lfloor Nd_v\rfloor$, omitting finitely many small $N$. There are representations $G(N)$ on $\C^{n_v(N)}$ with uniformly bounded arrows such that for every strictly expanding datum
\[
 \liminf_{N\to\infty}\ \inf_{\|x\|=1}\|L(G(N))x\|>0 .
\]
The same sequence works for every strictly expanding datum on $Q^{\rm op}$ evaluated on the adjoint representations. The lower bound and the starting index may depend on the datum.
\end{lem}

\begin{proof}
Write $n_v=n_v(N)$. Let $A_a$ and $H_v$ be independent matrices of sizes $n_v\times n_u$ and $n_v\times n_v$, respectively, for $a:u\to v$. Their entries are independent circular complex Gaussians of mean zero and variance $1/N$. Almost surely all norms are eventually bounded by a deterministic $K$. Indeed on $1/4$-nets of the two unit spheres each matrix coefficient has tail $e^{-Nt^2}$. The nets in $\C^n$ have size at most $9^{2n}$ by volume comparison, and the norm is at most twice the maximum on the nets. Taking $t$ large gives a summable bound.

Fix $0<\epsilon<1/(2K)$ and put
\[
 J_v=I+\epsilon H_v,\qquad
 D_N(L)=\bigoplus_v C_v\otimes J_v+\sum_a B_a\otimes A_a .
\]
The extra matrices $H_v$ allow the diagonal coefficients to contribute to the covariance.

\smallskip\noindent\emph{A fixed input.}
Identify a unit vector $x$ with matrices $x_v$ of size $\dim E_v$ by $n_v$ with $\sum_v\|x_v\|_{\rm HS}^2=1$. The output at $v$ is
\[
 C_vx_v+\epsilon C_vx_v H_v^{\mathsf t}
       +\sum_{a:u\to v} B_ax_u A_a^{\mathsf t}.
\]
For deterministic $L,x$ all columns, also at different vertices, use disjoint Gaussian rows. At $v$ their covariance is $N^{-1}\Sigma_v$, where
\[
 \Sigma_v=\epsilon^2 C_v x_vx_v^* C_v^*
       +\sum_{a:u\to v} B_a x_ux_u^* B_a^*,\qquad
 \operatorname{ran}\Sigma_v=L((\operatorname{ran}x_u)_u)_v .
\]

\smallskip\noindent\emph{A uniform estimate.}
Fix the coefficient dimensions, an integer $m\ge1$ and nonnegative integer tuples $k,l$ with $\sum_v d_v(l_v-k_v)>0$. Consider all pairs $(L,x)$ satisfying
\[
 \|L\|\le m,\qquad \operatorname{rank}x_v\le k_v,\qquad
 \#\{\text{eigenvalues of }\Sigma_v\text{ at least }1/m\}\ge l_v ,
\]
where $\|L\|$ is the sum of the coefficient norms and eigenvalues are counted with multiplicity. Put $q=\sum_v n_vk_v$ and $h=\sum_v n_vl_v$. Then $h-q\ge\delta N$ for some $\delta>0$ and all large $N$. Project each column onto $l_v$ of the indicated eigenvectors. The joint density is bounded by $(mN/\pi)^h$, regardless of the mean. Multiplication by the volume of the complex ball gives
\[
 \Pr\{\|D_N(L)x\|\le t\}
 \le (mNt^2)^h/h!\le (Ct)^{2h}.
\]
Here $h!\ge(h/e)^h$. This estimate is unconditional.

On the event that the Gaussian norms are at most $K$, the map $(L,x)\mapsto D_N(L)x$ is Lipschitz with a constant $M\ge1$ independent of $N$, for the sum metric. The set of pairs has a deterministic $t/(2M)$-net with centres in the set and cardinality at most
\[
 (C'/t)^{2q+C_0}\qquad(0<t<1).
\]
Indeed write $x_v=U_vY_v$ with $U_v:\C^{k_v}\to E_v$ a contraction and $Y_v$ a $k_v$ by $n_v$ matrix of Hilbert--Schmidt norm at most one. Only the $Y_v$ contribute a dimension depending on $N$. Take Euclidean nets of the bounded factors and coefficients, then recenter in the set at the cost of doubling the radius.

If some output has norm below $t/2$ on this event, a net point has output norm at most $t$. For small fixed $t$ the probability is therefore bounded by
\[
 (C'/t)^{2q+C_0}(Ct)^{2h}\le e^{-cN},
\]
since $q=O(N)$ and $h-q\ge\delta N$. By summability the lower bound $t/2$ holds eventually, almost surely. Intersect these events over the countably many choices of dimensions, $m,k,l$.

\smallskip\noindent\emph{Passage to arbitrary inputs.}
On this common event suppose a strictly expanding $L$ admits unit inputs with $D_N(L)x\to0$ along a subsequence. Passing to a further subsequence, write
\[
 x_vx_v^*\to R_v,\qquad \sum_v\operatorname{tr}R_v=1,\qquad
 S_v=\operatorname{ran}R_v .
\]
Let $k_v=\dim S_v$ and $l_v=\dim L(S)_v$. Strict expansion gives $\sum_v d_v(l_v-k_v)>0$. Replace $x_v$ by its orthogonal projection onto $S_v$ and normalize the tuple. This changes $x$ by $o(1)$ since
$\|(1-P_{S_v})x_v\|_{\rm HS}^2\to\operatorname{tr}((1-P_{S_v})R_v)=0$.
The new ranks are at most $k_v$, and the limiting covariance at $v$ has rank $l_v$. Thus one fixed $m$ works eventually for the projected inputs. Their outputs still tend to zero by boundedness, contradicting the uniform estimate.

\smallskip\noindent\emph{Normalization.}
The same proof on $Q^{\rm op}$ with $A_a^*,H_v^*$ gives the corresponding lower bounds for $D_N(L)^*$ whenever the adjoint datum is strictly expanding. Intersect the two probability-one events. On the tail put $G(N)_a=J_v^{-1}A_a$, so $\|G(N)_a\|\le2K$. With $J=\bigoplus_v I_{F_v}\otimes J_v$,
\[
 L(G(N))=J^{-1}D_N(L),\qquad L(G(N))^*=D_N(L)^*(J^*)^{-1}.
\]
In both estimates the lower bound loses at most a factor $\|J\|\le1+\epsilon K$.
\end{proof}

\begin{prp}\label{prp:compact-test-stability}
Let $G=\bigoplus_N G(N)$ be as in \lemref{lem:random-blocks}. If each $X_a-G_a$ is compact, every finite iterated vertexwise split extension $Z$ of $X$ passes all classical closed-range tests.
\end{prp}

\begin{proof}
Use \lemref{lem:three-blocks}. On the tail $L_+(G)$ is bounded below and $L_-(G)$ is onto with a bounded right inverse. Thus $L_+(X)$ has a left inverse modulo compact operators and $L_-(X)$ a right inverse modulo compact operators. Reorder the summands of $L_\pm(Z)$ by the filtration of $Z$. The resulting matrices are upper triangular with diagonal $L_\pm(X)$. In the quotient modulo compact operators multiply by the diagonal of left inverses on the left for $+$, or of right inverses on the right for $-$. The product is $I+N$ with $N$ strictly upper triangular, hence invertible. In particular $L_+(Z)$ has closed range and finite kernel, and $L_-(Z)$ has closed range and finite cokernel. Indeed a left inverse modulo compact operators gives an estimate $\|x\|\le C\|Tx\|+\|Kx\|$ with $K$ compact. This excludes an orthonormal sequence in the kernel and a sequence of unit vectors in its orthogonal complement with images tending to zero, by subsequence compactness. Apply the adjoint argument for a right inverse.

Eliminate $L_0(Z)$, which is invertible. In the remaining upper triangular matrix split off the invertible parts of the two diagonal blocks. The only residual off-diagonal map is from $\ker L_+(Z)$ to $\Coker L_-(Z)$, both finite-dimensional. Hence $L(Z)$ has closed range. For $\partial_M$ in \thmref{thm:row-tests} take
\[
 E_u=\bigoplus_{a:u\to v}DM_v,\quad F_u=DM_u,\quad
 C_u=-(DM_a)_{a:u\to v},\quad B_a=\operatorname{pr}_a:E_u\to DM_v .
\]
After interchanging tensor factors this gives exactly $L(Z)=\partial_M(Z)$.
\end{proof}

\subsection{Endomorphisms of finite corners}

Let $Q$ be finite and connected. Write $m_{uv}$ for the number of edges between $u$ and $v$ in the underlying multigraph. Suppose
\begin{equation}\label{eq:negative-weight}
 d_v>0,\qquad \sum_u m_{uv}d_u>2d_v\quad(v\in Q_0).
\end{equation}
For a finite tuple of sizes $n=(n_v)$ we now use $N=\sum_v n_v$ for the total dimension.

\begin{lem}\label{lem:rank-corner}
There are a neighborhood $\Omega$ of $(d_v/\sum_w d_w)_v$ in the probability simplex and a constant $C>0$ such that for every $n$ with $n/N\in\Omega$ a Zariski open dense set of representations $A$ of dimension $n$ satisfies, simultaneously for all integers $r\ge0$ and all tuples $T_v\in M_{n_v}(\C)$,
\[
 \max_{a:u\to v}\operatorname{rank}(T_v A_a-A_aT_u)\le r
 \quad\Longrightarrow\quad
 \min_{\lambda\in\C}\max_v\operatorname{rank}(T_v-\lambda I)\le Cr.
\]
\end{lem}

\begin{proof}
\emph{Jordan data.} For each vertex let $p_{v,\lambda,j}$ count the Jordan blocks of $T_v$ at $\lambda$ of size at least $j$. Put $x_v=p_v/n_v$, using common coordinates $(\lambda,j)$ at all vertices. These are probability vectors. The space of intertwiners from $T_u$ to $T_v$ has dimension $\langle p_u,p_v\rangle$, since a pair of blocks at the same eigenvalue contributes the minimum of their sizes.

\smallskip\noindent\emph{Dimension count.} Fix the block partitions and the coincidences of eigenvalues, allowing the distinct eigenvalues to vary when $r>0$. For $r=0$ assign fixed distinct labels to the eigenvalues. This leaves the projection to the arrow space unchanged. Indeed the intertwiners preserve the generalized eigenspaces, and subtracting the old eigenvalue and adding the new one on each summand leaves the intertwiner equations unchanged. The dimension of this stratum of tuples $T$ is at most
\[
 e+\sum_v n_v^2(1-\|x_v\|^2)
\]
by the centralizer formula, with $e=0$ for $r=0$ and $e=N$ otherwise. For fixed $T$ put $\Delta_a(B)=T_vB-BT_u$. The rank-$\le r$ locus $D_r$ consists of products of matrices of sizes $n_v\times r$ and $r\times n_u$. Thus
\[
 \dim\Delta_a^{-1}(D_r)
 =\dim\ker\Delta_a+\dim(D_r\cap\operatorname{ran}\Delta_a)
 \le \langle p_u,p_v\rangle+r(n_u+n_v).
\]
The arrow variables are independent for fixed $T$. Adding these bounds to the stratum dimension bounds the dimension of the incidence set of pairs $(A,T)$. A pattern whose incidence set has dense projection to the arrow space must therefore satisfy
\begin{align*}
 &\sum_{a:u\to v} n_un_v(1-\langle x_u,x_v\rangle)
 -\sum_v n_v^2(1-\|x_v\|^2)\\
 &\hspace{20mm}\le e+r\sum_{a:u\to v}(n_u+n_v)\le (1+\max_v\deg v)rN .
\end{align*}
Remove the closures of the nondense projections. This is a finite exclusion for fixed $n$, since there are finitely many patterns and we need only $0\le r\le N$. For $r>N$ the conclusion holds with $C\ge1$. Hence the inequality holds for every tuple satisfying the rank constraints on one open dense set.

\smallskip\noindent\emph{A common eigenvalue.} Using
$2(1-\langle x,y\rangle)=(1-\|x\|^2)+(1-\|y\|^2)+\|x-y\|^2$,
we can write the left side as
\[
 \frac12\sum_v n_v\left(\sum_u m_{uv}n_u-2n_v\right)(1-\|x_v\|^2)
 +\frac12\sum_{a:u\to v}n_un_v\|x_u-x_v\|^2.
\]
By \eqref{eq:negative-weight} we may choose $\Omega$ so that each coefficient in this sum is at least $c_0 N^2$ for a fixed $c_0>0$. Set $b=(1+\max_v\deg v)/c_0$. Then
\[
 1-\max_{\lambda,j}x_{v,\lambda,j}\le 1-\|x_v\|^2\le br/N,
 \qquad \|x_u-x_v\|^2\le br/N\quad(a:u\to v).
\]
If $br/N\ge1/4$, the trivial rank bound $N\le4br$ suffices. Otherwise each probability vector has a unique entry greater than $3/4$. Distinct maximizing coordinates across an edge would give squared distance greater than $1/2$. By connectedness and monotonicity in $j$ the common coordinate is $(\lambda,1)$. Hence
\[
 \operatorname{rank}(T_v-\lambda I)=n_v-p_{v,\lambda,1}\le br .
\]
We may take $C=\max(1,4b)$. When $r=0$ this conclusion for the relabelled eigenvalues also gives a common scalar for the original tuple.
\end{proof}

\begin{lem}\label{lem:baire-corner}
Suppose $G$ is a bounded countable direct sum of finite-dimensional representations with cumulative dimensions tending to infinity and normalized dimension vectors of the initial sums eventually in $\Omega$ of \lemref{lem:rank-corner}. In the product of the normed spaces of compact arrow perturbations, a dense $G_\delta$ set of choices $K$ gives
\[
 \End_{\Rep(Q,\hb/\mathcal F)}(\overline{G+K})=\C1,\qquad \End_{\HH_Q}(G+K)=\C1 .
\]
\end{lem}

\begin{proof}
Let $\mathcal T$ be the product of the vertex contraction balls in the weak operator topology. It is compact and metrizable since the vertex spaces are separable. Fix $r\ge0$ integral, put $h=\lceil Cr\rceil$, and let $P_j$ project onto the first $j$ summands. Define
\[
 \begin{aligned}
 E_j&=\{T\in\mathcal T:\ \exists\,|\lambda|\le1,\ 
 \operatorname{rank}\bigl(P_{j,v}(T_v-\lambda I)P_{j,v}\bigr)\le h\ \text{for all }v\},\\
 D(K)&=\{T\in\mathcal T:\ \operatorname{rank}(T_vX_a-X_aT_u)\le r\
                  \text{for all }a:u\to v\},\qquad X=G+K .
 \end{aligned}
\]
Each $E_j$ is closed by compactness of the scalar disk. The graph of $D$ is closed since $(K,T)\mapsto T_vX_a-X_aT_u$ is continuous from the norm and weak operator topologies to the weak operator topology on these bounded tuples, and rank bounds are given by vanishing minors.

Write $\mathcal T\setminus E_j$ as a countable union of compact sets $F$. For each such $F$ the condition $D(K)\cap F=\varnothing$ is open by compactness. It is dense. Indeed approximate $K$ by $P_lKP_l$ with $l\ge j$ so large that all corner dimensions exceed $h$ and the normalized sizes lie in $\Omega$. Perturb this finite corner arbitrarily little into the open set of \lemref{lem:rank-corner}. The arrows are block diagonal at the cut $l$, so compression of each commutator is the commutator of the compressions. The lemma supplies a common scalar on this corner up to rank $h$. Its modulus is at most one since it is an eigenvalue of a contraction. Compressing again to $j$ gives $D(K)\subseteq E_j$.

Baire's theorem in the product of the compact-operator spaces gives $D(K)\subseteq\bigcap_j E_j$ simultaneously for all $r$. For fixed $T\in D(K)$ the admissible scalar sets are nested nonempty compact subsets of the disk. Choose $\lambda$ in their intersection. Strong convergence $P_j\to I$ and weak closedness of the rank bound give
\[
 \operatorname{rank}(T_v-\lambda I)\le h\qquad(v\in Q_0).
\]
Rescale an arbitrary tuple by a common constant. Taking $r=0$ gives ordinary transitivity, and taking a common finite rank bound gives scalarity modulo $\mathcal F$. The identity survives since all vertex dimensions tend to infinity.
\end{proof}

\begin{thm}\label{thm:wild-both}
Suppose $Q$ is finite, connected and acyclic and $q_Q$ takes a negative value. There is a transitive Hilbert representation $X$ with every vertex space infinite-dimensional such that
\[
 \End_{\Rep(Q,\hb/\mathcal F)}(\overline X)=\C1,\qquad
 \operatorname{ran}\partial_M(Z)\ \text{is closed}
\]
for every finite-dimensional $M$ and every finite iterated vertexwise split extension $Z$ of $X$. In particular $\operatorname{thick}(\mathcal U_Q\cup\{X\})$ is a proper preserving enlargement.
\end{thm}

\begin{proof}
For the adjacency matrix $A=(m_{uv})$ we have $2q_Q(x)=x^{\mathsf t}(2I-A)x$. Thus its largest eigenvalue is greater than two. A positive Perron eigenvector satisfies \eqref{eq:negative-weight}. Perturb it inside these strict inequalities to obtain coordinates linearly independent over $\mathbb Q$, avoiding countably many hyperplanes. The sizes in \lemref{lem:random-blocks} have cumulative sums $d_v l(l+1)/2+O(l)$ at vertex $v$. Apply \lemref{lem:baire-corner} to their direct sum and use \prpref{prp:compact-test-stability} for the chosen perturbation. The last assertion follows from \prpref{prp:finite-rank-brick}.
\end{proof}

For example, let $Q$ have three arrows $a,b,c:1\to2$. Take $(d_1,d_2)=(1,\sqrt2)$. The inequalities $3d_1>2d_2$ and $3d_2>2d_1$ give \eqref{eq:negative-weight}. To see the two types of estimates in \lemref{lem:random-blocks}, consider
\[
 X_a:X_1\longrightarrow X_2,\qquad
 (X_a,X_b):X_1\oplus X_1\longrightarrow X_2 .
\]
For the first datum the only nonzero source subspace has weight $1$ and its image has weight $\sqrt2$. For the adjoint of the second datum the two coefficient inclusions span $\C^2$, of weight $2>\sqrt2$. Thus on the tail of $G$ the first operator is bounded below and the second is onto. After compact perturbation their kernel and cokernel, respectively, are finite-dimensional. Scalarity in \lemref{lem:baire-corner} concerns the smaller ideal of finite-rank maps.

\subsection{Passage to a finite convex subquiver}

Let $S$ be a finite full convex subquiver of a strongly locally finite $Q$. Convexity means that every path with endpoints in $S$ lies in $S$. For $Z\in\D_H^b(Q)$ set
\[
 D_S Z=\bigoplus_{a:u\to v,\ u\notin S,\ v\in S} P_v^S\otimes Z_u,\qquad
 F_S Z=\Cone(D_S Z\xrightarrow{\beta} Z|_S).
\]
The component of $\beta$ at a path $p:v\to w$ is $Z_p Z_a$. These are finite sums by local finiteness. We take the cone on complexes, so $F_S$ is the totalization of a two-term complex of exact functors. It commutes with mapping cones up to the usual interchange of the two cone directions and preserves vertexwise homotopy equivalences. It thus induces a triangle functor.

\begin{lem}\label{lem:convex-test}
For $M$ of finite dimension supported on $S$ there is a natural homotopy equivalence
\[
 B_M^Q(Z)\simeq B_M^S(F_S Z).
\]
In particular $F_S(\mathcal U_Q)\subseteq\mathcal U_S$.
\end{lem}

\begin{proof}
Put $J=\bigoplus_{a:u\to v,\ u\notin S,\ v\in S}Z_u\otimes DM_v$.
From the definition, $B_M^Q(Z)$ is the cone of the map $J\to B_M^S(Z|_S)$ given by $Z_a\otimes1$ into the vertex terms. On the other hand $B_M^S(F_S Z)$ is the cone of $B_M^S(\beta)$. The inclusions of the trivial paths give a homotopy equivalence
\[
 J\longrightarrow B_M^S(D_S Z).
\]
Indeed let $p:v\to w$ run through the paths in $S$. In $B_M^S(P_v^S)$ the vertex term is $\bigoplus_p DM_{t(p)}$. The arrow term is indexed by nontrivial paths $bp$ via their unique last arrow. Its differential sends
\[
 [bp,\phi]\longmapsto [bp,\phi]-[p,DM_b(\phi)] .
\]
Projection away from the trivial path gives $I-N$ on the nontrivial paths, with $N$ strictly lowering length. Thus $I-N$ has inverse $\sum_{j\ge0}N^j$, a finite sum. The trivial-path inclusion has contractible quotient and is a homotopy equivalence. Tensor with $Z_u$ and sum over the entering arrows. Composing this inclusion with $B_M^S(\beta)$ gives the original map from $J$, so the two cones are homotopy equivalent. Apply \thmref{thm:row-tests} to the simples of $S$.
\end{proof}

\begin{thm}\label{thm:classification}
For a strongly locally finite quiver $Q$ the following are equivalent.
\begin{enumerate}
\item There is a full thick subcategory strictly containing $\mathcal U_Q$ and preserving every classical right almost split morphism.
\item Some finitely supported $d\in\N^{(Q_0)}$ satisfies
\[
 q_Q(d)=\sum_v d_v^2-\sum_{a:u\to v}d_ud_v<0 .
\]
\item Some finite connected full subquiver has adjacency matrix of spectral radius greater than two, counting edge multiplicities.
\end{enumerate}
\end{thm}

\begin{proof}
The implication (1)$\Rightarrow$(2) is \corref{cor:tits-obstruction}. The quadratic form identity in \thmref{thm:wild-both} gives (2)$\Rightarrow$(3) by restricting to a connected component of the support. Conversely approximate a positive Perron vector by a positive rational vector and clear denominators.

Assume (2). Start with a finite connected full subquiver of negative Tits value and adjoin all vertices on paths between its vertices. The result $S$ is finite by strong local finiteness and convex by concatenation. The negative value survives by extension of the vector by zero. Let $X$ and $\mathcal V_S$ be the representation and preserving enlargement of \thmref{thm:wild-both} on $S$.

Extend $X$ to a representation $Y$ on $Q$ by putting, for $w\notin S$,
\[
 Y_w=\bigoplus_{\substack{p:v\to w,\ v\in S\\
                   \text{all vertices after }v\text{ outside }S}} X_v .
\]
Use $X$ inside $S$, concatenate paths on arrows ending outside $S$ and use zero on arrows entering $S$ from outside. All sums are finite. The incoming row at every outside vertex is an isomorphism by the unique last arrow of each indexing path. Convexity gives $Y_u=0$ whenever $u\notin S$ has an arrow into $S$. Hence $F_S Y=X$. By \lemref{lem:convex-test}, $Y\notin\mathcal U_Q$.

Define a full subcategory by
\[
 \mathcal V=\{Z:\ F_SZ\in\mathcal V_S,\quad
 \dim H^j B_{S_w}^Q(Z)<\infty\ \text{for all }w\notin S,\ j\in\Z\}.
\]
It is thick since the functors in the definition are triangulated. By \lemref{lem:convex-test} and \thmref{thm:row-tests} it contains $\mathcal U_Q$ and $Y$.

Fix $Z\in\mathcal V$. For $M$ supported on $S$, the differentials of $B_M^Q(Z)$ have closed range by \lemref{lem:convex-test} and preservation on $S$. For $M$ supported outside $S$, the complex has finite-dimensional cohomology by a composition series.

We use the following elementary fact in $\K^b(\hb)$. In a triangle with one term of finite-dimensional cohomology, the other two terms have closed differential ranges simultaneously. Indeed finite-dimensional algebraic cohomology implies closed ranges by the bounded inverse theorem. A complex with closed ranges splits up to homotopy into its cohomology with zero differential. Rotate the triangle to take the cone of a map between the two known split complexes. The resulting differentials have finite rank. Here closedness is invariant under homotopy equivalence since it is equivalent to Hausdorffness of cohomology in the quotient seminorm.

Let $D$ consist of the vertices outside $S$ reachable from $S$. By convexity $D$ and $D\cup S_0$ are successor closed. Hence each finite-dimensional $M$ has a filtration
\[
 0\subseteq M|_D\subseteq M|_{D\cup S_0}\subseteq M
\]
with middle factor supported on $S$ and both outer factors supported outside. Applying $B_{-}^Q(Z)$ and using the preceding fact twice gives closed differential ranges for $B_M^Q(Z)$. Now apply \thmref{thm:row-tests}.
\end{proof}

Consequently $\mathcal U_Q$ is maximal among preserving thick subcategories precisely when every finite connected full subquiver is Dynkin or Euclidean. In particular, the three-arrow Kronecker quiver admits a proper preserving enlargement.

\end{document}